\documentclass[verbatim,12pt]{amsart}
\usepackage{amscd}

\ifx\diagram\isundefined\else\expandafter\endinput
\fi

\edef\cdrestoreat{
\noexpand\catcode`\noexpand\@=\the\catcode`\@
\noexpand\catcode`\noexpand\#=\the\catcode`\#
\noexpand\catcode`\noexpand\$=\the\catcode`\$
\noexpand\catcode`\noexpand\<=\the\catcode`\<
\noexpand\catcode`\noexpand\>=\the\catcode`\>
\noexpand\catcode`\noexpand\:=\the\catcode`\:
\noexpand\catcode`\noexpand\;=\the\catcode`\;
\noexpand\catcode`\noexpand\!=\the\catcode`\!
\noexpand\catcode`\noexpand\?=\the\catcode`\?
\noexpand\catcode`\noexpand\+=\the\catcode'53
}\catcode`\@=11 \catcode`\#=6 \catcode`\<=12 \catcode`\>=12 \catcode'53=12
\catcode`\:=12 \catcode`\;=12 \catcode`\!=12 \catcode`\?=12

\ifx\diagram@help@messages\CD@qK\let\diagram@help@messages y\fi

\def\cdps@Rokicki#1{\special{ps:#1}}\let\cdps@dvips\cdps@Rokicki\let
\cdps@RadicalEye\cdps@Rokicki\let\CD@HB\cdps@Rokicki\let\CD@IK\cdps@Rokicki
\let\CD@HB\cdps@Rokicki
\def\cdps@Bechtolsheim#1{\special{dvitps: Literal "#1"}}%
\let\cdps@dvitps\cdps@Bechtolsheim\let\cdps@IntegratedComputerSystems
\cdps@Bechtolsheim
\def\cdps@Clark#1{\special{dvitops: inline #1}}
\let\cdps@dvitops\cdps@Clark
\let\cdps@OzTeX\empty\let\cdps@oztex\empty\let\cdps@Trevorrow\empty
\def\cdps@Coombes#1{\special{ps-string #1}}

\count@=\year\multiply\count@12 \advance\count@\month
\ifnum\count@>24382 
\ifnum\count@>24385 
\errhelp{You may press RETURN and carry on for the time being.}\errmessage{! remain
compatible with your files. Please get it NOW.}\fi\fi

\def\CD@DE{\global\let}\def\CD@RH{\outer\def}

{\escapechar\m@ne\xdef\CD@o{\string\{}\xdef\CD@yC{\string\}}
\catcode`\&=4 \CD@DE\CD@Q=&\xdef\CD@S{\string\&}
\catcode`\$=3 \CD@DE\CD@k=$\CD@DE\CD@ND=$
\xdef\CD@nC{\string\$}\gdef\CD@LG{$$}
\catcode`\_=8 \CD@DE\CD@lJ=_
\obeylines\catcode`\^=7 \CD@DE\@super=^
\ifnum\newlinechar=10 \gdef\CD@uG{^^J}
\else\ifnum\newlinechar=13 \gdef\CD@uG{^^M}
\else\ifnum\newlinechar=-1 \gdef\CD@uG{^^J}
\else\CD@DE\CD@uG\space\expandafter\message{! input error: \noexpand
\newlinechar\space is ASCII \the\newlinechar, not LF=10 or CR=13.}
\fi\fi\fi}

\mathchardef\lessthan='30474 \mathchardef\greaterthan='30476

\ifx\tenln\CD@qK
\font\tenln=line10\relax
\fi\ifx\tenlnw\CD@qK\ifx\tenln\nullfont\let\tenlnw\nullfont\else
\font\tenlnw=linew10\relax
\fi\fi

\ifx\inputlineno\CD@qK\csname newcount\endcsname\inputlineno\inputlineno\m@ne
\fi

\def\cd@shouldnt#1{\CD@KB{* THIS (#1) SHOULD NEVER HAPPEN! *}}

\def\get@round@pair#1(#2,#3){#1{#2}{#3}}
\def\get@square@arg#1[#2]{#1{#2}}
\def\CD@AE#1{\CD@PK\let\CD@DH\CD@@E\CD@@E#1,],}
\def\CD@m{[}\def\CD@RD{]}\def\commdiag#1{{\let\enddiagram\relax\diagram[]#1%
\enddiagram}}

\def\CD@BF{{\ifx\CD@EH[\aftergroup\get@square@arg\aftergroup\CD@YH\else
\aftergroup\CD@JH\fi}}
\def\CD@CF#1#2{\def\CD@YH{#1}\def\CD@JH{#2}\futurelet\CD@EH\CD@BF}

\def\CD@KK{|}

\def\CD@PB{
\tokcase\CD@DD:\CD@y\break@args;\catcase\@super:\upper@label;\catcase\CD@lJ:%
\lower@label;\tokcase{~}:\middle@label;
\tokcase<:\CD@iF;
\tokcase>:\CD@iI;
\tokcase(:\CD@BC;
\tokcase[:\optional@;
\tokcase.:\CD@JJ;
\catcase\space:\eat@space;\catcase\bgroup:\positional@;\default:\CD@@A
\break@args;\endswitch}

\def\switch@arg{
\catcase\@super:\upper@label;\catcase\CD@lJ:\lower@label;\tokcase[:\optional@
;
\tokcase.:\CD@JJ;
\catcase\space:\eat@space;\catcase\bgroup:\positional@;\tokcase{~}:%
\middle@label;
\default:\CD@y\break@args;\endswitch}

\let\CD@tJ\relax\ifx\protect\CD@qK\let\protect\relax\fi\ifx\AtEndDocument
\CD@qK\def\CD@PG{\CD@gB}\def\CD@GF#1#2{}\else\def\CD@PG#1{\edef\CD@CH{#1}%
\expandafter\CD@oC\CD@CH\CD@OD}\def\CD@oC#1\CD@OD{\AtEndDocument{\typeout{%
\CD@tA: #1}}}\def\CD@GF#1#2{\gdef#1{#2}\AtEndDocument{#1}}\fi\def\CD@ZA#1#2{%
\def#1{\CD@PG{#2\CD@mD\CD@W}\CD@DE#1\relax}}\def\CD@uF#1\repeat{\def\CD@p{#1}%
\CD@OF}\def\CD@OF{\CD@p\relax\expandafter\CD@OF\fi}\def\CD@sF#1\repeat{\def
\CD@q{#1}\CD@PF}\def\CD@PF{\CD@q\relax\expandafter\CD@PF\fi}\def\CD@tF#1%
\repeat{\def\CD@r{#1}\CD@QF}\def\CD@QF{\CD@r\relax\expandafter\CD@QF\fi}\def
\CD@tG#1#2#3{\def#2{\let#1\iftrue}\def#3{\let#1\iffalse}#3}\if y%
\diagram@help@messages\def\CD@rG#1#2{\csname newtoks\endcsname#1#1=%
\expandafter{\csname#2\endcsname}}\else\csname newtoks\endcsname\no@cd@help
\no@cd@help{See the manual}\def\CD@rG#1#2{\let#1\no@cd@help}\fi\chardef\CD@lF
=1 \chardef\CD@lI=2 \chardef\CD@MH=5 \chardef\CD@tH=6 \chardef\CD@sH=7
\chardef\CD@PC=9 \dimendef\CD@hI=2 \dimendef\CD@hF=3 \dimendef\CD@mF=4
\dimendef\CD@mI=5 \dimendef\CD@wJ=6 \dimendef\CD@tI=8 \dimendef\CD@sI=9
\skipdef\CD@uB=1 \skipdef\CD@NF=2 \skipdef\CD@tB=3 \skipdef\CD@ZE=4 \skipdef
\countdef\CD@JC=9 \countdef\CD@gD=8 \countdef\CD@A=7 \def\sdef#1#2{\def#1{#2}%
}\def\CD@L#1{\expandafter\aftergroup\csname#1\endcsname}\def\CD@RC#1{%
\expandafter\def\csname#1\endcsname}\def\CD@sD#1{\expandafter\gdef\csname#1%
\endcsname}\def\CD@vC#1{\expandafter\edef\csname#1\endcsname}\def\CD@nF#1#2{%
\expandafter\let\csname#1\expandafter\endcsname\csname#2\endcsname}\def\CD@EE
#1#2{\expandafter\CD@DE\csname#1\expandafter\endcsname\csname#2\endcsname}%
\def\CD@AK#1{\csname#1\endcsname}\def\CD@XJ#1{\expandafter\show\csname#1%
\endcsname}\def\CD@ZJ#1{\expandafter\showthe\csname#1\endcsname}\def\CD@WJ#1{%
\expandafter\showbox\csname#1\endcsname}\def\CD@tA{Commutative Diagram}\edef
\CD@kH{\string\par}\edef\CD@dC{\string\diagram}\edef\CD@HD{\string\enddiagram
}\edef\CD@EC{\string\\}\def\CD@eF{LaTeX}\ifx\@ignoretrue\CD@qK\expandafter
\CD@tG\csname if@ignore\endcsname\ignore@true\ignore@false\def\@ignoretrue{%
\global\ignore@true}\def\@ignorefalse{\global\ignore@false}\fi

\def\CD@g{{\ifnum0=`}\fi}\def\CD@wC{\ifnum0=`{\fi}}\def\catcase#1:{\ifcat
\noexpand\CD@EH#1\CD@tJ\expandafter\CD@kC\else\expandafter\CD@dJ\fi}\def
\tokcase#1:{\ifx\CD@EH#1\CD@tJ\expandafter\CD@kC\else\expandafter\CD@dJ\fi}%
\def\CD@kC#1;#2\endswitch{#1}\def\CD@dJ#1;{}\let\endswitch\relax\def\default:%
#1;#2\endswitch{#1}\ifx\at@\CD@qK\def\at@{@}\fi\edef\CD@P{\CD@o pt\CD@yC}%
\CD@RC{\CD@P>}#1>#2>{\CD@z\rTo\sp{#1}\sb{#2}\CD@z}\CD@RC{\CD@P<}#1<#2<{\CD@z
\lTo\sp{#1}\sb{#2}\CD@z}\CD@RC{\CD@P)}#1)#2){\CD@z\rTo\sp{#1}\sb{#2}\CD@z}%
\CD@RC{\CD@P(}#1(#2({\CD@z\lTo\sp{#1}\sb{#2}\CD@z}
\def\CD@O{\def\endCD{\enddiagram}\CD@RC{\CD@P A}##1A##2A{\uTo<{##1}>{##2}%
\CD@z\CD@z}\CD@RC{\CD@P V}##1V##2V{\dTo<{##1}>{##2}\CD@z\CD@z}\CD@RC{\CD@P=}{%
\CD@z\hEq\CD@z}\CD@RC{\CD@P\CD@KK}{\vEq\CD@z\CD@z}\CD@RC{\CD@P\string\vert}{%
\vEq\CD@z\CD@z}\CD@RC{\CD@P.}{\CD@z\CD@z}\let\CD@z\CD@Q}\def\CD@IE{\let\tmp
\CD@JE\ifcat A\noexpand\CD@CH\else\ifcat=\noexpand\CD@CH\else\ifcat\relax
\noexpand\CD@CH\else\let\tmp\at@\fi\fi\fi\tmp}\def\CD@JE#1{\CD@nF{tmp}{\CD@P
\string#1}\ifx\tmp\relax\def\tmp{\at@#1}\fi\tmp}\def\CD@z{}\begingroup
\aftergroup\def\aftergroup\CD@T\aftergroup{\aftergroup\def\catcode`\@\active
\aftergroup @\endgroup{\futurelet\CD@CH\CD@IE}}\def\CD@uK#1{\CD@nF{x}{tex_#1:%
D}\ifx\x\relax\else\CD@nF{#1}{x}\fi} \def\CD@vK{\CD@uK{par}\CD@uK{everypar}%
\CD@uK{noindent}\CD@uK{parskip}\CD@uK{unskip}\CD@uK{hskip}\CD@uK{indent}}

\newcount\CD@uA\newcount\CD@vA\newcount\CD@wA\newcount\CD@xA\newdimen\CD@OA
\newdimen\CD@PA\CD@tG\CD@gE\CD@@A\CD@y\CD@tG\CD@hE\CD@EA\CD@BA\newdimen\CD@RA
\newdimen\CD@SA\newcount\CD@yA\newcount\CD@zA\newdimen\CD@QA\newbox\CD@DA
\CD@tG\CD@lE\CD@dA\CD@bA\newcount\CD@LH\newcount\CD@TC\def\CD@V#1#2{\ifdim#1<%
#2\relax#1=#2\relax\fi}\def\CD@X#1#2{\ifdim#1>#2\relax#1=#2\relax\fi}%
\newdimen\CD@XH\CD@XH=1sp \newdimen\CD@zC\CD@zC\z@\def\CD@cJ{\ifdim\CD@zC=1em%
\else\CD@nJ\fi}\def\CD@nJ{\CD@zC1em\def\CD@NC{\fontdimen8\textfont3 }\CD@@J
\CD@NJ\setbox0=\vbox{\CD@t\noindent\CD@k\null\penalty-9993\null\CD@ND\null
\endgraf\setbox0=\lastbox\unskip\unpenalty\setbox1=\lastbox\global\setbox
\CD@IG=\hbox{\unhbox0\unskip\unskip\unpenalty\setbox0=\lastbox}\global\setbox
\CD@KG=\hbox{\unhbox1\unskip\unpenalty\setbox1=\lastbox}}}\newdimen\CD@@I
\CD@@I=1true in \divide\CD@@I300 \def\CD@zH#1{\multiply#1\tw@\advance#1\ifnum
#1<\z@-\else+\fi\CD@@I\divide#1\tw@\divide#1\CD@@I\multiply#1\CD@@I}\def
\MapBreadth{\afterassignment\CD@gI\CD@LF}\newdimen\CD@LF\newdimen\CD@oI\def
\CD@gI{\CD@oI\CD@LF\CD@V\CD@@I{4\CD@XH}\CD@X\CD@@I\p@\CD@zH\CD@oI\ifdim\CD@LF
>\z@\CD@V\CD@oI\CD@@I\fi\CD@cJ}\def\CD@RJ#1{\CD@zD\count@\CD@@I#1\ifnum
\count@>\z@\divide\CD@@I\count@\fi\CD@gI\CD@NJ}\def\CD@NJ{\dimen@\CD@QC
\count@\dimen@\divide\count@5\divide\count@\CD@@I\edef\CD@OC{\the\count@}}%
\def\CD@AJ{\CD@QJ\z@}\def\CD@QJ#1{\CD@tI\axisheight\advance\CD@tI#1\relax
\advance\CD@tI-.5\CD@oI\CD@zH\CD@tI\CD@sI-\CD@tI\advance\CD@tI\CD@LF}%
\newdimen\CD@DC\CD@DC\z@\newdimen\CD@eJ\CD@eJ\z@\def\CD@CJ#1{\CD@sI#1\relax
\CD@tI\CD@sI\advance\CD@tI\CD@LF\relax}\def\horizhtdp{height\CD@tI depth%
\CD@sI}\def\axisheight{\fontdimen22\the\textfont\tw@}\def\script@axisheight{%
\fontdimen22\the\scriptfont\tw@}\def\ss@axisheight{\fontdimen22\the
\scriptscriptfont\tw@}\def\CD@NC{0.4pt}\def\CD@VK{\fontdimen3\textfont\z@}%
\def\CD@UK{\fontdimen3\textfont\z@}\newdimen\PileSpacing\newdimen\CD@nA\CD@nA
\z@\def\CD@RG{\ifincommdiag1.3em\else2em\fi}\newdimen\CD@YB\def\CellSize{%
\afterassignment\CD@kB\DiagramCellHeight}\newdimen\DiagramCellHeight
\DiagramCellHeight-\maxdimen\newdimen\DiagramCellWidth\DiagramCellWidth-%
\maxdimen\def\CD@kB{\DiagramCellWidth\DiagramCellHeight}\def\CD@QC{3em}%
\newdimen\MapShortFall\def\MapsAbut{\MapShortFall\z@\objectheight\z@
\objectwidth\z@}\newdimen\CD@iA\CD@iA\z@\CD@tG\CD@vE\CD@aB\CD@ZB\expandafter
\ifx\expandafter\iftrue\csname ifUglyObsoleteDiagrams\endcsname\CD@ZB\else
\CD@aB\fi\CD@nF{ifUglyObsoleteDiagrams}{relax}\newif\ifUglyObsoleteDiagrams
\def\CD@nK{\CD@aB\UglyObsoleteDiagramsfalse}\def\CD@oK{\CD@ZB
\UglyObsoleteDiagramstrue}\CD@vE\CD@nK\else\CD@oK\fi\CD@tG\CD@hK\CD@dK\CD@cK
\CD@cK\def\CD@sK{\ifx\pdfoutput\CD@qK\else\ifx\pdfoutput\relax\else\ifnum
\pdfoutput>\z@\CD@pK\fi\fi\fi} \def\CD@pK{\global\CD@dK\global\CD@aB\global
\UglyObsoleteDiagramsfalse\global\let\CD@n\empty\global\let\CD@oK\relax
\global\let\CD@pK\relax\global\let\CD@sK\relax}\def\CD@tK#1{}\ifx\pdfliteral\CD@qK\else\ifx\pdfliteral\relax\else\let\CD@tK
\pdfliteral\fi\fi\ifx\XeTeXrevision\CD@qK\else\ifx\XeTeXrevision\relax\else
\ifdim\XeTeXrevision pt<.996pt \expandafter\message{! XeTeX version
\XeTeXrevision\space does not support PDF literals, so diagonals will not work%
!}\else\expandafter\message{RUNNING UNDER XETEX \XeTeXrevision}\CD@pK\fi\fi
\fi\CD@sK\def\newarrowhead{\CD@mG h\CD@BG\CD@GG>}\def\newarrowtail{\CD@mG t%
\CD@BG\CD@GG>}\def\newarrowmiddle{\CD@mG m\CD@BG\hbox@maths\empty}\def
\newarrowfiller{\CD@mG f\CD@bE\CD@MK-}\def\CD@mG#1#2#3#4#5#6#7#8#9{\CD@RC{r#1%
:#5}{#2{#6}}\CD@RC{l#1:#5}{#2{#7}}\CD@RC{d#1:#5}{#3{#8}}\CD@RC{u#1:#5}{#3{#9}%
}\CD@vC{-#1:#5}{\expandafter\noexpand\csname-#1:#4\endcsname\noexpand\CD@MC}%
\CD@vC{+#1:#5}{\expandafter\noexpand\csname+#1:#4\endcsname\noexpand\CD@MC}}%
\CD@ZA\CD@MC{\CD@eF\space diagonals are used unless PostScript is set}\def
\defaultarrowhead#1{\edef\CD@sJ{#1}\CD@@J}\def\CD@@J{\CD@IJ\CD@sJ<>ht\CD@IJ
\CD@sJ<>th}\def\CD@IJ#1#2#3#4#5{\CD@HJ{r#4}{#3}{l#5}{#2}{r#4:#1}\CD@HJ{r#5}{#%
2}{l#4}{#3}{l#4:#1}\CD@HJ{d#4}{#3}{u#5}{#2}{d#4:#1}\CD@HJ{d#5}{#2}{u#4}{#3}{u%
#4:#1}}\def\CD@HJ#1#2#3#4#5{\begingroup\aftergroup\CD@GJ\CD@L{#1+:#2}\CD@L{#1%
:#2}\CD@L{#3:#4}\CD@L{#5}\endgroup}\def\CD@GJ#1#2#3#4{\csname newbox%
\endcsname#1\def#2{\copy#1}\def#3{\copy#1}\setbox#1=\box\voidb@x}\def\CD@sJ{}%
\CD@@J\def\CD@GJ#1#2#3#4{\setbox#1=#4}\ifx\tenln\nullfont\def\CD@sJ{vee}\else
\let\CD@sJ\CD@eF\fi\def\CD@xF#1#2#3{\begingroup\aftergroup\CD@wF\CD@L{#1#2:#3%
#3}\CD@L{#1#2:#3}\aftergroup\CD@yF\CD@L{#1#2:#3-#3}\CD@L{#1#2:#3}\endgroup}%
\def\CD@wF#1#2{\def#1{\hbox{\rlap{#2}\kern.4\CD@zC#2}}}\def\CD@yF#1#2{\def#1{%
\hbox{\rlap{#2}\kern.4\CD@zC#2\kern-.4\CD@zC}}}\CD@xF lh>\CD@xF rt>\CD@xF rh<%
\CD@xF rt<\def\CD@yF#1#2{\def#1{\hbox{\kern-.4\CD@zC\rlap{#2}\kern.4\CD@zC#2}%
}}\CD@xF rh>\CD@xF lh<\CD@xF lt>\CD@xF lt<\def\CD@wF#1#2{\def#1{\vbox{\vbox to%
\z@{#2\vss}\nointerlineskip\kern.4\CD@zC#2}}}\def\CD@yF#1#2{\def#1{\vbox{%
\vbox to\z@{#2\vss}\nointerlineskip\kern.4\CD@zC#2\kern-.4\CD@zC}}}\CD@xF uh>%
\CD@xF dt>\CD@xF dh<\CD@xF dt<\def\CD@yF#1#2{\def#1{\vbox{\kern-.4\CD@zC\vbox
to\z@{#2\vss}\nointerlineskip\kern.4\CD@zC#2}}}\CD@xF dh>\CD@xF ut>\CD@xF uh<%
\CD@xF ut<\def\CD@BG#1{\hbox{\mathsurround\z@\offinterlineskip\CD@k\mkern-1.5%
mu{#1}\mkern-1.5mu\CD@ND}}\def\hbox@maths#1{\hbox{\CD@k#1\CD@ND}}\def\CD@GG#1%
{\hbox to\CD@LF{\setbox0=\hbox{\offinterlineskip\mathsurround\z@\CD@k{#1}%
\CD@ND}\dimen0.5\wd0\advance\dimen0-.5\CD@oI\CD@zH{\dimen0}\kern-\dimen0%
\unhbox0\hss}}\def\CD@sB#1{\hbox to2\CD@LF{\hss\offinterlineskip\mathsurround
\z@\CD@k{#1}\CD@ND\hss}}\def\CD@vF#1{\hbox{\mathsurround\z@\CD@k{#1}\CD@ND}}%
\def\CD@bE#1{\hbox{\kern-.15\CD@zC\CD@k{#1}\CD@ND\kern-.15\CD@zC}}\def\CD@MK#%
1{\vbox{\offinterlineskip\kern-.2ex\CD@GG{#1}\kern-.2ex}}\def\@fillh{%
\xleaders\vrule\horizhtdp}\def\@fillv{\xleaders\hrule width\CD@LF}\CD@nF{rf:-%
}{@fillh}\CD@nF{lf:-}{@fillh}\CD@nF{df:-}{@fillv}\CD@nF{uf:-}{@fillv}\CD@nF{%
rh:}{null}\CD@nF{rm:}{null}\CD@nF{rt:}{null}\CD@nF{lh:}{null}\CD@nF{lm:}{null%
}\CD@nF{lt:}{null}\CD@nF{dh:}{null}\CD@nF{dm:}{null}\CD@nF{dt:}{null}\CD@nF{%
uh:}{null}\CD@nF{um:}{null}\CD@nF{ut:}{null}\CD@nF{+h:}{null}\CD@nF{+m:}{null%
}\CD@nF{+t:}{null}\CD@nF{-h:}{null}\CD@nF{-m:}{null}\CD@nF{-t:}{null}\def
\CD@@D{\hbox{\vrule height 1pt depth-1pt width 1pt}}\CD@RC{rf:}{\CD@@D}\CD@nF
{lf:}{rf:}\CD@nF{+f:}{rf:}\CD@RC{df:}{\CD@@D}\CD@nF{uf:}{df:}\CD@nF{-f:}{df:}%
\def\CD@BD{\CD@U\null\CD@@D\null\CD@@D\null}\edef\CD@lG{\string\newarrow}\def
\newarrow#1#2#3#4#5#6{\begingroup\edef\@name{#1}\edef\CD@oJ{#2}\edef\CD@iD{#3%
}\edef\CD@QG{#4}\edef\CD@jD{#5}\edef\CD@LE{#6}\let\CD@HE\CD@sG\let\CD@FK
\CD@BH\let\@x\CD@AH\ifx\CD@oJ\CD@iD\let\CD@oJ\empty\fi\ifx\CD@LE\CD@jD\let
\CD@LE\empty\fi\def\CD@LI{r}\def\CD@SF{l}\def\CD@IC{d}\def\CD@yJ{u}\def\CD@gH
{+}\def\@m{-}\ifx\CD@iD\CD@jD\ifx\CD@QG\CD@iD\let\CD@QG\empty\fi\ifx\CD@LE
\empty\ifx\CD@iD\CD@aE\let\@x\CD@yG\else\let\@x\CD@zG\fi\fi\else\edef\CD@a{%
\CD@iD\CD@oJ}\ifx\CD@a\empty\ifx\CD@QG\CD@jD\let\CD@QG\empty\fi\fi\fi\ifmmode
\aftergroup\CD@kG\else\CD@@A\CD@oB rh{head\space\space}\CD@LE\CD@oB rf{filler%
}\CD@iD\CD@oB rm{middle}\CD@QG\ifx\CD@jD\CD@iD\else\CD@oB rf{filler}\CD@jD\fi
\CD@oB rt{tail\space\space}\CD@oJ\CD@gE\CD@HE\CD@FK\@x\CD@nG l-2+2{lu}{nw}%
\NorthWest\CD@nG r+2+2{ru}{ne}\NorthEast\CD@nG l-2-2{ld}{sw}\SouthWest\CD@nG r%
+2-2{rd}{se}\SouthEast\else\aftergroup\CD@b\CD@L{r\@name}\fi\fi\endgroup}\def
\CD@sG{\CD@vG\CD@LI\CD@SF rl\Horizontal@Map}\def\CD@BH{\CD@vG\CD@IC\CD@yJ du%
\Vertical@Map}\def\CD@AH{\CD@vG\CD@gH\@m+-\Vector@Map}\def\CD@yG{\CD@vG\CD@gH
\@m+-\Slant@Map}\def\CD@zG{\CD@vG\CD@gH\@m+-\Slope@Map}\catcode`\/=\active
\def\CD@vG#1#2#3#4#5{\CD@jG#1#3#5t:\CD@oJ/f:\CD@iD/m:\CD@QG/f:\CD@jD/h:\CD@LE
//\CD@jG#2#4#5h:\CD@LE/f:\CD@jD/m:\CD@QG/f:\CD@iD/t:\CD@oJ//}\def\CD@jG#1#2#3%
#4//{\edef\CD@fG{#2}\aftergroup\sdef\CD@L{#1\@name}\aftergroup{\aftergroup#3%
\CD@M#4//\aftergroup}}\def\CD@M#1/{\edef\CD@EH{#1}\ifx\CD@EH\empty\else\CD@L{%
\CD@fG#1}\expandafter\CD@M\fi}\catcode`\/=12 \def\CD@nG#1#2#3#4#5#6#7#8{%
\aftergroup\sdef\CD@L{#6\@name}\aftergroup{\CD@L{#2\@name}\if#2#4\aftergroup
\CD@CI\else\aftergroup\CD@BI\fi\CD@L{#1\@name}%
\aftergroup(\aftergroup#3\aftergroup,\aftergroup#5\aftergroup)\aftergroup}}%
\def\CD@oB#1#2#3#4{\expandafter\ifx\csname#1#2:#4\endcsname\relax\CD@y\CD@gB{%
arrow#3 "#4" undefined}\fi}\CD@rG\CD@VE{All five components must be defined
before an arrow.}\CD@rG\CD@SE{\CD@lG, unlike \string\HorizontalMap, is a
declaration.}\def\CD@b#1{\CD@YA{Arrows \string#1 etc could not be defined}%
\CD@VE}\def\CD@kG{\CD@YA{misplaced \CD@lG}\CD@SE}\def\newdiagramgrid#1#2#3{%
\CD@RC{cdgh@#1}{#2,],}
\CD@RC{cdgv@#1}{#3,],}}
\CD@tG\ifincommdiag\incommdiagtrue\incommdiagfalse\CD@tG\CD@@F\CD@IF\CD@HF
\newcount\CD@VA\CD@VA=0 \def\CD@yH{\CD@VA6 }\def\CD@OB{\CD@VA1 \global\CD@yA1
\CD@DE\CD@YF\empty}\def\CD@YF{}\def\CD@nB#1{\relax\CD@MD\edef\CD@vJ{#1}%
\begingroup\CD@rE\else\ifcase\CD@VA\ifmmode\else\CD@YG\CD@E0\fi\or\CD@cE5\or
\CD@YG\CD@F5\or\CD@YG\CD@B5\or\CD@YG\CD@B5\or\CD@YG\CD@C5\or\CD@cE7\or\CD@YG
\CD@D7\fi\fi\endgroup\xdef\CD@YF{#1}}\def\CD@pB#1#2#3#4#5{\relax\CD@MD\xdef
\CD@vJ{#4}\begingroup\ifnum\CD@VA<#1 \expandafter\CD@cE\ifcase\CD@VA0\or#2\or
#3\else#2\fi\else\ifnum\CD@VA<6 \CD@tJ\CD@YG\CD@B#2\else\CD@YG\CD@G#2\fi\fi
\endgroup\CD@DE\CD@YF\CD@vJ\ifincommdiag\let\CD@ZD#5\else\let\CD@ZD\CD@LK\fi}%
\def\CD@yI{\global\CD@yA=\ifnum\CD@VA<5 1\else2\fi\relax}\def\CD@OI{\CD@VA
\CD@yA}\def\CD@cE#1{\aftergroup\CD@VA\aftergroup#1\aftergroup\relax}\def
\CD@HH{\def\CD@nB##1{\relax}\let\CD@pB\CD@FH\let\CD@yH\relax\let\CD@OB\relax
\let\CD@yI\relax\let\CD@OI\relax}\def\CD@FH#1#2#3#4#5{\ifincommdiag\let\CD@ZD
#5\else\xdef\CD@vJ{#4}\let\CD@ZD\CD@LK\fi}\def\CD@YG#1{\aftergroup#1%
\aftergroup\relax\CD@cE}\def\CD@B{\CD@YE\CD@S\CD@ME\CD@Q}\def\CD@G{\CD@YE{%
\CD@yC\CD@S}\CD@XE\CD@QD\CD@Q}\def\CD@F{\CD@YE{*\CD@S}\CD@RE\clubsuit\CD@Q}%
\def\CD@C{\CD@YE{\CD@S*\CD@S}\CD@RE\CD@Q\clubsuit\CD@Q}\def\CD@D{\CD@YE\CD@EC
\CD@TE\\}\def\CD@E{\CD@YE\CD@nC\CD@QE\CD@k}\def\CD@LK{\CD@YA{\CD@vJ\space
ignored \CD@dH}\CD@WE}\def\CD@FE{}\def\CD@d{\CD@YA{maps must never be enclosed
in braces}\CD@OE}\def\CD@dH{outside diagram}\def\CD@FC{\string\HonV, \string
\VonH\space and \string\HmeetV}\CD@rG\CD@ME{The way that horizontal and
vertical arrows are terminated implicitly means\CD@uG that they cannot be
mixed with each other or with \CD@FC.}\CD@rG\CD@XE{\string\pile\space is for
parallel horizontal arrows; verticals can just be put together in\CD@uG a cell%
. \CD@FC\space are not meaningful in a \string\pile.}\CD@rG\CD@RE{The
horizontal maps must point to an object, not each other (I've put in\CD@uG one
which you're unlikely to want). Use \string\pile\space if you want them
parallel.}\CD@rG\CD@TE{Parallel horizontal arrows must be in separate layers
of a \string\pile.}\CD@rG\CD@QE{Horizontal arrows may be used \CD@dH s, but
must still be in maths.}\CD@rG\CD@WE{Vertical arrows, \CD@FC\space\CD@dH s don%
't know where\CD@uG where to terminate.}\CD@rG\CD@OE{This prevents them from
stretching correctly.}\def\CD@YE#1{\CD@YA{"#1" inserted \ifx\CD@YF\empty
before \CD@vJ\else between \CD@YF\ifx\CD@YF\CD@vJ s\else\space and \CD@vJ\fi
\fi}}\count@=\year\multiply\count@12 \advance\count@\month\ifnum\count@>24391
\expandafter\endinput\fi\def
\Horizontal@Map{\CD@nB{horizontal map}\CD@LC\CD@TJ\CD@qD}\def\CD@TJ{\CD@GB-%
9999 \let\CD@ZD\CD@XD\ifincommdiag\else\CD@cJ\ifinpile\else\skip2\z@ plus 1.5%
\CD@VK minus .5\CD@UK\skip4\skip2 \fi\fi\let\CD@kD\@fillh\CD@nF{fill@dot}{rf:%
.}}\def\Vector@Map{\CD@HK4}\def\Slant@Map{\CD@HK{\CD@EF255\else6\fi}}\def
\Slope@Map{\CD@HK\CD@OC}\def\CD@HK#1#2#3#4#5#6{\CD@LC\def\CD@WK{2}\def\CD@aK{%
2}\def\CD@ZK{1}\def\CD@bK{1}\let\Horizontal@Map\CD@nI\def\CD@OG{#1}\def\CD@NI
{\CD@U#2#3#4#5#6}}\def\CD@nI{\CD@TJ\CD@JB\let\CD@ZD\CD@TD\CD@qD}\CD@tG\CD@pE
\CD@rA\CD@qA\CD@rA\def\cds@missives{\CD@rA}\def\CD@TD{\CD@vE\let\CD@OG\CD@OC
\CD@x\CD@zE\CD@WF\fi\setbox0\hbox{\incommdiagfalse\CD@HI}\CD@pE\CD@aD\else
\global\CD@YC\CD@bD\fi\ifvoid6 \ifvoid7 \CD@eE\fi\fi\CD@zE\else\CD@BD\global
\CD@YC\let\CD@CG\CD@IH\CD@YD\fi\else\CD@NI\CD@MI\global\CD@YC\CD@YD\fi}\def
\CD@LC{\begingroup\dimen1=\MapShortFall\dimen2=\CD@RG\dimen5=\MapShortFall
\setbox3=\box\voidb@x\setbox6=\box\voidb@x\setbox7=\box\voidb@x\CD@pD
\mathsurround\z@\skip2\z@ plus1fill minus 1000pt\skip4\skip2 \CD@TB}\CD@tG
\CD@tE\CD@UB\CD@TB\def\CD@U#1#2#3#4#5{\let\CD@oJ#1\let\CD@iD#2\let\CD@QG#3%
\let\CD@jD#4\let\CD@LE#5\CD@TB\ifx\CD@iD\CD@jD\CD@UB\fi}\def\CD@qD#1#2#3#4#5{%
\CD@U#1#2#3#4#5\CD@tD}\def\Vertical@Map{\CD@pB433{vertical map}\CD@cD\CD@LC
\CD@GB-9995 \let\CD@kD\@fillv\CD@nF{fill@dot}{df:.}\CD@qD}\def\break@args{%
\def\CD@tD{\CD@ZD}\CD@ZD\endgroup\aftergroup\CD@FE}\def\CD@MJ{\setbox1=\CD@oJ
\setbox5=\CD@LE\ifvoid3 \ifx\CD@QG\null\else\setbox3=\CD@QG\fi\fi\CD@@G2%
\CD@iD\CD@@G4\CD@jD}\def\CD@pF#1{\ifvoid1\else\CD@oF1#1\fi\ifvoid2\else\CD@oF
2#1\fi\ifvoid3\else\CD@oF3#1\fi\ifvoid4\else\CD@oF4#1\fi\ifvoid5\else\CD@oF5#%
1\fi} \def\CD@oF#1#2{\setbox#1\vbox{\offinterlineskip\box#1\dimen@\prevdepth
\advance\dimen@-#2\relax\setbox0\null\dp0\dimen@\ht0-\dimen@\box0}}\def\CD@@G
#1#2{\ifx#2\CD@kD\setbox#1=\box\voidb@x\else\setbox#1=#2\def#2{\xleaders\box#%
1}\fi}\CD@ZA\CD@BK{\string\HorizontalMap, \string\VerticalMap\space and
\string\DiagonalMap\CD@uG are obsolete - use \CD@lG\space to pre-define maps}%
\def\HorizontalMap#1#2#3#4#5{\CD@BK\CD@nB{old horizontal map}\CD@LC\CD@TJ\def
\CD@oJ{\CD@UH{#1}}\CD@SH\CD@iD{#2}\def\CD@QG{\CD@UH{#3}}\CD@SH\CD@jD{#4}\def
\CD@LE{\CD@UH{#5}}\CD@tD}\def\VerticalMap#1#2#3#4#5{\CD@BK\CD@pB433{vertical
map}\CD@cD\CD@LC\CD@GB-9995 \let\CD@kD\@fillv\def\CD@oJ{\CD@GG{#1}}\CD@VH
\CD@iD{#2}\def\CD@QG{\CD@GG{#3}}\CD@VH\CD@jD{#4}\def\CD@LE{\CD@GG{#5}}\CD@tD}%
\def\DiagonalMap#1#2#3#4#5{\CD@BK\CD@LC\def\CD@OG{4}\let\CD@kD\CD@qK\let
\CD@ZD\CD@YD\def\CD@WK{2}\def\CD@aK{2}\def\CD@ZK{1}\def\CD@bK{1}\def\CD@QG{%
\CD@vF{#3}}\ifPositiveGradient\let\mv\raise\def\CD@oJ{\CD@vF{#5}}\def\CD@iD{%
\CD@vF{#4}}\def\CD@jD{\CD@vF{#2}}\def\CD@LE{\CD@vF{#1}}\else\let\mv\lower\def
\CD@oJ{\CD@vF{#1}}\def\CD@iD{\CD@vF{#2}}\def\CD@jD{\CD@vF{#4}}\def\CD@LE{%
\CD@vF{#5}}\fi\CD@tD}\def\CD@aE{-}\def\CD@AD{\empty}\def\CD@SH{\CD@EG\CD@bE
\CD@aE\@fillh}\def\CD@VH{\CD@EG\CD@MK\CD@KK\@fillv}\def\CD@EG#1#2#3#4#5{\def
\CD@CH{#5}\ifx\CD@CH#2\let#4#3\else\let#4\null\ifx\CD@CH\empty\else\ifx\CD@CH
\CD@AD\else\let#4\CD@CH\fi\fi\fi}\def\CD@UH#1{\hbox{\mathsurround\z@
\offinterlineskip\def\CD@CH{#1}\ifx\CD@CH\empty\else\ifx\CD@CH\CD@AD\else
\CD@k\mkern-1.5mu{\CD@CH}\mkern-1.5mu\CD@ND\fi\fi}}\def\CD@yD#1#2{\setbox#1=%
\hbox\bgroup\setbox0=\hbox{\CD@k\labelstyle()\CD@ND}
\setbox1=\null\ht1\ht0\dp1\dp0\box1 \kern.1\CD@zC\CD@k\bgroup\labelstyle
\aftergroup\CD@LD\CD@xD}\def\CD@LD{\CD@ND\kern.1\CD@zC\egroup\CD@tD}\def
\CD@xD{\futurelet\CD@EH\CD@mJ}\def\CD@mJ{
\catcase\bgroup:\CD@v;\catcase\egroup:\missing@label;\catcase\space:\CD@TF;%
\tokcase[:\CD@XF;
\default:\CD@zJ;\endswitch}\def\CD@v{\let\CD@MD\CD@c\let\CD@CH}\def\CD@zJ#1{%
\let\CD@UF\egroup{\let\actually@braces@missing@around@macro@in@label\CD@ZH
\let\CD@MD\CD@xC\let\CD@UF\CD@VF#1%
\actually@braces@missing@around@macro@in@label}\CD@UF}\def
\actually@braces@missing@around@macro@in@label{\let\CD@CH=}\def\missing@label
{\egroup\CD@YA{missing label}\CD@PE}\def\CD@xC{\egroup\missing@label}\outer
\def\CD@ZH{}\def\CD@UF{}\def\CD@VF{\CD@wC\CD@UF}\def\CD@MD{}\def\CD@XF{\let
\CD@N\CD@xD\get@square@arg\CD@AE}\CD@rG\CD@PE{The text which has just been
read is not allowed within map labels.}\def\CD@c{\egroup\CD@YA{missing \CD@yC
\space inserted after label}\CD@PE}\def\upper@label{\CD@oD\CD@yD6}\def
\lower@label{\def\positional@{\CD@@A\break@args}\CD@yD7}\def\middle@label{%
\CD@yD3}\CD@tG\CD@yE\CD@pD\CD@oD\def\CD@iF{\ifPositiveGradient\CD@tJ
\expandafter\upper@label\else\expandafter\lower@label\fi}\def\CD@iI{%
\ifPositiveGradient\CD@tJ\expandafter\lower@label\else\expandafter
\upper@label\fi}\def\positional@{\CD@gB{labels as positional arguments are
obsolete}\CD@yE\CD@tJ\expandafter\upper@label\else\expandafter\lower@label\fi
-}\def\CD@tD{\futurelet\CD@EH\switch@arg}\def\eat@space{\afterassignment
\CD@tD\let\CD@EH= }\def\CD@TF{\afterassignment\CD@xD\let\CD@EH= }\def\CD@BC{%
\get@round@pair\CD@uD}\def\CD@uD#1#2{\def\CD@WK{#1}\def\CD@aK{#2}\CD@tD}\def
\optional@{\let\CD@N\CD@tD\get@square@arg\CD@AE}\def\CD@JJ.{\CD@sC\CD@tD}\def
\CD@sC{\let\CD@iD\fill@dot\let\CD@jD\fill@dot\def\CD@MI{\let\CD@iD\dfdot\let
\CD@jD\dfdot}}\def\CD@MI{}\def\CD@@E#1,{\CD@nH#1,\begingroup\ifx\@name\CD@RD
\CD@FF\aftergroup\CD@e\fi\aftergroup\CD@jC\else\expandafter\def\expandafter
\CD@RF\expandafter{\csname\@name\endcsname}\expandafter\CD@vD\CD@RF\CD@KD\ifx
\CD@RF\empty\aftergroup\CD@pC\expandafter\aftergroup\csname\CD@FB\@name
\endcsname\expandafter\aftergroup\csname\CD@FB @\@name\endcsname\else\gdef
\CD@GE{#1}\CD@gB{\string\relax\space inserted before `[\CD@GE'}\message{(I was
trying to read this as a \CD@tA\ option.)}\aftergroup\CD@H\fi\fi\endgroup}%
\def\CD@vD#1#2\CD@KD{\def\CD@RF{#2}}\def\CD@jC{\let\CD@CH\CD@N\let\CD@N\relax
\CD@CH}\def\CD@H#1],{
\CD@jC\relax\def\CD@RF{#1}\ifx\CD@RF\empty\def\CD@RF{[\CD@GE]}%
\else\def\CD@RF{[\CD@GE,#1]}
\fi\CD@RF}\def\CD@pC#1#2{\ifx#2\CD@qK\ifx#1\CD@qK\CD@gB{option `\@name'
undefined}\else#1\fi\else\CD@FF\expandafter#2\CD@GK\CD@PK\else\CD@QK\fi\fi
\CD@DH}\CD@tG\CD@FF\CD@QK\CD@PK\def\CD@nH#1,{\CD@FF\ifx\CD@GK\CD@qK\CD@e\else
\expandafter\CD@oH\CD@GK,#1,(,),(,)[]%
\fi\fi\CD@FF\else\CD@mH#1==,\fi}\def\CD@e{\CD@gB{option `\@name' needs (x,y)
value}\CD@PK\let\@name\empty}\def\CD@mH#1=#2=#3,{\def\@name{#1}\def\CD@GK{#2}%
\def\CD@RF{#3}\ifx\CD@RF\empty\let\CD@GK\CD@qK\fi}%
\def\CD@oH#1(#2,#3)#4,(#5,#6)#7[]{\def\CD@GK{{#2}{#3}}\def\CD@RF{#1#4#5#6}%
\ifx\CD@RF\empty\def\CD@RF{#7}\ifx\CD@RF\empty\CD@e\fi\else\CD@e\fi}\def
\CD@FB{cds@}\let\CD@N\relax\def\CD@zD#1{\ifx\CD@GK\CD@qK\CD@gB{option `\@name
' needs a value}\else#1\CD@GK\relax\fi}\def\CD@BE#1#2{\ifx\CD@GK\CD@qK#1#2%
\relax\else#1\CD@GK\relax\fi}\def\cds@@showpair#1#2{\message{x=#1,y=#2}}\def
\cds@@diagonalbase#1#2{\edef\CD@ZK{#1}\edef\CD@bK{#2}}\def\CD@DI#1{\def\CD@CH
{#1}\CD@nF{@x}{cdps@#1}\ifx\CD@CH\empty\CD@f\CD@CH{cannot be used}\else\ifx
\CD@CH\relax\CD@f\CD@CH{unknown}\else\let\CD@IK\@x\fi\fi}\def\CD@f#1#2{\CD@gB
{PostScript translator `#1' #2}}\def\CD@PH{}\def\CD@PJ{\CD@fA\edef\CD@PH{%
\noexpand\CD@KB{\@name\space ignored within maths}}}\def\diagramstyle{\CD@cJ
\let\CD@N\relax\CD@CF\CD@AE\CD@AE}\CD@tG\CD@sE
\CD@SB\CD@RB\CD@tG\CD@qE\CD@EB\CD@DB\CD@tG\CD@oE\CD@pA\CD@oA\CD@tG\CD@iE
\CD@HA\CD@GA\CD@HA\CD@tG\CD@jE\CD@JA\CD@IA\CD@tG\CD@kE\CD@LA\CD@KA\CD@tG
\CD@EF\CD@DK\CD@CK\CD@tG\CD@rE\CD@JB\CD@IB\CD@tG\CD@mE\CD@gA\CD@fA\CD@tG
\CD@nE\CD@kA\CD@jA\CD@tG\CD@AF\CD@iG\CD@hG\CD@RC{cds@ }{}\CD@RC{cds@}{}\CD@RC
{cds@1em}{\CellSize1\CD@zC}\CD@RC{cds@1.5em}{\CellSize1.5\CD@zC}\CD@RC{cds@2%
em}{\CellSize2\CD@zC}\CD@RC{cds@2.5em}{\CellSize2.5\CD@zC}\CD@RC{cds@3em}{%
\CellSize3\CD@zC}\CD@RC{cds@3.5em}{\CellSize3.5\CD@zC}\CD@RC{cds@4em}{%
\CellSize4\CD@zC}\CD@RC{cds@4.5em}{\CellSize4.5\CD@zC}\CD@RC{cds@5em}{%
\CellSize5\CD@zC}\CD@RC{cds@6em}{\CellSize6\CD@zC}\CD@RC{cds@7em}{\CellSize7%
\CD@zC}\CD@RC{cds@8em}{\CellSize8\CD@zC}\def\cds@abut{\MapsAbut\dimen1\z@
\dimen5\z@}\def\cds@alignlabels{\CD@IA\CD@KA}\def\cds@amstex{\ifincommdiag
\CD@O\else\def\CD{\diagram[amstex]}
\fi\CD@T\catcode`\@\active}\def\cds@b{\let\CD@dB\CD@bB}\def\cds@balance{\let
\CD@hA\CD@AA}\let\cds@bottom\cds@b\def\cds@center{\cds@vcentre\cds@nobalance}%
\let\cds@centre\cds@center\def\cds@centerdisplay{\CD@HA\CD@PJ\cds@balance}%
\let\cds@centredisplay\cds@centerdisplay\def\cds@crab{\CD@BE\CD@DC{.5%
\PileSpacing}}\CD@RC{cds@crab-}{\CD@DC-.5\PileSpacing}\CD@RC{cds@crab+}{%
\CD@DC.5\PileSpacing}\CD@RC{cds@crab++}{\CD@DC1.5\PileSpacing}\CD@RC{cds@crab%
--}{\CD@DC-1.5\PileSpacing}\def\cds@defaultsize{\CD@BE{\let\CD@QC}{3em}\CD@NJ
}\def\cds@displayoneliner{\CD@DB}\let\cds@dotted\CD@sC\def\cds@dpi{\CD@RJ{1%
truein}}\def\cds@dpm{\CD@RJ{100truecm}}\let\CD@XA\CD@qK\def\cds@eqno{\let
\CD@XA\CD@GK\let\CD@EJ\empty}\def\cds@fixed{\CD@qA}\CD@tG\CD@fE\CD@J\CD@I\def
\cds@flushleft{\CD@I\CD@GA\CD@PJ\cds@nobalance\CD@BE\CD@nA\CD@nA}\def\cds@gap
{\CD@AJ\setbox3=\null\ht3=\CD@tI\dp3=\CD@sI\CD@BE{\wd3=}\MapShortFall} \def
\cds@grid{\ifx\CD@GK\CD@qK\let\h@grid\relax\let\v@grid\relax\else\CD@nF{%
h@grid}{cdgh@\CD@GK}\CD@nF{v@grid}{cdgv@\CD@GK}\ifx\h@grid\relax\CD@gB{%
unknown grid `\CD@GK'}\else\CD@WB\fi\fi}\let\h@grid\relax\let\v@grid\relax
\def\cds@gridx{\ifx\CD@GK\CD@qK\else\cds@grid\fi\let\CD@CH\h@grid\let\h@grid
\v@grid\let\v@grid\CD@CH}\def\cds@h{\CD@zD\DiagramCellHeight}\def\cds@hcenter
{\let\CD@hA\CD@aA}\let\cds@hcentre\cds@hcenter\def\cds@heads{\CD@BE{\let
\CD@sJ}\CD@sJ\CD@@J\CD@vE\else\ifx\CD@sJ\CD@eF\else\CD@MC\fi\fi}\let
\cds@height\cds@h\let\cds@hmiddle\cds@balance\def\cds@htriangleheight{\CD@BE
\DiagramCellHeight\DiagramCellHeight\DiagramCellWidth1.73205%
\DiagramCellHeight}\def\cds@htrianglewidth{\CD@BE\DiagramCellWidth
\DiagramCellWidth\DiagramCellHeight.57735\DiagramCellWidth}\CD@tG\CD@zE\CD@eE
\CD@dE\CD@eE\def\cds@hug{\CD@eE} \def\cds@inline{\CD@gA\let\CD@PH\empty}\def
\cds@inlineoneliner{\CD@EB}\CD@RC{cds@l>}{\CD@zD{\let\CD@RG}\dimen2=\CD@RG}%
\def\cds@labelstyle{\CD@zD{\let\labelstyle}}\def\cds@landscape{\CD@kA}\def
\cds@large{\CellSize5\CD@zC}\let\CD@EJ\empty\def\CD@FJ{\refstepcounter{%
equation}\def\CD@XA{\hbox{\@eqnnum}}}\def\cds@LaTeXeqno{\let\CD@EJ\CD@FJ}\def
\cds@lefteqno{\CD@pA}\def\cds@leftflush{\cds@flushleft\CD@J}\def
\cds@leftshortfall{\CD@zD{\dimen1 }}\def\cds@lowershortfall{%
\ifPositiveGradient\cds@leftshortfall\else\cds@rightshortfall\fi}\def
\cds@loose{\CD@VB}\def\cds@midhshaft{\CD@JA}\def\cds@midshaft{\CD@JA}\def
\cds@midvshaft{\CD@LA}\def\cds@moreoptions{\CD@@A}\let\cds@nobalance
\cds@hcenter\def\cds@nohcheck{\CD@HH}\def\cds@nohug{\CD@dE} \def
\cds@nooptions{\def\CD@aC{\CD@WD}}\let\cds@noorigin\cds@nobalance\def
\cds@nopixel{\CD@@I4\CD@XH\CD@cJ}\def\cds@UO{\CD@oK\global\let\CD@n\empty}%
\def\cds@UglyObsolete{\cds@UO\let\cds@PS\empty}\def\CD@rK#1{\CD@gB{option `#1%
' renamed as `UglyObsolete'}}\def\cds@noPostScript{\CD@rK{noPostScript}}\def
\cds@noPS{\CD@rK{noPostScript}}\def\cds@notextflow{\CD@RB}\def\cds@noTPIC{%
\CD@CK}\def\cds@objectstyle{\CD@zD{\let\objectstyle}}\def\cds@origin{\let
\CD@hA\CD@iB}\def\cds@p{\CD@zD\PileSpacing}\let\cds@pilespacing\cds@p\def
\cds@pixelsize{\CD@zD\CD@@I\CD@gI}\def\cds@portrait{\CD@jA}\def
\cds@PostScript{\CD@nK\global\let\CD@n\empty\CD@BE\CD@DI\empty}\def\cds@PS{%
\CD@nK\global\let\CD@n\empty}\CD@GF\CD@n{\typeout{\CD@tA: try the PostScript
option for better results}}\def\cds@repositionpullbacks{\let\make@pbk\CD@fH
\let\CD@qH\CD@pH}\def\cds@righteqno{\CD@oA}\def\cds@rightshortfall{\CD@zD{%
\dimen5 }}\def\cds@ruleaxis{\CD@zD{\let\axisheight}}\def\cds@cmex{\let\CD@GG
\CD@sB\let\CD@QJ\CD@CJ}\def\cds@s{\cds@height\DiagramCellWidth
\DiagramCellHeight}\def\cds@scriptlabels{\let\labelstyle\scriptstyle}\def
\cds@shortfall{\CD@zD\MapShortFall\dimen1\MapShortFall\dimen5\MapShortFall}%
\def\cds@showfirstpass{\CD@BE{\let\CD@nD}\z@}\def\cds@silent{\def\CD@KB##1{}%
\def\CD@gB##1{}}\let\cds@size\cds@s\def\cds@small{\CellSize2\CD@zC}\def
\cds@snake{\CD@BE\CD@eJ\z@}\def\cds@t{\let\CD@dB\CD@fB}\def\cds@textflow{%
\CD@SB\CD@PJ}\def\cds@thick{\let\CD@rF\tenlnw\CD@LF\CD@NC\CD@BE\MapBreadth{2%
\CD@LF}\CD@@J}\def\cds@thin{\let\CD@rF\tenln\CD@BE\MapBreadth{\CD@NC}\CD@@J}%
\def\cds@tight{\CD@WB}\let\cds@top\cds@t\def\cds@TPIC{\CD@DK}\def
\cds@uppershortfall{\ifPositiveGradient\cds@rightshortfall\else
\cds@leftshortfall\fi}\def\cds@vcenter{\let\CD@dB\CD@cB}\let\cds@vcentre
\cds@vcenter\def\cds@vtriangleheight{\CD@BE\DiagramCellHeight
\DiagramCellHeight\DiagramCellWidth.577035\DiagramCellHeight}\def
\cds@vtrianglewidth{\CD@BE\DiagramCellWidth\DiagramCellWidth
\DiagramCellHeight1.73205\DiagramCellWidth}\def\cds@vmiddle{\let\CD@dB\CD@eB}%
\def\cds@w{\CD@zD\DiagramCellWidth}\let\cds@width\cds@w\def\diagram{\relax
\protect\CD@bC}\def\enddiagram{\protect\CD@SG}\def\CD@bC{\CD@g\CD@uI
\incommdiagtrue\edef\CD@wI{\the\CD@NB}\global\CD@NB\z@\boxmaxdepth\maxdimen
\everycr{}\CD@sK\everymath{}\everyhbox{}\ifx\pdfsyncstop\CD@qK\else
\pdfsyncstop\fi\CD@aC}\def\CD@aC{\CD@y\let\CD@N\CD@ZC\CD@CF\CD@AE\CD@WD}\def
\CD@ZC{\CD@gE\expandafter\CD@aC\else\expandafter\CD@WD\fi}\def\CD@WD{\let
\CD@EH\relax\CD@nE\CD@vE\else\CD@hK\else\CD@KB{landscape ignored without
PostScript}\CD@jA\fi\fi\fi\CD@EJ\setbox2=\vbox\bgroup\CD@JF\CD@VD}\def\CD@cH{%
\CD@nE\CD@fB\else\CD@dB\fi\CD@hA\nointerlineskip\setbox0=\null\ht0-\CD@pI\dp0%
\CD@pI\wd0\CD@kI\box0 \global\CD@QA\CD@kF\global\CD@yA\CD@XB\ifx\CD@NK\CD@qK
\global\CD@RA\CD@kF\else\global\CD@RA\CD@NK\fi\egroup\CD@zF\CD@nE\setbox2=%
\hbox to\dp2{\vrule height\wd2 depth\CD@QA width\z@\global\CD@QA\ht2\ht2\z@
\dp2\z@\wd2\z@\CD@hK\CD@tK{q 0 1 -1 0 0 0 cm}\else\global\CD@iG\CD@IK{0 1
bturn}\fi\box2\CD@gK\hss}\CD@DB\fi\ifnum\CD@yA=1 \else\CD@DB\fi\global
\@ignorefalse\CD@mE\leavevmode\fi\ifvmode\CD@TA\else\ifmmode\CD@PH\CD@GI\else
\CD@qE\CD@gA\fi\ifinner\CD@gA\fi\CD@mE\CD@GI\else\CD@sE\CD@QB\else\CD@TA\fi
\fi\fi\fi\CD@dD}\def\CD@dD{\global\CD@NB\CD@wI\relax\CD@xE\global\CD@ID\else
\aftergroup\CD@mC\fi\if@ignore\aftergroup\ignorespaces\fi\CD@wC\ignorespaces}%
\def\CD@fB{\advance\CD@pI\dimen1\relax}\def\CD@eB{\advance\CD@pI.5\dimen1%
\relax}\def\CD@bB{}\def\CD@cB{\CD@fB\advance\CD@pI\CD@YB\divide\CD@pI2
\advance\CD@pI-\axisheight\relax}\def\CD@aA{}\def\CD@iB{\CD@kF\z@}\def\CD@AA{%
\ifdim\dimen2>\CD@kF\CD@kF\dimen2 \else\dimen2\CD@kF\CD@kI\dimen0 \advance
\CD@kI\dimen2 \fi}\def\CD@QB{\skip0\z@\relax\loop\skip1\lastskip\ifdim\skip1>%
\z@\unskip\advance\skip0\skip1 \repeat\vadjust{\prevdepth\dp\strutbox\penalty
\predisplaypenalty\vskip\abovedisplayskip\CD@UA\penalty\postdisplaypenalty
\vskip\belowdisplayskip}\ifdim\skip0=\z@\else\hskip\skip0 \global\@ignoretrue
\fi}\def\CD@TA{\CD@LG\kern-\displayindent\CD@UA\CD@LG\global\@ignoretrue}\def
\CD@UA{\hbox to\hsize{\CD@fE\ifdim\CD@RA=\z@\else\advance\CD@QA-\CD@RA\setbox
2=\hbox{\kern\CD@RA\box2}\fi\fi\setbox1=\hbox{\ifx\CD@XA\CD@qK\else\CD@k
\CD@XA\CD@ND\fi}\CD@oE\CD@iE\else\advance\CD@QA\wd1 \fi\wd1\z@\box1 \fi\dimen
0\wd2 \advance\dimen0\wd1 \advance\dimen0-\hsize\ifdim\dimen0>-\CD@nA\CD@HA
\fi\advance\dimen0\CD@QA\ifdim\dimen0>\z@\CD@KB{wider than the page by \the
\dimen0 }\CD@HA\fi\CD@iE\hss\else\CD@V\CD@QA\CD@nA\fi\CD@GI\hss\kern-\wd1\box
1 }}\def\CD@GI{\CD@AF\CD@@F\else\CD@SC\global\CD@hG\fi\fi\kern\CD@QA\box2 }%
\CD@tG\CD@wE\CD@YC\CD@XC\def\CD@JF{\CD@cJ\ifdim\DiagramCellHeight=-\maxdimen
\DiagramCellHeight\CD@QC\fi\ifdim\DiagramCellWidth=-\maxdimen
\DiagramCellWidth\CD@QC\fi\global\CD@XC\CD@IF\let\CD@FE\empty\let\CD@z\CD@Q
\let\overprint\CD@eH\let\CD@s\CD@rJ\let\enddiagram\CD@ED\let\\\CD@cC\let\par
\CD@jH\let\CD@MD\empty\let\switch@arg\CD@PB\let\shift\CD@iA\baselineskip
\DiagramCellHeight\lineskip\z@\lineskiplimit\z@\mathsurround\z@\tabskip\z@
\CD@OB}\def\CD@VD{\penalty-123 \begingroup\CD@jA\aftergroup\CD@K\halign
\bgroup\global\advance\CD@NB1 \vadjust{\penalty1}\global\CD@FA\z@\CD@OB\CD@j#%
#\CD@DD\CD@Q\CD@Q\CD@OI\CD@j##\CD@DD\cr}\def\CD@ED{\CD@MD\CD@GD\crcr\egroup
\global\CD@JD\endgroup}\def\CD@j{\global\advance\CD@FA1 \futurelet\CD@EH\CD@i
}\def\CD@i{\ifx\CD@EH\CD@DD\CD@tJ\hskip1sp plus 1fil \relax\let\CD@DD\relax
\CD@vI\else\hfil\CD@k\objectstyle\let\CD@FE\CD@d\fi}\def\CD@DD{\CD@MD\relax
\CD@yI\CD@vI\global\CD@QA\CD@iA\penalty-9993 \CD@ND\hfil\null\kern-2\CD@QA
\null}\def\CD@cC{\cr}\def\across#1{\span\omit\mscount=#1 \global\advance
\CD@FA\mscount\global\advance\CD@FA\m@ne\CD@sF\ifnum\mscount>2 \CD@fJ\repeat
\ignorespaces}\def\CD@fJ{\relax\span\omit\advance\mscount\m@ne}\def\CD@qJ{%
\ifincommdiag\ifx\CD@iD\@fillh\ifx\CD@jD\@fillh\ifdim\dimen3>\z@\else\ifdim
\dimen2>93\CD@@I\ifdim\dimen2>18\p@\ifdim\CD@LF>\z@\count@\CD@bJ\advance
\count@\m@ne\ifnum\count@<\z@\count@20\let\CD@aJ\CD@uJ\fi\xdef\CD@bJ{\the
\count@}\fi\fi\fi\fi\fi\fi\fi}\def\CD@cG#1{\vrule\horizhtdp width#1\dimen@
\kern2\dimen@}\def\CD@uJ{\rlap{\dimen@\CD@@I\CD@V\dimen@{.182\p@}\CD@zH
\dimen@\advance\CD@tI\dimen@\CD@cG0\CD@cG0\CD@cG2\CD@cG6\CD@cG6\CD@cG2\CD@cG0%
\CD@cG0\CD@cG2\CD@cG6\CD@cG0\CD@cG0\CD@cG2\CD@cG2\CD@cG6\CD@cG0\CD@cG0\CD@cG2%
\CD@cG6\CD@cG2\CD@cG2\CD@cG0\CD@cG0}}\def\CD@bJ{10}\def\CD@aJ{}\def\CD@XD{%
\CD@gE\CD@TB\fi\CD@x\CD@WF\CD@HI}\def\CD@x{\CD@QJ\CD@DC\CD@MJ\ifdim\CD@DC=\z@
\else\CD@pF\CD@DC\fi\ifvoid3 \setbox3=\null\ht3\CD@tI\dp3\CD@sI\else\CD@V{\ht
3}\CD@tI\CD@V{\dp3}\CD@sI\fi\dimen3=.5\wd3 \ifdim\dimen3=\z@\CD@tE\else\dimen
3-\CD@XH\fi\else\CD@TB\fi\CD@V{\dimen2}{\wd7}\CD@V{\dimen2}{\wd6}\CD@qJ
\advance\dimen2-2\dimen3 \dimen4.5\dimen2 \dimen2\dimen4 \advance\dimen2%
\CD@eJ\advance\dimen4-\CD@eJ\advance\dimen2-\wd1 \advance\dimen4-\wd5 \ifvoid
2 \else\CD@V{\ht3}{\ht2}\CD@V{\dp3}{\dp2}\CD@V{\dimen2}{\wd2}\fi\ifvoid4 \else
\CD@V{\ht3}{\ht4}\CD@V{\dp3}{\dp4}\CD@V{\dimen4}{\wd4}\fi\advance\skip2\dimen
2 \advance\skip4\dimen4 \CD@tE\advance\skip2\skip4 \dimen0\dimen5 \advance
\dimen0\wd5 \skip3-\skip4 \advance\skip3-\dimen0 \let\CD@jD\empty\else\skip3%
\z@\relax\dimen0\z@\fi}\def\CD@WF{\offinterlineskip\lineskip.2\CD@zC\ifvoid6
\else\setbox3=\vbox{\hbox to2\dimen3{\hss\box6\hss}\box3}\fi\ifvoid7 \else
\setbox3=\vtop{\box3 \hbox to2\dimen3{\hss\box7\hss}}\fi}\def\CD@HI{\kern
\dimen1 \box1 \CD@aJ\CD@iD\hskip\skip2 \kern\dimen0 \ifincommdiag\CD@jE
\penalty1\fi\kern\dimen3 \penalty\CD@GB\hskip\skip3 \null\kern-\dimen3 \else
\hskip\skip3 \fi\box3 \CD@jD\hskip\skip4 \box5 \kern\dimen5}\def\CD@MF{\ifnum
\CD@LH>\CD@TC\CD@V{\dimen1}\objectheight\CD@V{\dimen5}\objectheight\else\CD@V
{\dimen1}\objectwidth\CD@V{\dimen5}\objectwidth\fi}\def\CD@Y{\begingroup
\ifdim\dimen7=\z@\kern\dimen8 \else\ifdim\dimen6=\z@\kern\dimen9 \else\dimen5%
\dimen6 \dimen6\dimen9 \CD@KJ\dimen4\dimen2 \CD@dG{\dimen4}\dimen6\dimen5
\dimen7\dimen8 \CD@KJ\CD@iC{\dimen2}\ifdim\dimen2<\dimen4 \kern\dimen2 \else
\kern\dimen4 \fi\fi\fi\endgroup}\def\CD@jJ{\CD@JI\setbox\z@\hbox{\lower
\axisheight\hbox to\dimen2{\CD@DF\ifPositiveGradient\dimen8\ht\CD@MH\dimen9%
\CD@mI\else\dimen8\dp3 \dimen9\dimen1 \fi\else\dimen8 \ifPositiveGradient
\objectheight\else\z@\fi\dimen9\objectwidth\fi\advance\dimen8
\ifPositiveGradient-\fi\axisheight\CD@Y\unhbox\z@\CD@DF\ifPositiveGradient
\dimen8\dp3 \dimen9\dimen0 \else\dimen8\ht\CD@MH\dimen9\CD@mF\fi\else\dimen8
\ifPositiveGradient\z@\else\objectheight\fi\dimen9\objectwidth\fi\advance
\dimen8 \ifPositiveGradient\else-\fi\axisheight\CD@Y}}}\def\CD@bD{\dimen6
\CD@aK\DiagramCellHeight\dimen7 \CD@WK\DiagramCellWidth\CD@jJ
\ifPositiveGradient\advance\dimen7-\CD@ZK\DiagramCellWidth\else\dimen7 \CD@ZK
\DiagramCellWidth\dimen6\z@\fi\advance\dimen6-\CD@bK\DiagramCellHeight\CD@mK
\setbox0=\rlap{\kern-\dimen7 \lower\dimen6\box\z@}\ht0\z@\dp0\z@\raise
\axisheight\box0 }\def\CD@mK{\setbox0\hbox{\ht\z@\z@\dp\z@\z@\wd\z@\z@\CD@hK
\expandafter\CD@tK{q \CD@eK\space\CD@lK\space\CD@kK\space\CD@eK\space0 0 cm}%
\else\global\CD@iG\CD@eD{\the\CD@TC\space\ifPositiveGradient\else-\fi\the
\CD@LH\space bturn}\fi\box\z@\CD@gK}}\def\CD@vB{\advance\CD@hF-\CD@mI\CD@wJ
\CD@hF\advance\CD@wJ\CD@hI\ifvoid\CD@sH\ifdim\CD@wJ<.1em\ifnum\CD@gD=\@m\else
\CD@aG h\CD@wJ<.1em:objects overprint:\CD@FA\CD@gD\fi\fi\else\ifhbox\CD@sH
\CD@SK\else\CD@TK\fi\advance\CD@wJ\CD@mI\CD@bH{-\CD@mI}{\box\CD@sH}{\CD@wJ}%
\z@\fi\CD@hF-\CD@mF\CD@gD\CD@FA\CD@hI\z@}\def\CD@SK{\setbox\CD@sH=\hbox{%
\unhbox\CD@sH\unskip\unpenalty}\setbox\CD@tH=\hbox{\unhbox\CD@tH\unskip
\unpenalty}\setbox\CD@sH=\hbox to\CD@wJ{\CD@OA\wd\CD@sH\unhbox\CD@sH\CD@PA
\lastkern\unkern\ifdim\CD@PA=\z@\CD@UB\advance\CD@OA-\wd\CD@tH\else\CD@TB\fi
\ifnum\lastpenalty=\z@\else\CD@JA\unpenalty\fi\kern\CD@PA\ifdim\CD@hF<\CD@OA
\CD@JA\fi\ifdim\CD@hI<\wd\CD@tH\CD@JA\fi\CD@jE\CD@hI\CD@wJ\advance\CD@hI-%
\CD@OA\advance\CD@hI\wd\CD@tH\ifdim\CD@hI<2\wd\CD@tH\CD@aG h\CD@hI<2\wd\CD@tH
:arrow too short:\CD@FA\CD@gD\fi\divide\CD@hI\tw@\CD@hF\CD@wJ\advance\CD@hF-%
\CD@hI\fi\CD@tE\kern-\CD@hI\fi\hbox to\CD@hI{\unhbox\CD@tH}\CD@HG}}\CD@tG
\ifinpile\inpiletrue\inpilefalse\inpilefalse\def\pile{\protect\CD@UJ\protect
\CD@uH}\def\CD@uH#1{\CD@l#1\CD@QD}\def\CD@UJ{\CD@nB{pile}\setbox0=\vtop
\bgroup\aftergroup\CD@lD\inpiletrue\let\CD@FE\empty\let\pile\CD@KF\let\CD@QD
\CD@PD\let\CD@GD\CD@FD\CD@yH\baselineskip.5\PileSpacing\lineskip.1\CD@zC
\relax\lineskiplimit\lineskip\mathsurround\z@\tabskip\z@\let\\\CD@wH}\def
\CD@l{\CD@DE\CD@YF\empty\halign\bgroup\hfil\CD@k\let\CD@FE\CD@d\let\\\CD@vH##%
\CD@MD\CD@ND\hfil\CD@Q\CD@R##\cr}\CD@rG\CD@NE{pile only allows one column.}%
\CD@rG\CD@UE{you left it out!}\def\CD@R{\CD@QD\CD@Q\relax\CD@YA{missing \CD@yC
\space inserted after \string\pile}\CD@NE}\def\CD@PD{\CD@MD\crcr\egroup
\egroup}\def\CD@GD{\CD@MD}\def\CD@FD{\CD@MD\relax\CD@QD\CD@YA{missing \CD@yC
\space inserted between \string\pile\space and \CD@HD}\CD@UE}\def\CD@QD{%
\CD@MD}\def\CD@lD{\vbox{\dimen1\dp0 \unvbox0 \setbox0=\lastbox\advance\dimen1%
\dp0 \nointerlineskip\box0 \nointerlineskip\setbox0=\null\dp0.5\dimen1\ht0-%
\dp0 \box0}\ifincommdiag\CD@tJ\penalty-9998 \fi\xdef\CD@YF{pile}}\def\CD@vH{%
\cr}\def\CD@wH{\noalign{\skip@\prevdepth\advance\skip@-\baselineskip
\prevdepth\skip@}}\def\CD@KF#1{#1}\def\CD@TK{\setbox\CD@sH=\vbox{\unvbox
\CD@sH\setbox1=\lastbox\setbox0=\box\voidb@x\CD@tF\setbox\CD@sH=\lastbox
\ifhbox\CD@sH\CD@rC\repeat\unvbox0 \global\CD@QA\CD@ZE}\CD@ZE\CD@QA}\def
\CD@rC{\CD@jE\setbox\CD@sH=\hbox{\unhbox\CD@sH\unskip\setbox\CD@sH=\lastbox
\unskip\unhbox\CD@sH}\ifdim\CD@wJ<\wd\CD@sH\CD@aG h\CD@wJ<\wd\CD@sH:arrow in
pile too short:\CD@FA\CD@gD\else\setbox\CD@sH=\hbox to\CD@wJ{\unhbox\CD@sH}%
\fi\else\CD@gJ\fi\setbox0=\vbox{\box\CD@sH\nointerlineskip\ifvoid0 \CD@tJ\box
1 \else\vskip\skip0 \unvbox0 \fi}\skip0=\lastskip\unskip}\def\CD@gJ{\penalty7
\noindent\unhbox\CD@sH\unskip\setbox\CD@sH=\lastbox\unskip\unhbox\CD@sH
\endgraf\setbox\CD@tH=\lastbox\unskip\setbox\CD@tH=\hbox{\CD@JG\unhbox\CD@tH
\unskip\unskip\unpenalty}\ifcase\prevgraf\cd@shouldnt P\or\ifdim\CD@wJ<\wd
\CD@tH\CD@aG h\CD@wJ<\wd\CD@sH:object in pile too wide:\CD@FA\CD@gD\setbox
\CD@sH=\hbox to\CD@wJ{\hss\unhbox\CD@tH\hss}\else\setbox\CD@sH=\hbox to\CD@wJ
{\hss\kern\CD@hF\unhbox\CD@tH\kern\CD@hI\hss}\fi\or\setbox\CD@sH=\lastbox
\unskip\CD@SK\else\cd@shouldnt Q\fi\unskip\unpenalty}\def\CD@cD{\CD@MJ\ifvoid
3 \setbox3=\null\ht3\axisheight\dp3-\ht3 \dimen3.5\CD@LF\else\dimen4\dp3
\dimen3.5\wd3 \setbox3=\CD@GG{\box3}\dp3\dimen4 \ifdim\ht3=-\dp3 \else\CD@TB
\fi\fi\dimen0\dimen3 \advance\dimen0-.5\CD@LF\setbox0\null\ht0\ht3\dp0\dp3\wd
0\wd3 \ifvoid6\else\setbox6\hbox{\unhbox6\kern\dimen0\kern2pt}\dimen0\wd6 \fi
\ifvoid7\else\setbox7\hbox{\kern2pt\kern\dimen3\unhbox7}\dimen3\wd7 \fi
\setbox3\hbox{\ifvoid6\else\kern-\dimen0\unhbox6\fi\unhbox3 \ifvoid7\else
\unhbox7\kern-\dimen3\fi}\ht3\ht0\dp3\dp0\wd3\wd0 \CD@tE\dimen4=\ht\CD@MH
\advance\dimen4\dp5 \advance\dimen4\dimen1 \let\CD@jD\empty\else\dimen4\ht3
\fi\setbox0\null\ht0\dimen4 \offinterlineskip\setbox8=\vbox spread2ex{\kern
\dimen5 \box1 \CD@iD\vfill\CD@tE\else\kern\CD@eJ\fi\box0}\ht8=\z@\setbox9=%
\vtop spread2ex{\kern-\ht3 \kern-\CD@eJ\box3 \CD@jD\vfill\box5 \kern\dimen1}%
\dp9=\z@\hskip\dimen0plus.0001fil \box9 \kern-\CD@LF\box8 \CD@kE\penalty2 \fi
\CD@tE\penalty1 \fi\kern\PileSpacing\kern-\PileSpacing\kern-.5\CD@LF\penalty
\CD@GB\null\kern\dimen3}\def\CD@cI{\ifhbox\CD@VA\CD@KB{clashing verticals}\ht
\CD@MH.5\dp\CD@VA\dp\CD@MH-\ht5 \CD@yB\ht\CD@MH\z@\dp\CD@MH\z@\fi\dimen1\dp
\CD@VA\CD@xA\prevgraf\unvbox\CD@VA\CD@wA\lastpenalty\unpenalty\setbox\CD@VA=%
\null\setbox\CD@lI=\hbox{\CD@JG\unhbox\CD@lI\unskip\unpenalty\dimen0\lastkern
\unkern\unkern\unkern\kern\dimen0 \CD@HG}\setbox\CD@lF=\hbox{\unhbox\CD@lF
\dimen0\lastkern\unkern\unkern\global\CD@QA\lastkern\unkern\kern\dimen0 }%
\CD@tF\ifnum\CD@xA>4 \CD@zI\repeat\unskip\unskip\advance\CD@mF.5\wd\CD@VA
\advance\CD@mF\wd\CD@lF\advance\CD@mI.5\wd\CD@VA\advance\CD@mI\wd\CD@lI\ifnum
\CD@FA=\CD@lA\CD@OA.5\wd\CD@VA\edef\CD@NK{\the\CD@OA}\fi\setbox\CD@VA=\hbox{%
\kern-\CD@mF\box\CD@lF\unhbox\CD@VA\box\CD@lI\kern-\CD@mI\penalty\CD@wA
\penalty\CD@NB}\ht\CD@VA\dimen1 \dp\CD@VA\z@\wd\CD@VA\CD@tB\CD@vB}\def\CD@zI{%
\ifdim\wd\CD@lF<\CD@QA\setbox\CD@lF=\hbox to\CD@QA{\CD@JG\unhbox\CD@lF}\fi
\advance\CD@xA\m@ne\setbox\CD@VA=\hbox{\box\CD@lF\unhbox\CD@VA}\unskip\setbox
\CD@lF=\lastbox\setbox\CD@lF=\hbox{\unhbox\CD@lF\unskip\unpenalty\dimen0%
\lastkern\unkern\unkern\global\CD@QA\lastkern\unkern\kern\dimen0 }}\def\CD@yB
{\dimen1\dp\CD@VA\ifhbox\CD@VA\CD@xB\else\CD@zB\fi\setbox\CD@VA=\vbox{%
\penalty\CD@NB}\dp\CD@VA-\dp\CD@MH\wd\CD@VA\CD@tB}\def\CD@zB{\unvbox\CD@VA
\CD@wA\lastpenalty\unpenalty\ifdim\dimen1<\ht\CD@MH\CD@aG v\dimen1<\ht\CD@MH:%
rows overprint:\CD@NB\CD@wA\fi}\def\CD@xB{\dimen0=\ht\CD@VA\setbox\CD@VA=%
\hbox\bgroup\advance\dimen1-\ht\CD@MH\unhbox\CD@VA\CD@xA\lastpenalty
\unpenalty\CD@wA\lastpenalty\unpenalty\global\CD@RA-\lastkern\unkern\setbox0=%
\lastbox\CD@tF\setbox\CD@VA=\hbox{\box0\unhbox\CD@VA}\setbox0=\lastbox\ifhbox
0 \CD@kJ\repeat\global\CD@SA-\lastkern\unkern\global\CD@QA\CD@JK\unhbox\CD@VA
\egroup\CD@JK\CD@QA\CD@bH{\CD@SA}{\box\CD@VA}{\CD@RA}{\dimen1}}\def\CD@kJ{%
\setbox0=\hbox to\wd0\bgroup\unhbox0 \unskip\unpenalty\dimen7\lastkern\unkern
\ifnum\lastpenalty=1 \unpenalty\CD@UB\else\CD@TB\fi\ifnum\lastpenalty=2
\unpenalty\dimen2.5\dimen0\advance\dimen2-.5\dimen1\advance\dimen2-%
\axisheight\else\dimen2\z@\fi\setbox0=\lastbox\dimen6\lastkern\unkern\setbox1%
=\lastbox\setbox0=\vbox{\unvbox0 \CD@tE\kern-\dimen1 \else\ifdim\dimen2=\z@
\else\kern\dimen2 \fi\fi}\ifdim\dimen0<\ht0 \CD@aG v\dimen0<\ht0:upper part of
vertical too short:{\CD@tE\CD@NB\else\CD@wA\fi}\CD@xA\else\setbox0=\vbox to%
\dimen0{\unvbox0}\fi\setbox1=\vtop{\unvbox1}\ifdim\dimen1<\dp1 \CD@aG v\dimen
1<\dp1:lower part of vertical too short:\CD@NB\CD@wA\else\setbox1=\vtop to%
\dimen1{\ifdim\dimen2=\z@\else\kern-\dimen2 \fi\unvbox1 }\fi\box1 \kern\dimen
6 \box0 \kern\dimen7 \CD@HG\global\CD@QA\CD@JK\egroup\CD@JK\CD@QA\relax}%
\countdef\CD@u=14 \newcount\CD@CA\newcount\CD@XB\newcount\CD@NB\let\CD@LB
\insc@unt\newcount\CD@FA\newcount\CD@lA\let\CD@mA\CD@XB\newcount\CD@MB\CD@tG
\CD@DF\CD@bI\CD@aI\CD@aI\def\CD@nD{-1}\def\CD@K{\CD@t\ifnum\CD@nD<\z@\else
\begingroup\scrollmode\showboxdepth\CD@nD\showboxbreadth\maxdimen\showlists
\endgroup\fi\CD@bI\CD@zF\CD@CA=\CD@u\advance\CD@CA1 \CD@XB=\CD@CA\ifnum\CD@NB
=1 \CD@JA\fi\advance\CD@XB\CD@NB\dimen1\z@\skip0\z@\count@=\insc@unt\advance
\count@\CD@u\divide\count@2 \ifnum\CD@XB>\count@\CD@KB{The diagram has too
many rows! It can't be reformatted.}\else\CD@NG\CD@WI\fi\CD@cH}\def\CD@NG{%
\CD@NB\CD@CA\CD@uF\ifnum\CD@NB<\CD@XB\setbox\CD@NB\box\voidb@x\advance\CD@NB1%
\relax\repeat\CD@NB\CD@CA\skip\z@\z@\CD@uF\CD@GB\lastpenalty\unpenalty\ifnum
\CD@GB>\z@\CD@KE\repeat\ifnum\CD@GB=-123 \CD@tJ\unpenalty\else\cd@shouldnt D%
\fi\ifx\v@grid\relax\else\CD@NB\CD@XB\advance\CD@NB\m@ne\expandafter\CD@VJ
\v@grid\fi\CD@MB\CD@mA\CD@tB\z@\CD@XG\ifx\h@grid\relax\else\expandafter\CD@LJ
\h@grid\fi\count@\CD@XB\advance\count@\m@ne\CD@YB\ht\count@}\def\CD@KE{%
\ifcase\CD@GB\or\CD@MG\else\CD@uA-\lastpenalty\unpenalty\CD@vA\lastpenalty
\unpenalty\setbox0=\lastbox\CD@WG\fi\CD@wD}\def\CD@wD{\skip1\lastskip\unskip
\advance\skip0\skip1 \ifdim\skip1=\z@\else\expandafter\CD@wD\fi}\def\CD@MG{%
\setbox0=\lastbox\CD@pI\dp0 \advance\CD@pI\skip\z@\skip\z@\z@\advance\CD@NF
\CD@pI\CD@uE\ifnum\CD@NB>\CD@CA\CD@NF\DiagramCellHeight\CD@pI\CD@NF\advance
\CD@pI-\CD@qI\fi\fi\CD@qI\ht0 \CD@NF\CD@qI\setbox\CD@NB\hbox{\unhbox\CD@NB
\unhbox0}\dp\CD@NB\CD@pI\ht\CD@NB\CD@qI\advance\CD@NB1 }\def\CD@WG{\ifnum
\CD@uA<\z@\advance\CD@uA\CD@XB\ifnum\CD@uA<\CD@CA\CD@UG\else\CD@OA\dp\CD@uA
\CD@PA\ht\CD@uA\setbox\CD@uA\hbox{\box\z@\penalty\CD@vA\penalty\CD@GB\unhbox
\CD@uA}\dp\CD@uA\CD@OA\ht\CD@uA\CD@PA\fi\else\CD@UG\fi}\def\CD@UG{\CD@KB{%
diagonal goes outside diagram (lost)}}\def\CD@fI{\advance\CD@uA\CD@XB\ifnum
\CD@uA<\CD@CA\CD@UG\else\ifnum\CD@uA=\CD@NB\CD@VG\else\ifnum\CD@uA>\CD@NB
\cd@shouldnt M\else\CD@OA\dp\CD@uA\CD@PA\ht\CD@uA\setbox\CD@uA\hbox{\box\z@
\penalty\CD@vA\penalty\CD@GB\unhbox\CD@uA}\dp\CD@uA\CD@OA\ht\CD@uA\CD@PA\fi
\fi\fi}\def\CD@WI{\CD@AJ\setbox\CD@PC=\hbox{\CD@k A\@super f\CD@lJ f\CD@ND}%
\CD@ZE\z@\CD@JK\z@\CD@kI\z@\CD@kF\z@\CD@NB=\CD@XB\CD@NF\z@\CD@uB\z@\CD@uF
\ifnum\CD@NB>\CD@CA\advance\CD@NB\m@ne\CD@qI\ht\CD@NB\CD@pI\dp\CD@NB\advance
\CD@NF\CD@qI\CD@rI\advance\CD@uB\CD@NF\CD@KC\CD@ZI\CD@w\ht\CD@NB\CD@qI\dp
\CD@NB\CD@pI\nointerlineskip\box\CD@NB\CD@NF\CD@pI\setbox\CD@NB\null\ht\CD@NB
\CD@uB\repeat\CD@wB\nointerlineskip\box\CD@NB\CD@gG\CD@ZE\DiagramCellWidth{%
width}\CD@gG\CD@JK\DiagramCellHeight{height}\CD@VA\CD@LB\advance\CD@VA-\CD@lA
\advance\CD@VA\m@ne\advance\CD@VA\CD@mA\dimen0\wd\CD@VA\CD@tI\axisheight
\dimen1\CD@uB\advance\dimen1-\CD@YB\dimen2\CD@kI\advance\dimen2-\dimen0
\advance\CD@XB-\CD@CA\advance\CD@LB-\CD@lA}\count@\year\multiply\count@12
\advance\count@\month\ifnum\count@>24398 \loop\iftrue\repeat\fi\def\CD@wB{\CD@qI-\CD@NF\CD@pI\CD@NF\setbox\CD@MH=\null\dp
\CD@MH\CD@NF\ht\CD@MH-\CD@NF\CD@mF\z@\CD@mI\z@\CD@lA\CD@LB\advance\CD@lA-%
\CD@MB\advance\CD@lA\CD@mA\CD@FA\CD@LB\CD@VA\CD@MB\CD@sF\ifnum\CD@FA>\CD@lA
\advance\CD@FA\m@ne\advance\CD@VA\m@ne\CD@tB\wd\CD@VA\setbox\CD@FA=\box
\voidb@x\CD@yB\repeat\CD@w\ht\CD@NB\CD@qI\dp\CD@NB\CD@pI}\def\CD@gG#1#2#3{%
\ifdim#1>.01\CD@zC\CD@PA#2\relax\advance\CD@PA#1\relax\advance\CD@PA.99\CD@zC
\count@\CD@PA\divide\count@\CD@zC\CD@KB{increase cell #3 to \the\count@ em}%
\fi}\def\CD@rI{\CD@FA=\CD@LB\penalty4 \noindent\unhbox\CD@NB\CD@sF\unskip
\setbox0=\lastbox\ifhbox0 \advance\CD@FA\m@ne\setbox\CD@FA\hbox to\wd0{\null
\penalty-9990\null\unhbox0}\repeat\CD@lA\CD@FA\advance\CD@FA\CD@MB\advance
\CD@FA-\CD@mA\ifnum\CD@FA<\CD@LB\count@\CD@FA\advance\count@\m@ne\dimen0=\wd
\count@\count@\CD@MB\advance\count@\m@ne\CD@tB\wd\count@\CD@sF\ifnum\CD@FA<%
\CD@LB\CD@DJ\CD@XG\dimen0\wd\CD@FA\advance\CD@FA1 \repeat\fi\CD@sF\CD@GB
\lastpenalty\unpenalty\ifnum\CD@GB>\z@\CD@vA\lastpenalty\unpenalty\CD@VG
\repeat\endgraf\unskip\ifnum\lastpenalty=4 \unpenalty\else\cd@shouldnt S\fi}%
\def\CD@VG{\advance\CD@vA\CD@lA\advance\CD@vA\m@ne\setbox0=\lastbox\ifnum
\CD@vA<\CD@LB\setbox\CD@vA\hbox{\box0\penalty\CD@GB\unhbox\CD@vA}\else\CD@UG
\fi}\def\CD@bG{}\CD@tG\CD@uE\CD@WB\CD@VB\def\CD@DJ{\advance\dimen0\wd\CD@FA
\divide\dimen0\tw@\CD@uE\dimen0\DiagramCellWidth\else\CD@V{\dimen0}%
\DiagramCellWidth\CD@pJ\fi\advance\CD@tB\dimen0 }\def\CD@XG{\setbox\CD@MB=%
\vbox{}\dp\CD@MB=\CD@uB\wd\CD@MB\CD@tB\advance\CD@MB1 }\def\CD@LJ#1,{\def
\CD@GK{#1}\ifx\CD@GK\CD@RD\else\advance\CD@tB\CD@GK\DiagramCellWidth\CD@XG
\expandafter\CD@LJ\fi}\def\CD@VJ#1,{\def\CD@GK{#1}\ifx\CD@GK\CD@RD\else\ifnum
\CD@NB>\CD@CA\CD@NF\CD@GK\DiagramCellHeight\advance\CD@NF-\dp\CD@NB\advance
\CD@NB\m@ne\ht\CD@NB\CD@NF\fi\expandafter\CD@VJ\fi}\def\CD@pJ{\CD@wE\CD@OA
\dimen0 \advance\CD@OA-\DiagramCellWidth\ifdim\CD@OA>2\MapShortFall\CD@KB{%
badly drawn diagonals (see manual)}\let\CD@pJ\empty\fi\else\let\CD@pJ\empty
\fi}\def\CD@KC{\CD@VA\CD@mA\CD@sF\ifnum\CD@VA<\CD@MB\dimen0\dp\CD@VA\advance
\dimen0\CD@NF\dp\CD@VA\dimen0 \advance\CD@VA1 \repeat}\def\CD@bH#1#2#3#4{%
\ifnum\CD@FA<\CD@LB\CD@OA=#1\relax\setbox\CD@FA=\hbox{\setbox0=#2\dimen7=#4%
\relax\dimen8=#3\relax\ifhbox\CD@FA\unhbox\CD@FA\advance\CD@OA-\lastkern
\unkern\fi\ifdim\CD@OA=\z@\else\kern-\CD@OA\fi\raise\dimen7\box0 \kern-\dimen
8 }\ifnum\CD@FA=\CD@lA\CD@V\CD@kF\CD@OA\fi\else\cd@shouldnt O\fi}\def\CD@w{%
\setbox\CD@NB=\hbox{\CD@FA\CD@lA\CD@VA\CD@mA\CD@PA\z@\relax\CD@sF\ifnum\CD@FA
<\CD@LB\CD@tB\wd\CD@VA\relax\CD@eI\advance\CD@FA1 \advance\CD@VA1 \repeat}%
\CD@V\CD@kI{\wd\CD@NB}\wd\CD@NB\z@}\def\CD@eI{\ifhbox\CD@FA\CD@OA\CD@tB\relax
\advance\CD@OA-\CD@PA\relax\ifdim\CD@OA=\z@\else\kern\CD@OA\fi\CD@PA\CD@tB
\advance\CD@PA\wd\CD@FA\relax\unhbox\CD@FA\advance\CD@PA-\lastkern\unkern\fi}%
\def\CD@ZI{\setbox\CD@sH=\box\voidb@x\CD@VA=\CD@MB\CD@FA\CD@LB\CD@VA\CD@mA
\advance\CD@VA\CD@FA\advance\CD@VA-\CD@lA\advance\CD@VA\m@ne\CD@tB\wd\CD@VA
\count@\CD@LB\advance\count@\m@ne\CD@hF.5\wd\count@\advance\CD@hF\CD@tB\CD@A
\m@ne\CD@gD\@m\CD@sF\ifnum\CD@FA>\CD@lA\advance\CD@FA\m@ne\advance\CD@hF-%
\CD@tB\CD@PI\wd\CD@VA\CD@tB\advance\CD@hF\CD@tB\advance\CD@VA\m@ne\CD@tB\wd
\CD@VA\repeat\CD@mF\CD@kF\CD@mI-\CD@mF\CD@vB}\newcount\CD@GB\def\CD@s{}\def
\CD@t{\CD@vK\mathsurround\z@\hsize\z@\rightskip\z@ plus1fil minus\maxdimen
\parfillskip\z@\linepenalty9000 \looseness0 \hfuzz\maxdimen\hbadness10000
\clubpenalty0 \widowpenalty0 \displaywidowpenalty0 \interlinepenalty0
\predisplaypenalty0 \postdisplaypenalty0 \interdisplaylinepenalty0
\interfootnotelinepenalty0 \floatingpenalty0 \brokenpenalty0 \everypar{}%
\leftskip\z@\parskip\z@\parindent\z@\pretolerance10000 \tolerance10000
\hyphenpenalty10000 \exhyphenpenalty10000 \binoppenalty10000 \relpenalty10000
\adjdemerits0 \doublehyphendemerits0 \finalhyphendemerits0 \baselineskip\z@
\CD@IA\def\parskip{\cd@shouldnt{PS}}\prevdepth\z@}\newbox\CD@KG\newbox\CD@IG
\def\CD@JG{\unhcopy\CD@KG}\def\CD@HG{\unhcopy\CD@IG}\def\CD@iJ{\hbox{}%
\penalty1\nointerlineskip}\def\CD@PI{\penalty5 \noindent\setbox\CD@MH=\null
\CD@mF\z@\CD@mI\z@\ifnum\CD@FA<\CD@LB\ht\CD@MH\ht\CD@FA\dp\CD@MH\dp\CD@FA
\unhbox\CD@FA\skip0=\lastskip\unskip\else\CD@OK\skip0=\z@\fi\endgraf\ifcase
\prevgraf\cd@shouldnt Y \or\cd@shouldnt Z \or\CD@RI\or\CD@XI\else\CD@QI\fi
\unskip\setbox0=\lastbox\unskip\unskip\unpenalty\noindent\unhbox0\setbox0%
\lastbox\unpenalty\unskip\unskip\unpenalty\setbox0\lastbox\CD@tF\CD@GB
\lastpenalty\unpenalty\ifnum\CD@GB>\z@\setbox\z@\lastbox\CD@lB\repeat\endgraf
\unskip\unskip\unpenalty}\def\CD@YJ{\CD@uA\CD@XB\advance\CD@uA-\CD@NB\CD@vA
\CD@FA\advance\CD@vA-\CD@lA\advance\CD@vA1 \expandafter\message{prevgraf=\the
\prevgraf at (\the\CD@uA,\the\CD@vA)}}\def\CD@XI{\CD@CE\setbox\CD@lI=\lastbox
\setbox\CD@lI=\hbox{\unhbox\CD@lI\unskip\unpenalty}\unskip\ifdim\ht\CD@lI>\ht
\CD@PC\setbox\CD@MH=\copy\CD@lI\else\ifdim\dp\CD@lI>\dp\CD@PC\setbox\CD@MH=%
\copy\CD@lI\else\CD@FG\CD@lI\fi\fi\advance\CD@mF.5\wd\CD@lI\advance\CD@mI.5%
\wd\CD@lI\setbox\CD@lI=\hbox{\unhbox\CD@lI\CD@HG}\CD@bH\CD@mF{\box\CD@lI}%
\CD@mI\z@\CD@yB\CD@vB}\def\CD@CE{\ifnum\CD@A>0 \advance\dimen0-\CD@tB\CD@iA-.%
5\dimen0 \CD@A-\CD@A\else\CD@A0 \CD@iA\z@\fi\setbox\CD@MH=\lastbox\setbox
\CD@MH=\hbox{\unhbox\CD@MH\unskip\unskip\unpenalty\setbox0=\lastbox\global
\CD@QA\lastkern\unkern}\advance\CD@iA-.5\CD@QA\unskip\setbox\CD@MH=\null
\CD@mI\CD@iA\CD@mF-\CD@iA}\def\CD@Z{\ht\CD@MH\CD@tI\dp\CD@MH\CD@sI}\def\CD@FG
#1{\setbox\CD@MH=\hbox{\CD@V{\ht\CD@MH}{\ht#1}\CD@V{\dp\CD@MH}{\dp#1}\CD@V{%
\wd\CD@MH}{\wd#1}\vrule height\ht\CD@MH depth\dp\CD@MH width\wd\CD@MH}}\def
\CD@QI{\CD@CE\CD@Z\setbox\CD@lI=\lastbox\unskip\setbox\CD@lF=\lastbox\unskip
\setbox\CD@lF=\hbox{\unhbox\CD@lF\unskip\global\CD@yA\lastpenalty\unpenalty}%
\advance\CD@yA9999 \ifcase\CD@yA\CD@VI\or\CD@YI\or\CD@TI\or\CD@dI\or\CD@cI\or
\CD@SI\else\cd@shouldnt9\fi}\def\CD@VI{\CD@FG\CD@lI\CD@UI\setbox\CD@sH=\box
\CD@lF\setbox\CD@tH=\box\CD@lI}\def\CD@YI{\CD@FG\CD@lF\setbox\CD@lI\hbox{%
\penalty8 \unhbox\CD@lI\unskip\unpenalty\ifnum\lastpenalty=8 \else\CD@xH\fi}%
\CD@UI\setbox\CD@lF=\hbox{\unhbox\CD@lF\unskip\unpenalty\global\setbox\CD@DA=%
\lastbox}\ifdim\wd\CD@lF=\z@\else\CD@xH\fi\setbox\CD@sH=\box\CD@DA}\def\CD@xH
{\CD@KB{extra material in \string\pile\space cell (lost)}}\def\CD@UI{\CD@yB
\ifvoid\CD@sH\else\CD@KB{Clashing horizontal arrows}\CD@mI.5\CD@hF\CD@mF-%
\CD@mI\CD@vB\CD@mI\z@\CD@mF\z@\fi\CD@hI\CD@hF\advance\CD@hI-\CD@mI\CD@hF-%
\CD@mF\CD@JC\CD@FA}\def\CD@RI{\setbox0\lastbox\unskip\CD@iA\z@\CD@Z\ifdim
\skip0>\z@\CD@tJ\CD@A0 \else\ifnum\CD@A<1 \CD@A0 \dimen0\CD@tB\fi\advance
\CD@A1 \fi}\def\VonH{\CD@MA46\VonH{.5\CD@LF}}\def\HonV{\CD@MA57\HonV{.5\CD@LF
}}\def\HmeetV{\CD@MA44\HmeetV{-\MapShortFall}}\def\CD@MA#1#2#3#4{\CD@pB34#1{%
\string#3}\CD@SD\CD@GB-999#2 \dimen0=#4\CD@tI\dimen0\advance\CD@tI\axisheight
\CD@sI\dimen0\advance\CD@sI-\axisheight\CD@CF\CD@HC\CD@ZD}\def\CD@HC#1{%
\setbox0=\hbox{\CD@k#1\CD@ND}\dimen0.5\wd0 \CD@tI\ht0 \CD@sI\dp0 \CD@ZD}\def
\CD@SD{\setbox0=\null\ht0=\CD@tI\dp0=\CD@sI\wd0=\dimen0 \copy0\penalty\CD@GB
\box0 }\def\CD@TI{\CD@GC\CD@yB}\def\CD@dI{\CD@GC\CD@vB}\def\CD@SI{\CD@GC
\CD@yB\CD@vB}\def\CD@GC{\setbox\CD@lI=\hbox{\unhbox\CD@lI}\setbox\CD@lF=\hbox
{\unhbox\CD@lF\global\setbox\CD@DA=\lastbox}\ht\CD@MH\ht\CD@DA\dp\CD@MH\dp
\CD@DA\advance\CD@mF\wd\CD@DA\advance\CD@mI\wd\CD@lI}\CD@tG
\ifPositiveGradient\CD@CI\CD@BI\CD@CI\CD@tG\ifClimbing\CD@rB\CD@qB\CD@rB
\newcount\DiagonalChoice\DiagonalChoice\m@ne\ifx\tenln\nullfont\CD@tJ\def
\CD@qF{\CD@KH\ifPositiveGradient/\else\CD@k\backslash\CD@ND\fi}\else\def
\CD@qF{\CD@rF\char\count@}\fi\let\CD@rF\tenln\def\Use@line@char#1{\hbox{#1%
\CD@rF\ifPositiveGradient\else\advance\count@64 \fi\char\count@}}\def\CD@cF{%
\Use@line@char{\count@\CD@TC\multiply\count@8\advance\count@-9\advance\count@
\CD@LH}}\def\CD@ZF{\Use@line@char{\ifcase\DiagonalChoice\CD@gF\or\CD@fF\or
\CD@fF\else\CD@gF\fi}}\def\CD@gF{\ifnum\CD@TC=\z@\count@'33 \else\count@
\CD@TC\multiply\count@\sixt@@n\advance\count@-9\advance\count@\CD@LH\advance
\count@\CD@LH\fi}\def\CD@fF{\count@'\ifcase\CD@LH55\or\ifcase\CD@TC66\or22\or
52\or61\or72\fi\or\ifcase\CD@TC66\or25\or22\or63\or52\fi\or\ifcase\CD@TC66\or
16\or36\or22\or76\fi\or\ifcase\CD@TC66\or27\or25\or67\or22\fi\fi\relax}\def
\CD@uC#1{\hbox{#1\setbox0=\Use@line@char{#1}\ifPositiveGradient\else\raise.3%
\ht0\fi\copy0 \kern-.7\wd0 \ifPositiveGradient\raise.3\ht0\fi\box0}}\def
\CD@jF#1{\hbox{\setbox0=#1\kern-.75\wd0 \vbox to.25\ht0{\ifPositiveGradient
\else\vss\fi\box0 \ifPositiveGradient\vss\fi}}}\def\CD@jI#1{\hbox{\setbox0=#1%
\dimen0=\wd0 \vbox to.25\ht0{\ifPositiveGradient\vss\fi\box0
\ifPositiveGradient\else\vss\fi}\kern-.75\dimen0 }}\CD@RC{+h:>}{%
\Use@line@char\CD@fF}\CD@RC{-h:>}{\Use@line@char\CD@gF}\CD@nF{+t:<}{-h:>}%
\CD@nF{-t:<}{+h:>}\CD@RC{+t:>}{\CD@jF{\Use@line@char\CD@fF}}\CD@RC{-t:>}{%
\CD@jI{\Use@line@char\CD@gF}}\CD@nF{+h:<}{-t:>}\CD@nF{-h:<}{+t:>}\CD@RC{+h:>>%
}{\CD@uC\CD@fF}\CD@RC{-h:>>}{\CD@uC\CD@gF}\CD@nF{+t:<<}{-h:>>}\CD@nF{-t:<<}{+%
h:>>}\CD@nF{+h:>->}{+h:>>}\CD@nF{-h:>->}{-h:>>}\CD@nF{+t:<-<}{-h:>>}\CD@nF{-t%
:<-<}{+h:>>}\CD@RC{+t:>>}{\CD@jF{\CD@uC\CD@fF}}\CD@RC{-t:>>}{\CD@jI{\CD@uC
\CD@gF}}\CD@nF{+h:<<}{-t:>>}\CD@nF{-h:<<}{+t:>>}\CD@nF{+t:>->}{+t:>>}\CD@nF{-%
t:>->}{-t:>>}\CD@nF{+h:<-<}{-t:>>}\CD@nF{-h:<-<}{+t:>>}\CD@RC{+f:-}{\CD@EF
\null\else\CD@cF\fi}\CD@nF{-f:-}{+f:-}\def\CD@tC#1#2{\vbox to#1{\vss\hbox to#%
2{\hss.\hss}\vss}}\def\hfdot{\CD@tC{2\axisheight}{.5em}}%
\def\vfdot{\CD@tC{1ex}\z@}
\def\CD@bF{\hbox{\dimen0=.3\CD@zC\dimen1\dimen0 \ifnum\CD@LH>\CD@TC\CD@iC{%
\dimen1}\else\CD@dG{\dimen0}\fi\CD@tC{\dimen0}{\dimen1}}}\newarrowfiller{.}%
\hfdot\hfdot\vfdot\vfdot\def\dfdot{\CD@bF\CD@CK}\CD@RC{+f:.}{\dfdot}\CD@RC{-f%
:.}{\dfdot}\def\CD@@K#1{\hbox\bgroup\def\CD@CH{#1\egroup}\afterassignment
\CD@CH
\count@='}\def\lnchar{\CD@@K\CD@qF}\def\CD@dF#1{\setbox#1=\hbox{\dimen5\dimen
#1 \setbox8=\box#1 \dimen1\wd8 \count@\dimen5 \divide\count@\dimen1 \ifnum
\count@=0 \box8 \ifdim\dimen5<.95\dimen1 \CD@gB{diagonal line too short}\fi
\else\dimen3=\dimen5 \advance\dimen3-\dimen1 \divide\dimen3\count@\dimen4%
\dimen3 \CD@dG{\dimen4}\ifPositiveGradient\multiply\dimen4\m@ne\fi\dimen6%
\dimen1 \advance\dimen6-\dimen3 \loop\raise\count@\dimen4\copy8 \ifnum\count@
>0 \kern-\dimen6 \advance\count@\m@ne\repeat\fi}}\def\CD@CG#1{\CD@EF\CD@xJ{#1%
}\else\CD@dF{#1}\fi}\def\CD@IH#1{}\newdimen\objectheight\objectheight1.8ex
\newdimen\objectwidth\objectwidth1em \def\CD@YD{\dimen6=\CD@aK
\DiagramCellHeight\dimen7=\CD@WK\DiagramCellWidth\CD@KJ\ifnum\CD@LH>0 \ifnum
\CD@TC>0 \CD@aF\else\aftergroup\CD@VC\fi\else\aftergroup\CD@UC\fi}\def\CD@VC{%
\CD@YA{diagonal map is nearly vertical}\CD@NA}\def\CD@UC{\CD@YA{diagonal map
is nearly horizontal}\CD@NA}\CD@rG\CD@NA{Use an orthogonal map instead}\def
\CD@aF{\CD@MJ\dimen3\dimen7\dimen7\dimen6\CD@iC{\dimen7}\advance\dimen3-%
\dimen7 \CD@MF\ifnum\CD@LH>\CD@TC\advance\dimen6-\dimen1\advance\dimen6-%
\dimen5 \CD@iC{\dimen1}\CD@iC{\dimen5}\else\dimen0\dimen1\advance\dimen0%
\dimen5\CD@dG{\dimen0}\advance\dimen6-\dimen0 \fi\dimen2.5\dimen7\advance
\dimen2-\dimen1 \dimen4.5\dimen7\advance\dimen4-\dimen5 \ifPositiveGradient
\dimen0\dimen5 \advance\dimen1-\CD@WK\DiagramCellWidth\advance\dimen1 \CD@ZK
\DiagramCellWidth\setbox6=\llap{\unhbox6\kern.1\ht2}\setbox7=\rlap{\kern.1\ht
2\unhbox7}\else\dimen0\dimen1 \advance\dimen1-\CD@ZK\DiagramCellWidth\setbox7%
=\llap{\unhbox7\kern.1\ht2}\setbox6=\rlap{\kern.1\ht2\unhbox6}\fi\setbox6=%
\vbox{\box6\kern.1\wd2}\setbox7=\vtop{\kern.1\wd2\box7}\CD@dG{\dimen0}%
\advance\dimen0-\axisheight\advance\dimen0-\CD@bK\DiagramCellHeight\dimen5-%
\dimen0 \advance\dimen0\dimen6 \advance\dimen1.5\dimen3 \ifdim\wd3>\z@\ifdim
\ht3>-\dp3\CD@TB\fi\fi\dimen3\dimen2 \dimen7\dimen2\advance\dimen7\dimen4
\ifvoid3 \else\CD@tE\else\dimen8\ht3\advance\dimen8-\axisheight\CD@iC{\dimen8%
}\CD@X{\dimen8}{.5\wd3}\dimen9\dp3\advance\dimen9\axisheight\CD@iC{\dimen9}%
\CD@X{\dimen9}{.5\wd3}\ifPositiveGradient\advance\dimen2-\dimen9\advance
\dimen4-\dimen8 \else\advance\dimen4-\dimen9\advance\dimen2-\dimen8 \fi\fi
\advance\dimen3-.5\wd3 \fi\dimen9=\CD@aK\DiagramCellHeight\advance\dimen9-2%
\DiagramCellHeight\CD@tE\advance\dimen2\dimen4 \CD@CG{2}\dimen2-\dimen0%
\advance\dimen2\dp2 \else\CD@CG{2}\CD@CG{4}\ifPositiveGradient\dimen2-\dimen0%
\advance\dimen2\dp2 \dimen4\dimen5\advance\dimen4-\ht4 \else\dimen4-\dimen0%
\advance\dimen4\dp4 \dimen2\dimen5\advance\dimen2-\ht2 \fi\fi\setbox0=\hbox to%
\z@{\kern\dimen1 \ifvoid1 \else\ifPositiveGradient\advance\dimen0-\dp1 \lower
\dimen0 \else\advance\dimen5-\ht1 \raise\dimen5 \fi\rlap{\unhbox1}\fi\raise
\dimen2\rlap{\unhbox2}\ifvoid3 \else\lower.5\dimen9\rlap{\kern\dimen3\unhbox3%
}\fi\kern.5\dimen7 \lower.5\dimen9\box6 \lower.5\dimen9\box7 \kern.5\dimen7
\CD@tE\else\raise\dimen4\llap{\unhbox4}\fi\ifvoid5 \else\ifPositiveGradient
\advance\dimen5-\ht5 \raise\dimen5 \else\advance\dimen0-\dp5 \lower\dimen0 \fi
\llap{\unhbox5}\fi\hss}\ht0=\axisheight\dp0=-\ht0\box0 }\def\NorthWest{\CD@BI
\CD@rB\DiagonalChoice0 }\def\NorthEast{\CD@CI\CD@rB\DiagonalChoice1 }\def
\SouthWest{\CD@CI\CD@qB\DiagonalChoice3 }\def\SouthEast{\CD@BI\CD@qB
\DiagonalChoice2 }\def\CD@aD{\vadjust{\CD@uA\CD@FA\advance\CD@uA
\ifPositiveGradient\else-\fi\CD@ZK\relax\CD@vA\CD@NB\advance\CD@vA-\CD@bK
\relax\hbox{\advance\CD@uA\ifPositiveGradient-\fi\CD@WK\advance\CD@vA\CD@aK
\hbox{\box6 \kern\CD@DC\kern\CD@eJ\penalty1 \box7 \box\z@}\penalty\CD@uA
\penalty\CD@vA}\penalty\CD@uA\penalty\CD@vA\penalty104}}\def\CD@eH#1{\relax
\vadjust{\hbox@maths{#1}\penalty\CD@FA\penalty\CD@NB\penalty\tw@}}\def\CD@lB{%
\ifcase\CD@GB\or\or\CD@bH{.5\wd0}{\box0}{.5\wd0}\z@\or\unhbox\z@\setbox\z@
\lastbox\CD@bH{.5\wd0}{\box0}{.5\wd0}\z@\unpenalty\unpenalty\setbox\z@
\lastbox\or\CD@TG\else\advance\CD@GB-100 \ifnum\CD@GB<\z@\cd@shouldnt B\fi
\setbox\z@\hbox{\kern\CD@mF\copy\CD@MH\kern\CD@mI\CD@uA\CD@XB\advance\CD@uA-%
\CD@NB\penalty\CD@uA\CD@uA\CD@FA\advance\CD@uA-\CD@lA\penalty\CD@uA\unhbox\z@
\global\CD@yA\lastpenalty\unpenalty\global\CD@zA\lastpenalty\unpenalty}\CD@uA
-\CD@yA\CD@vA\CD@zA\CD@fI\fi}\def\CD@TG{\unhbox\z@\setbox\z@\lastbox\CD@uA
\lastpenalty\unpenalty\advance\CD@uA\CD@mA\CD@vA\CD@XB\advance\CD@vA-%
\lastpenalty\unpenalty\dimen1\lastkern\unkern\setbox3\lastbox\dimen0\lastkern
\unkern\setbox0=\hbox to\z@{\unhbox0\setbox0\lastbox\setbox7\lastbox
\unpenalty\CD@eJ\lastkern\unkern\CD@DC\lastkern\unkern\setbox6\lastbox\dimen7%
\CD@tB\advance\dimen7-\wd\CD@uA\ifdim\dimen7<\z@\CD@CI\multiply\dimen7\m@ne
\let\mv\empty\else\CD@BI\def\mv{\raise\ht1}\kern-\dimen7 \fi\ifnum\CD@vA>%
\CD@NB\dimen6\CD@uB\advance\dimen6-\ht\CD@vA\else\dimen6\z@\fi\CD@jJ\CD@mK
\setbox1\null\ht1\dimen6\wd1\dimen7 \dimen7\dimen2 \dimen6\wd1 \CD@KJ\CD@uA
\CD@LH\CD@vA\CD@TC\dimen6\ht1 \CD@KJ\setbox2\null\divide\dimen2\tw@\advance
\dimen2\CD@eJ\CD@eG{\dimen2}\wd2\dimen2 \dimen0.5\dimen7 \advance\dimen0%
\ifPositiveGradient\else-\fi\CD@eJ\CD@dG{\dimen0}\advance\dimen0-\axisheight
\ht2\dimen0 \dimen0\CD@DC\CD@eG{\dimen0}\advance\dimen0\ht2\ht2\dimen0 \dimen
0\ifPositiveGradient-\fi\CD@DC\CD@dG{\dimen0}\advance\dimen0\wd2\wd2\dimen0
\setbox4\null\dimen0 .6\CD@zC\CD@eG{\dimen0}\ht4\dimen0 \dimen0 .2\CD@zC
\CD@dG{\dimen0}\wd4\dimen0 \dimen0\wd2 \ifvoid6\else\dimen1\ht4 \advance
\dimen1\ht2 \CD@CC6+-\raise\dimen1\rlap{\ifPositiveGradient\advance\dimen0-%
\wd6\advance\dimen0-\wd4 \else\advance\dimen0\wd4 \fi\kern\dimen0\box6}\fi
\dimen0\wd2 \ifvoid7\else\dimen1\ht4 \advance\dimen1-\ht2 \CD@CC7-+\lower
\dimen1\rlap{\ifPositiveGradient\advance\dimen0\wd4 \else\advance\dimen0-\wd7%
\advance\dimen0-\wd4 \fi\kern\dimen0\box7}\fi\mv\box0\hss}\ht0\z@\dp0\z@
\CD@bH{\z@}{\box\z@}{\z@}{\axisheight}}\def\CD@CC#1#2#3{\dimen4.5\wd#1 \ifdim
\dimen4>.25\dimen7\dimen4=.25\dimen7\fi\ifdim\dimen4>\CD@zC\dimen4.4\dimen4
\advance\dimen4.6\CD@zC\fi\CD@eG{\dimen4}\dimen5\axisheight\CD@dG{\dimen5}%
\advance\dimen4-\dimen5 \dimen5\dimen4\CD@eG{\dimen5}\advance\dimen0%
\ifPositiveGradient#2\else#3\fi\dimen5 \CD@dG{\dimen4}\advance\dimen1\dimen4 }
\def\CD@eD#1{\expandafter\CD@IK{#1}}\CD@ZA\CD@EK{output is PostScript
dependent}\def\CD@SC{\CD@IK{/bturn {gsave currentpoint currentpoint translate
4 2 roll neg exch atan rotate neg exch neg exch translate } def /eturn {%
currentpoint grestore moveto} def}}\def\CD@gK{\relax\CD@hK\CD@tK{Q}\else
\CD@IK{eturn}\fi} \def\CD@OJ#1{\count@#1\relax\multiply\count@7\advance
\count@16577\divide\count@33154 }\def\CD@fD#1{\expandafter\special{#1}} \def
\CD@xJ#1{\setbox#1=\hbox{\dimen0\dimen#1\CD@dG{\dimen0}\CD@OJ{\dimen0}\setbox
0=\null\ifPositiveGradient\count@-\count@\ht0\dimen0 \else\dp0\dimen0 \fi\box
0 \CD@uA\count@\CD@OJ\CD@LF\CD@fD{pn \the\count@}\CD@fD{pa 0 0}\CD@OJ{\dimen#%
1}\CD@fD{pa \the\count@\space\the\CD@uA}\CD@fD{fp}\kern\dimen#1}}\def\CD@JI{%
\CD@KJ\begingroup\ifdim\dimen7<\dimen6 \dimen2=\dimen6 \dimen6=\dimen7 \dimen
7=\dimen2 \count@\CD@LH\CD@LH\CD@TC\CD@TC\count@\else\dimen2=\dimen7 \fi
\ifdim\dimen6>.01\p@\CD@KI\global\CD@QA\dimen0 \else\global\CD@QA\dimen7 \fi
\endgroup\dimen2\CD@QA\CD@iK\CD@lK{\ifPositiveGradient\else-\fi\dimen6}\CD@iK
\CD@kK{\ifPositiveGradient-\fi\dimen6}\CD@iK\CD@eK{\dimen7}}\def\CD@KI{\CD@hJ
\ifdim\dimen7>1.73\dimen6 \divide\dimen2 4 \multiply\CD@TC2 \else\dimen2=0.%
353553\dimen2 \advance\CD@LH-\CD@TC\multiply\CD@TC4 \fi\dimen0=4\dimen2 \CD@ZG
4\CD@ZG{-2}\CD@ZG2\CD@ZG{-2.5}}\def\CD@AI{\begingroup\count@\dimen0 \dimen2 45%
pt \divide\count@\dimen2 \ifdim\dimen0<\z@\advance\count@\m@ne\fi\ifodd
\count@\advance\count@1\CD@@A\else\CD@y\fi\advance\dimen0-\count@\dimen2
\CD@gE\multiply\dimen0\m@ne\fi\ifnum\count@<0 \multiply\count@-7 \fi\dimen3%
\dimen1 \dimen6\dimen0 \dimen7 3754936sp \ifdim\dimen0<6\p@\def\CD@OG{4000}%
\fi\CD@KJ\dimen2\dimen3\CD@dG{\dimen2}\CD@hJ\multiply\CD@TC-6 \dimen0\dimen2
\CD@ZG1\CD@ZG{0.3}\dimen1\dimen0 \dimen2\dimen3 \dimen0\dimen3 \CD@ZG3\CD@ZG{%
1.5}\CD@ZG{0.3}\divide\count@2 \CD@gE\multiply\dimen1\m@ne\fi\ifodd\count@
\dimen2\dimen1\dimen1\dimen0\dimen0-\dimen2 \fi\divide\count@2 \ifodd\count@
\multiply\dimen0\m@ne\multiply\dimen1\m@ne\fi\global\CD@QA\dimen0\global
\CD@RA\dimen1\endgroup\dimen6\CD@QA\dimen7\CD@RA}\def\CD@OC{255}\let\CD@OG
\CD@OC\def\CD@KJ{\begingroup\ifdim\dimen7<\dimen6 \dimen9\dimen7\dimen7\dimen
6\dimen6\dimen9\CD@@A\else\CD@y\fi\dimen2\z@\dimen3\CD@XH\dimen4\CD@XH\dimen0%
\z@\dimen8=\CD@OG\CD@XH\CD@lC\global\CD@yA\dimen\CD@gE0\else3\fi\global\CD@zA
\dimen\CD@gE3\else0\fi\endgroup\CD@LH\CD@yA\CD@TC\CD@zA}\def\CD@lC{\count@
\dimen6 \divide\count@\dimen7 \advance\dimen6-\count@\dimen7 \dimen9\dimen4
\advance\dimen9\count@\dimen0 \ifdim\dimen9>\dimen8 \CD@@C\else\CD@AC\ifdim
\dimen6>\z@\dimen9\dimen6 \dimen6\dimen7 \dimen7\dimen9 \expandafter
\expandafter\expandafter\CD@lC\fi\fi}\def\CD@@C{\ifdim\dimen0=\z@\ifdim\dimen
9<2\dimen8 \dimen0\dimen8 \fi\else\advance\dimen8-\dimen4 \divide\dimen8%
\dimen0 \ifdim\count@\CD@XH<2\dimen8 \count@\dimen8 \dimen9\dimen4 \advance
\dimen9\count@\dimen0 \CD@AC\fi\fi}\def\CD@AC{\dimen4\dimen0 \dimen0\dimen9
\advance\dimen2\count@\dimen3 \dimen9\dimen2 \dimen2\dimen3 \dimen3\dimen9 }%
\def\CD@ZG#1{\CD@dG{\dimen2}\advance\dimen0 #1\dimen2 }\def\CD@dG#1{\divide#1%
\CD@TC\multiply#1\CD@LH}\def\CD@eG#1{\divide#1\CD@vA\multiply#1\CD@uA}\def
\CD@iC#1{\divide#1\CD@LH\multiply#1\CD@TC}\def\CD@hJ{\dimen6\CD@LH\CD@XH
\multiply\dimen6\CD@LH\dimen7\CD@TC\CD@XH\multiply\dimen7\CD@TC\CD@KJ}\def
\CD@iK#1#2{\begingroup\dimen@#2\relax\loop\ifdim\dimen2<.4\maxdimen\multiply
\dimen2\tw@\multiply\dimen@\tw@\repeat\divide\dimen2\@cclvi\divide\dimen@
\dimen2\relax\multiply\dimen@\@cclvi\expandafter\CD@jK\the\dimen@\endgroup
\let#1\CD@fK}{\catcode`p=12 \catcode`0=12 \catcode`.=12 \catcode`t=12 \gdef
\CD@jK#1pt{\gdef\CD@fK{#1}}}\ifx\errorcontextlines\CD@qK\CD@tJ\let\CD@GH
\relax\else\def\CD@GH{\errorcontextlines\m@ne}\fi\ifnum\inputlineno<0 \let
\CD@CD\empty\let\CD@W\empty\let\CD@mD\relax\let\CD@uI\relax\let\CD@vI\relax
\let\CD@zF\relax\else\def\CD@W{ at line \number\inputlineno}\def\CD@mD{ - first occurred%
}\def\CD@uI{\edef\CD@h{\the\inputlineno}\global\let\CD@jB\CD@h}\def\CD@h{9999%
}\def\CD@vI{\xdef\CD@jB{\the\inputlineno}}\def\CD@jB{\CD@h}\def\CD@zF{\ifnum
\CD@h<\inputlineno\edef\CD@CD{\space at lines \CD@h--\the\inputlineno}\else
\edef\CD@CD{\CD@W}\fi}\fi\let\CD@CD\empty\def\CD@YA#1#2{\CD@GH\errhelp=#2%
\expandafter\errmessage{\CD@tA: #1}}\def\CD@KB#1{\begingroup\expandafter
\message{! \CD@tA: #1\CD@CD}\ifnum\CD@XB>\CD@NB\ifnum\CD@CA>\CD@NB\else\ifnum
\CD@lA>\CD@FA\else\ifnum\CD@LB>\CD@FA\advance\CD@XB-\CD@NB\advance\CD@FA-%
\CD@lA\advance\CD@FA1\relax\expandafter\message{! (error detected at row \the
\CD@XB, column \the\CD@FA, but probably caused elsewhere)}\fi\fi\fi\fi
\endgroup}\def\CD@gB#1{{\expandafter\message{\CD@tA\space Warning: #1\CD@W}}}%
\def\CD@CB#1#2{\CD@gB{#1 \string#2 is obsolete\CD@mD}}\def\CD@AB#1{\CD@CB{%
Dimension}{#1}\CD@DE#1\CD@BB\CD@BB}\def\CD@BB{\CD@OA=}\def\CD@@B#1{\CD@CB{%
Count}{#1}\CD@DE#1\CD@OH\CD@OH}\def\CD@OH{\count@=}\def\HorizontalMapLength{%
\CD@AB\HorizontalMapLength}\def\VerticalMapHeight{\CD@AB\VerticalMapHeight}%
\def\VerticalMapDepth{\CD@AB\VerticalMapDepth}\def\VerticalMapExtraHeight{%
\CD@AB\VerticalMapExtraHeight}\def\VerticalMapExtraDepth{\CD@AB
\VerticalMapExtraDepth}\def\DiagonalLineSegments{\CD@@B\DiagonalLineSegments}%
\ifx\tenln\nullfont\CD@ZA\CD@KH{\CD@eF\space diagonal line and arrow font not
available}\else\let\CD@KH\relax\fi\def\CD@aG#1#2<#3:#4:#5#6{\begingroup\CD@PA
#3\relax\advance\CD@PA-#2\relax\ifdim.1em<\CD@PA\CD@uA#5\relax\CD@vA#6\relax
\ifnum\CD@uA<\CD@vA\count@\CD@vA\advance\count@-\CD@uA\CD@KB{#4 by \the\CD@PA
}\if#1v\let\CD@CH\CD@JK\edef\tmp{\the\CD@uA--\the\CD@vA,\the\CD@FA}\else
\advance\count@\count@\if#1l\advance\count@-\CD@A\else\if#1r\advance\count@
\CD@A\fi\fi\advance\CD@PA\CD@PA\let\CD@CH\CD@ZE\edef\tmp{\the\CD@NB,\the
\CD@uA--\the\CD@vA}\fi\divide\CD@PA\count@\ifdim\CD@CH<\CD@PA\global\CD@CH
\CD@PA\fi\fi\fi\endgroup}\CD@tG\CD@xE\CD@JD\CD@ID\CD@rG\CD@xI{See the message
above.}\CD@rG\CD@lH{Perhaps you've forgotten to end the diagram before
resuming the text, in\CD@uG which case some garbage may be added to the
diagram, but we should be ok now.\CD@uG Alternatively you've left a blank line
in the middle - TeX will now complain\CD@uG that the remaining \CD@S s are
misplaced - so please use comments for layout.}\CD@rG\CD@hD{You have already
closed too many brace pairs or environments; an \CD@HD\CD@uG command was (%
over)due.}\CD@rG\CD@hH{\CD@dC\space and \CD@HD\space commands must match.}%
\def\CD@jH{\ifnum\inputlineno=0 \else\expandafter\CD@iH\fi}\def\CD@iH{\CD@MD
\CD@GD\crcr\CD@YA{missing \CD@HD\space inserted before \CD@kH- type "h"}%
\CD@lH\enddiagram\CD@AG\CD@kH\par}\def\CD@AG#1{\edef\enddiagram{\noexpand
\CD@rD{#1\CD@W}}}\def\CD@rD#1{\CD@YA{\CD@HD\space(anticipated by #1) ignored}%
\CD@xI\let\enddiagram\CD@SG}\def\CD@SG{\CD@YA{misplaced \CD@HD\space ignored}%
\CD@hH}\def\CD@mC{\CD@YA{missing \CD@HD\space inserted.}\CD@hD\CD@AG{closing
group}}\ifx\ifx
\fi\fi

\catcode`\$=3 
\def\vboxtoz{\vbox to\z@}

\def\scriptaxis#1{\@scriptaxis{$\scriptstyle#1$}}
\def\ssaxis#1{\@ssaxis{$\scriptscriptstyle#1$}}
\def\@scriptaxis#1{\dimen0\axisheight\advance\dimen0-\ss@axisheight\raise
\dimen0\hbox{#1}}\def\@ssaxis#1{\dimen0\axisheight\advance\dimen0-%
\ss@axisheight\raise\dimen0\hbox{#1}}

\ifx\boldmath\CD@qK
\let\boldscriptaxis\scriptaxis
\def\boldscript#1{\hbox{$\scriptstyle#1$}}
\else\def\boldscriptaxis#1{\@scriptaxis{\boldmath$\scriptstyle#1$}}
\def\boldscript#1{\hbox{\boldmath$\scriptstyle#1$}}
\fi

\def\raisehook#1#2#3{\hbox{\setbox3=\hbox{#1$\scriptscriptstyle#3$}%
\dimen0\ss@axisheight
\dimen1\axisheight\advance\dimen1-\dimen0
\dimen2\ht3\advance\dimen2-\dimen0%
\advance\dimen2-0.021em\advance\dimen1 #2\dimen2%
\raise\dimen1\box3}}
\def\shifthook#1#2#3{\setbox1=\hbox{#1$\scriptscriptstyle#3$}\dimen0\wd1%
\divide\dimen0 12\CD@zH{\dimen0}
\dimen1\wd1\advance\dimen1-2\dimen0 \advance\dimen1-2\CD@oI\CD@zH{\dimen1}%
\kern#2\dimen1\box1}

\def\@cmex{\mathchar"03}

\def\make@pbk#1{\setbox\tw@\hbox to\z@{#1}\ht\tw@\z@\dp\tw@\z@\box\tw@}\def
\CD@fH#1{\overprint{\hbox to\z@{#1}}}\def\CD@qH{\kern0.11em}\def\CD@pH{\kern0%
.35em}

\def\dblvert{\def\CD@rH{\kern.5\PileSpacing}}\def\CD@rH{}

\def\SEpbk{\make@pbk{\CD@qH\CD@rH\vrule depth 2.87ex height -2.75ex width 0.%
95em \vrule height -0.66ex depth 2.87ex width 0.05em \hss}}

\def\SWpbk{\make@pbk{\hss\vrule height -0.66ex depth 2.87ex width 0.05em
\vrule depth 2.87ex height -2.75ex width 0.95em \CD@qH\CD@rH}}

\def\NEpbk{\make@pbk{\CD@qH\CD@rH\vrule depth -3.81ex height 4.00ex width 0.%
95em \vrule height 4.00ex depth -1.72ex width 0.05em \hss}}

\def\NWpbk{\make@pbk{\hss\vrule height 4.00ex depth -1.72ex width 0.05em
\vrule depth -3.81ex height 4.00ex width 0.95em \CD@qH\CD@rH}}

\def\puncture{{\setbox0\hbox{A}\vrule height.53\ht0 depth-.47\ht0 width.35\ht
0 \kern.12\ht0 \vrule height\ht0 depth-.65\ht0 width.06\ht0 \kern-.06\ht0
\vrule height.35\ht0 depth0pt width.06\ht0 \kern.12\ht0 \vrule height.53\ht0
depth-.47\ht0 width.35\ht0 }}

\def\NEclck{\overprint{\raise2.5ex\rlap{ \CD@rH$\scriptstyle\searrow$}}}
\def\NEanti{\overprint{\raise2.5ex\rlap{ \CD@rH$\scriptstyle\nwarrow$}}}
\def\NWclck{\overprint{\raise2.5ex\llap{$\scriptstyle\nearrow$ \CD@rH}}}
\def\NWanti{\overprint{\raise2.5ex\llap{$\scriptstyle\swarrow$ \CD@rH}}}
\def\SEclck{\overprint{\lower1ex\rlap{ \CD@rH$\scriptstyle\swarrow$}}}
\def\SEanti{\overprint{\lower1ex\rlap{ \CD@rH$\scriptstyle\nearrow$}}}
\def\SWclck{\overprint{\lower1ex\llap{$\scriptstyle\nwarrow$ \CD@rH}}}
\def\SWanti{\overprint{\lower1ex\llap{$\scriptstyle\searrow$ \CD@rH}}}

\def\rhvee{\mkern-10mu\greaterthan}
\def\lhvee{\lessthan\mkern-10mu}
\def\dhvee{\vboxtoz{\vss\hbox{$\vee$}\kern0pt}}
\def\uhvee{\vboxtoz{\hbox{$\wedge$}\vss}}
\newarrowhead{vee}\rhvee\lhvee\dhvee\uhvee

\def\dhlvee{\vboxtoz{\vss\hbox{$\scriptstyle\vee$}\kern0pt}}
\def\uhlvee{\vboxtoz{\hbox{$\scriptstyle\wedge$}\vss}}
\newarrowhead{littlevee}{\mkern1mu\scriptaxis\rhvee}{\scriptaxis\lhvee}%
\dhlvee\uhlvee\ifx\boldmath\CD@qK
\newarrowhead{boldlittlevee}{\mkern1mu\scriptaxis\rhvee}{\scriptaxis\lhvee}%
\dhlvee\uhlvee\else
\def\dhblvee{\vboxtoz{\vss\boldscript\vee\kern0pt}}
\def\uhblvee{\vboxtoz{\boldscript\wedge\vss}}
\newarrowhead{boldlittlevee}{\mkern1mu\boldscriptaxis\rhvee}{\boldscriptaxis
\lhvee}\dhblvee\uhblvee
\fi

\def\rhcvee{\mkern-10mu\succ}
\def\lhcvee{\prec\mkern-10mu}
\def\dhcvee{\vboxtoz{\vss\hbox{$\curlyvee$}\kern0pt}}
\def\uhcvee{\vboxtoz{\hbox{$\curlywedge$}\vss}}
\newarrowhead{curlyvee}\rhcvee\lhcvee\dhcvee\uhcvee

\def\rhvvee{\mkern-13mu\gg}
\def\lhvvee{\ll\mkern-13mu}
\def\dhvvee{\vboxtoz{\vss\hbox{$\vee$}\kern-.6ex\hbox{$\vee$}\kern0pt}}
\def\uhvvee{\vboxtoz{\hbox{$\wedge$}\kern-.6ex \hbox{$\wedge$}\vss}}
\newarrowhead{doublevee}\rhvvee\lhvvee\dhvvee\uhvvee

\def\rhtriangle{\triangleright\mkern1.2mu}
\def\lhtriangle{\triangleleft\mkern.8mu}
\def\uhtriangle{\vbox{\kern-.2ex \hbox{$\scriptscriptstyle\bigtriangleup$}%
\kern-.25ex}}
\def\dhtriangle{\vbox{\kern-.28ex \hbox{$\scriptscriptstyle\bigtriangledown$}%
\kern-.1ex}}
\def\dhblack{\vbox{\kern-.25ex\nointerlineskip\hbox{$\blacktriangledown$}}}%
\def\uhblack{\vbox{\kern-.25ex\nointerlineskip\hbox{$\blacktriangle$}}}%
\def\dhlblack{\vbox{\kern-.25ex\nointerlineskip\hbox{$\scriptstyle
\blacktriangledown$}}}
\def\uhlblack{\vbox{\kern-.25ex\nointerlineskip\hbox{$\scriptstyle
\blacktriangle$}}}
\newarrowhead{triangle}\rhtriangle\lhtriangle\dhtriangle\uhtriangle
\newarrowhead{blacktriangle}{\mkern-1mu\blacktriangleright\mkern.4mu}{%
\blacktriangleleft}\dhblack\uhblack\newarrowhead{littleblack}{\mkern-1mu%
\scriptaxis\blacktriangleright}{\scriptaxis\blacktriangleleft\mkern-2mu}%
\dhlblack\uhlblack

\def\rhla{\hbox{\setbox0=\lnchar55\dimen0=\wd0\kern-.6\dimen0\ht0\z@\raise
\axisheight\box0\kern.1\dimen0}}
\def\lhla{\hbox{\setbox0=\lnchar33\dimen0=\wd0\kern.05\dimen0\ht0\z@\raise
\axisheight\box0\kern-.5\dimen0}}
\def\dhla{\vboxtoz{\vss\rlap{\lnchar77}}}
\def\uhla{\vboxtoz{\setbox0=\lnchar66 \wd0\z@\kern-.15\ht0\box0\vss}}
\newarrowhead{LaTeX}\rhla\lhla\dhla\uhla

\def\lhlala{\lhla\kern.3em\lhla}
\def\rhlala{\rhla\kern.3em\rhla}
\def\uhlala{\hbox{\uhla\raise-.6ex\uhla}}
\def\dhlala{\hbox{\dhla\lower-.6ex\dhla}}
\newarrowhead{doubleLaTeX}\rhlala\lhlala\dhlala\uhlala

\def\hhO{\scriptaxis\bigcirc\mkern.4mu} \def\hho{{\circ}\mkern1.2mu}%
\newarrowhead{o}\hho\hho\circ\circ
\newarrowhead{O}\hhO\hhO{\scriptstyle\bigcirc}{\scriptstyle\bigcirc}

\def\rhtimes{\mkern-5mu{\times}\mkern-.8mu}\def\lhtimes{\mkern-.8mu{\times}%
\mkern-5mu}\def\uhtimes{\setbox0=\hbox{$\times$}\ht0\axisheight\dp0-\ht0%
\lower\ht0\box0 }\def\dhtimes{\setbox0=\hbox{$\times$}\ht0\axisheight\box0 }%
\newarrowhead{X}\rhtimes\lhtimes\dhtimes\uhtimes\newarrowhead+++++

\newarrowhead{Y}{\mkern-3mu\Yright}{\Yleft\mkern-3mu}\Ydown\Yup

\newarrowhead{->}\rightarrow\leftarrow\downarrow\uparrow

\newarrowhead{=>}\Rightarrow\Leftarrow{\@cmex7F}{\@cmex7E}

\newarrowhead{harpoon}\rightharpoonup\leftharpoonup\downharpoonleft
\upharpoonleft

\def\twoheaddownarrow{\rlap{$\downarrow$}\raise-.5ex\hbox{$\downarrow$}}
\def\twoheaduparrow{\rlap{$\uparrow$}\raise.5ex\hbox{$\uparrow$}}
\newarrowhead{->>}\twoheadrightarrow\twoheadleftarrow\twoheaddownarrow
\twoheaduparrow

\def\ltvee{\mkern-1mu{\lessthan}\mkern.4mu}
\newarrowtail{vee}\greaterthan\ltvee\vee\wedge

\newarrowtail{littlevee}{\scriptaxis\greaterthan}{\mkern-1mu\scriptaxis
\lessthan}{\scriptstyle\vee}{\scriptstyle\wedge}\ifx\boldmath\CD@qK
\newarrowtail{boldlittlevee}{\scriptaxis\greaterthan}{\mkern-1mu\scriptaxis
\lessthan}{\scriptstyle\vee}{\scriptstyle\wedge}\else\newarrowtail{%
boldlittlevee}{\boldscriptaxis\greaterthan}{\mkern-1mu\boldscriptaxis
\lessthan}{\boldscript\vee}{\boldscript\wedge}\fi

\newarrowtail{curlyvee}\succ{\mkern-1mu{\prec}\mkern.4mu}\curlyvee\curlywedge

\def\rttriangle{\mkern1.2mu\triangleright}
\newarrowtail{triangle}\rttriangle\lhtriangle\dhtriangle\uhtriangle
\newarrowtail{blacktriangle}\blacktriangleright{\mkern-1mu\blacktriangleleft
\mkern.4mu}\dhblack\uhblack\newarrowtail{littleblack}{\scriptaxis
\blacktriangleright\mkern-2mu}{\mkern-1mu\scriptaxis\blacktriangleleft}%
\dhlblack\uhlblack

\def\rtla{\hbox{\setbox0=\lnchar55\dimen0=\wd0\kern-.5\dimen0\ht0\z@\raise
\axisheight\box0\kern-.2\dimen0}}
\def\ltla{\hbox{\setbox0=\lnchar33\dimen0=\wd0\kern-.15\dimen0\ht0\z@\raise
\axisheight\box0\kern-.5\dimen0}}
\def\dtla{\vbox{\setbox0=\rlap{\lnchar77}\dimen0=\ht0\kern-.7\dimen0\box0%
\kern-.1\dimen0}}
\def\utla{\vbox{\setbox0=\rlap{\lnchar66}\dimen0=\ht0\kern-.1\dimen0\box0%
\kern-.6\dimen0}}
\newarrowtail{LaTeX}\rtla\ltla\dtla\utla

\def\rtvvee{\gg\mkern-3mu}
\def\ltvvee{\mkern-3mu\ll}
\def\dtvvee{\vbox{\hbox{$\vee$}\kern-.6ex \hbox{$\vee$}\vss}}
\def\utvvee{\vbox{\vss\hbox{$\wedge$}\kern-.6ex \hbox{$\wedge$}\kern\z@}}
\newarrowtail{doublevee}\rtvvee\ltvvee\dtvvee\utvvee

\def\ltlala{\ltla\kern.3em\ltla}
\def\rtlala{\rtla\kern.3em\rtla}
\def\utlala{\hbox{\utla\raise-.6ex\utla}}
\def\dtlala{\hbox{\dtla\lower-.6ex\dtla}}
\newarrowtail{doubleLaTeX}\rtlala\ltlala\dtlala\utlala

\def\utbar{\vrule height 0.093ex depth0pt width 0.4em}
\let\dtbar\utbar
\def\rtbar{\mkern1.5mu\vrule height 1.1ex depth.06ex width .04em\mkern1.5mu}%
\let\ltbar\rtbar
\newarrowtail{mapsto}\rtbar\ltbar\dtbar\utbar
\newarrowtail{|}\rtbar\ltbar\dtbar\utbar

\def\rthooka{\raisehook{}+\subset\mkern-1mu}
\def\lthooka{\mkern-1mu\raisehook{}+\supset}
\def\rthookb{\raisehook{}-\subset\mkern-2mu}
\def\lthookb{\mkern-1mu\raisehook{}-\supset}

\def\dthooka{\shifthook{}+\cap}
\def\dthookb{\shifthook{}-\cap}
\def\uthooka{\shifthook{}+\cup}
\def\uthookb{\shifthook{}-\cup}

\newarrowtail{hooka}\rthooka\lthooka\dthooka\uthooka\newarrowtail{hookb}%
\rthookb\lthookb\dthookb\uthookb

\ifx\boldmath\CD@qK\newarrowtail{boldhooka}\rthooka\lthooka\dthooka\uthooka
\newarrowtail{boldhookb}\rthookb\lthookb\dthookb\uthookb\newarrowtail{%
boldhook}\rthooka\lthooka\dthookb\uthooka\else\def\rtbhooka{\raisehook
\boldmath+\subset\mkern-1mu}
\def\ltbhooka{\mkern-1mu\raisehook\boldmath+\supset}
\def\rtbhookb{\raisehook\boldmath-\subset\mkern-2mu}
\def\ltbhookb{\mkern-1mu\raisehook\boldmath-\supset}
\def\dtbhooka{\shifthook\boldmath+\cap}
\def\dtbhookb{\shifthook\boldmath-\cap}
\def\utbhooka{\shifthook\boldmath+\cup}
\def\utbhookb{\shifthook\boldmath-\cup}
\newarrowtail{boldhooka}\rtbhooka\ltbhooka\dtbhooka\utbhooka\newarrowtail{%
boldhookb}\rtbhookb\ltbhookb\dtbhookb\utbhookb\newarrowtail{boldhook}%
\rtbhooka\ltbhooka\dtbhooka\utbhooka\fi

\def\dtsqhooka{\shifthook{}+\sqcap}
\def\ltsqhooka{\mkern-1mu\raisehook{}+\sqsupset}
\def\rtsqhooka{\raisehook{}+\sqsubset\mkern-1mu}
\def\utsqhooka{\shifthook{}+\sqcup}
\newarrowtail{sqhook}\rtsqhooka\ltsqhooka\dtsqhooka\utsqhooka

\newarrowtail{hook}\rthooka\lthookb\dthooka\uthooka\newarrowtail{C}\rthooka
\lthookb\dthooka\uthooka

\newarrowtail{o}\hho\hho\circ\circ
\newarrowtail{O}\hhO\hhO{\scriptstyle\bigcirc}{\scriptstyle\bigcirc}

\newarrowtail{X}\lhtimes\rhtimes\uhtimes\dhtimes\newarrowtail+++++

\newarrowtail{Y}\Yright\Yleft\Ydown\Yup

\newarrowtail{harpoon}\leftharpoondown\rightharpoondown\upharpoonright
\downharpoonright

\newarrowtail{<=}\Leftarrow\Rightarrow{\@cmex7E}{\@cmex7F}

\newarrowfiller{=}=={\@cmex77}{\@cmex77}
\def\vfthree{\mid\!\!\!\mid\!\!\!\mid}
\newarrowfiller{3}\equiv\equiv\vfthree\vfthree

\def\vfdashstrut{\vrule width0pt height1.3ex depth0.7ex}
\def\vfthedash{\vrule width\CD@LF height0.6ex depth 0pt}
\def\hfthedash{\CD@AJ\vrule\horizhtdp width 0.26em}
\def\hfdash{\mkern5.5mu\hfthedash\mkern5.5mu}
\def\vfdash{\vfdashstrut\vfthedash}
\newarrowfiller{dash}\hfdash\hfdash\vfdash\vfdash

\newarrowmiddle+++++

\iffalse
\newarrow{To}----{vee}
\newarrow{Arr}----{LaTeX}
\newarrow{Dotsto}....{vee}
\newarrow{Dotsarr}....{LaTeX}
\newarrow{Dashto}{}{dash}{}{dash}{vee}
\newarrow{Dasharr}{}{dash}{}{dash}{LaTeX}
\newarrow{Mapsto}{mapsto}---{vee}
\newarrow{Mapsarr}{mapsto}---{LaTeX}
\newarrow{IntoA}{hooka}---{vee}
\newarrow{IntoB}{hookb}---{vee}
\newarrow{Embed}{vee}---{vee}
\newarrow{Emarr}{LaTeX}---{LaTeX}
\newarrow{Onto}----{doublevee}
\newarrow{Dotsonarr}....{doubleLaTeX}
\newarrow{Dotsonto}....{doublevee}
\newarrow{Dotsonarr}....{doubleLaTeX}
\else
\newarrow{To}---->
\newarrow{Arr}---->
\newarrow{Dotsto}....>
\newarrow{Dotsarr}....>
\newarrow{Dashto}{}{dash}{}{dash}>
\newarrow{Dasharr}{}{dash}{}{dash}>
\newarrow{Mapsto}{mapsto}--->
\newarrow{Mapsarr}{mapsto}--->
\newarrow{IntoA}{hooka}--->
\newarrow{IntoB}{hookb}--->
\newarrow{Embed}>--->
\newarrow{Emarr}>--->
\newarrow{Onto}----{>>}
\newarrow{Dotsonarr}....{>>}
\newarrow{Dotsonto}....{>>}
\newarrow{Dotsonarr}....{>>}
\fi

\newarrow{Implies}===={=>}
\newarrow{Project}----{triangle}
\newarrow{Pto}----{harpoon}
\newarrow{Relto}{harpoon}---{harpoon}

\newarrow{Eq}=====
\newarrow{Line}-----
\newarrow{Dots}.....
\newarrow{Dashes}{}{dash}{}{dash}{}

\newarrow{SquareInto}{sqhook}--->

\newarrowhead{cmexbra}{\@cmex7B}{\@cmex7C}{\@cmex3B}{\@cmex38}
\newarrowtail{cmexbra}{\@cmex7A}{\@cmex7D}{\@cmex39}{\@cmex3A}
\newarrowmiddle{cmexbra}{\braceru\bracelu}{\bracerd\braceld}{\vcenter{%
\hbox@maths{\@cmex3D\mkern-2mu}}}
{\vcenter{\hbox@maths{\mkern2mu\@cmex3C}}}
\newarrow{@brace}{cmexbra}-{cmexbra}-{cmexbra}
\newarrow{@parenth}{cmexbra}---{cmexbra}
\def\rightBrace{\d@brace[thick,cmex]}
\def\leftBrace{\u@brace[thick,cmex]}
\def\upperBrace{\r@brace[thick,cmex]}
\def\lowerBrace{\l@brace[thick,cmex]}
\def\rightParenth{\d@parenth[thick,cmex]}
\def\leftParenth{\u@parenth[thick,cmex]}
\def\upperParenth{\r@parenth[thick,cmex]}
\def\lowerParenth{\l@parenth[thick,cmex]}

\let\hEq\rEq
\let\vEq\uEq

\def\labelstyle{
\ifincommdiag
\textstyle
\else
\scriptstyle
\fi}
\let\objectstyle\displaystyle

\newdiagramgrid{pentagon}{0.618034,0.618034,1,1,1,1,0.618034,0.618034}{1.%
17557,1.17557,1.902113,1.902113}

\newdiagramgrid{perspective}{0.75,0.75,1.1,1.1,0.9,0.9,0.95,0.95,0.75,0.75}{0%
.75,0.75,1.1,1.1,0.9,0.9}

\diagramstyle[
dpi=300,
vmiddle,nobalance,
loose,
thin,
pilespacing=10pt,%
shortfall=4pt,
]

\ifx\CD@qK\else\CD@PK\relax\CD@FF\CD@e\fi\fi

\CD@vE\CD@hK\else\fi\else\fi\cdrestoreat
\usepackage{amssymb}
\newcommand{\ch}{\operatorname{ch}}

\newcommand{\chd}{\operatorname{chd}}

\newcommand{\Tr}{\operatorname{Tr}}
\newcommand{\tr}{\operatorname{tr}}

\newcommand{\und}{\underline}

\newcommand{\OO}{{\mathcal O}}
\newcommand{\Sym}{\operatorname{Sym}}

\newcommand{\NN}{{\mathcal N}}

\newcommand{\BB}{{\mathcal B}}

\newcommand{\Stab}{\operatorname{Stab}}

\renewcommand{\Re}{\operatorname{Re}}

\newcommand{\lan}{\langle}
\newcommand{\ran}{\rangle}
\newcommand{\Coh}{\operatorname{Coh}}

\newcommand{\CC}{{\mathcal C}}

\renewcommand{\P}{{\Bbb P}}

\newcommand{\si}{\sigma}

\newcommand{\Pic}{\operatorname{Pic}}

\newcommand{\de}{\delta}
\newcommand{\eps}{\epsilon}

\numberwithin{equation}{section}

\newtheorem{thm}{Theorem}[section]
\newtheorem{prop}[thm]{Proposition}
\newtheorem{lem}[thm]{Lemma}
\newtheorem{cor}[thm]{Corollary}
\newtheorem{rem}[thm]{Remark}
\newenvironment{defi}{\vspace{3mm}\noindent
{\bf Definition.}}{\vspace{3mm}}

\newcommand{\id}{\operatorname{id}}

\newcommand{\ov}{\overline}

\renewcommand{\Im}{\operatorname{Im}}

\newcommand{\TS}{\operatorname{TS}}
\newcommand{\rk}{\operatorname{rk}}

\newcommand{\FF}{{\mathcal F}}
\newcommand{\TT}{{\mathcal T}}
\newcommand{\HH}{{\mathcal H}}
\newcommand{\KK}{{\mathcal K}}
\newcommand{\PP}{{\mathcal P}}
\newcommand{\UU}{{\mathcal U}}

\newcommand{\fH}{{\mathfrak H}}
\newcommand{\Om}{\Omega}

\newcommand{\Hom}{\operatorname{Hom}}
\newcommand{\Ext}{\operatorname{Ext}}
\newcommand{\End}{\operatorname{End}}

\renewcommand{\a}{\alpha}
\renewcommand{\b}{\beta}
\newcommand{\om}{\omega}
\newcommand{\De}{\Delta}
\newcommand{\la}{\lambda}
\renewcommand{\th}{\theta}
\newcommand{\C}{{\Bbb C}}
\newcommand{\R}{{\Bbb R}}
\newcommand{\Z}{{\Bbb Z}}
\newcommand{\Q}{{\Bbb Q}}

\newcommand{\wt}{\widetilde}
\newcommand{\ot}{\otimes}

\newcommand{\sub}{\subset}

\newcommand{\LG}{{\bf LG}}
\newcommand{\NS}{\operatorname{NS}}
\newcommand{\GL}{\operatorname{GL}}

\newcommand{\Amp}{\operatorname{Amp}}
\newcommand{\strictsub}{\subsetneqq}
\newcommand{\bH}{{\mathbf H}}
\newcommand{\A}{{\mathbb A}}

\title{Boundary $t$-structures on derived categories of abelian surfaces. I}
\author{Alexander Polishchuk}
\address{Department of Mathematics, University of Oregon, Eugene, OR 97405}
\email{apolish@math.uoregon.edu}
\thanks{Supported in part by NSF grant DMS-2349388 and by the Simons Travel grant MPS-TSM-00002745}

\begin{document}

\begin{abstract}
We construct and study the $t$-structures on the derived category $D^b(\Coh A)$, where $A$ is an abelian surface, associated with the
$\R$-points of the variety $\LG_A$ whose $\Q$-points parametrize Lagrangian abelian subvarieties in $A\times\hat{A}$.
We show that one can associate with each of them a mass function lying in the Thurston boundary of $\Stab(D^b(A))/\C$, defined in \cite{BDL}. 
As a byproduct, we prove piecewise polynomiality of the cohomological rank functions introduced in \cite{JP} on the entire $\R$ (still for $\dim A=2$).
In the case of Picard rank $1$ abelian surface, we give a complete description of the Thurston compactification of $\Stab(D^b(A))/\C$.
\end{abstract}

\maketitle

\section{Introduction}

Let $A$ be an abelian variety, and let $D^b(A)$ denote the bounded derived category of coherent
sheaves on $A$. In \cite{P-phases} we associated with $A$ a certain algebraic variety $\LG_A$ over $\Q$, such that
the set $\LG_A(\Q)$ is in bijection with {\it Lagrangian} abelian subvarieties in $A\times \hat{A}$ (with respect to the canonical skew-symmetric self-duality of $A\times\hat{A}$). 
We showed that this set is also in bijection with a certain set of $t$-structures on $D^b(A)$ (up to a shift), which includes the standard $t$-structure. 
The goal of this paper is to prove that in the case $\dim A=2$ the points in $\LG_A(\R)$ still define certain limiting $t$-structures and to explore their relation to
Bridgeland stability conditions on $D^b(A)$ (our picture also has a simple analog in the case $\dim A=1$).
In particular, we will show that each of the $t$-structures parametrized by $\LG_A(\R)$ corresponds to a point in the Thurston boundary of the space of stability conditions,
as defined by Bapat, Deopurkar and Licata in \cite{BDL}.


Recall that the group of autoequivalences of $D^b(A)$ is closely related to $\Z$-points of an algebraic group $U=U_{A\times\hat{A}}$ defined over $\Z$ (see \cite{Mukai-spin},
\cite[Sec.\ 1.3]{P-phases} and Sec.\ \ref{LG-sec} below). 
In \cite{P-phases} we showed that the elements of the corresponding group of $\Q$-points $U(\Q)$ still 
give rise to endofunctors of $D^b(A)$ whose compositions are expressed in terms of the product in $U(\Q)$.

Let $\TS(A)$ denote the set of (bounded nondegenerate) $t$-structures on $D^b(A)$ invariant under translations and tensoring by $\Pic^0(A)$. We refer to such $t$-structures as $\bH$-invariant (here $\bH$ refers to the Heisenberg groupoid, see e.g., \cite[Sec.\ 2.1]{P-phases}). Note that $\Z$ acts on $\TS(A)$ by shifts. 
Then the group $U(\Q)$ acts naturally on the set $\TS(A)/\Z$, and one can consider the orbit of the standard $t$-structure.
The elements of this orbit were called {\it quasi-standard $t$-structures} in \cite{P-phases}, and were shown to correspond to points of $\LG_A(\Q)$ in a way compatible
with the natural $U(\Q)$ action on $\LG_A(\Q)$. 

More precisely, we defined in \cite{P-phases} the central extension $\wt{U(\Q)}$ of $U(\Q)$ by $\Z$ such that for each point
$g\in \wt{U(\Q)}$, there is a corresponding endofunctor $\Phi_g$ on $D^b(A)$. Also, we defined a $\Z$-torsor $\wt{\LG(\Q)}\to \LG(\Q)$, such that
$\wt{U(\Q)}$ acts (transitively) on $\wt{\LG(\Q)}$, and constructed a map
\begin{equation}\label{LG-TS-map}
\wt{\LG(\Q)}\to \TS(A): \wt{L}\mapsto (D^{\le 0}_{\wt{L}},D^{\ge 0}_{\wt{L}}),
\end{equation} 
such that for $g\in \wt{U(\Q)}$, one has
$$\Phi_g(D^{\le 0}_{\wt{L}})\sub D^{\le 0}_{g(\wt{L})}.$$

Our first main result (see Theorem \ref{ab-surface-t-str-thm}) is that in the case $\dim A=2$ the map \eqref{LG-TS-map} extends to a map from $\wt{\LG(\R)}$, the natural $\Z$-torsor over $\LG(\R)$. Furthermore, there is some partial continuity property for the extended map: the aisle $D^{\le 0}_{\wt{L}}$ can be recovered from the nearby rational aisles, if one moves in ``ample" direction from $\wt{L}$ (see Sec.\ \ref{LG-t-str-sec} for a more precise statement). The extended map is still $\wt{U(\Q)}$-equivariant.

We then explore in which sense these boundary $t$-structures are limiting for the $t$-structures associated with Bridgeland stabilities, as points of the complexified ample cone 
$D_A$ approach the boundary. Namely, we show that under a controled approach of the boundary point $\b\in \NS(A)_\R$ the cohomology sheaves with respect to some Bridgeland stabilities approximate cohomology sheaves with respect to the boundary $t$-structure associated with $\b$ (see Prop.\ \ref{Om-R-prop}).

One nice approach to treating boundary phenomena for Bridgeland stabilities is the Thurston compactification of the space of stability conditions,
defined by Bapat, Deopurkar and Licata in \cite{BDL}. More precisely, they consider the quotient $\Stab/\C$ by the natural $\C$-action, and compactify it
in terms of the mass functions associated with stabilities. We show (see Theorem \ref{Th-Mb-thm} and Corollary \ref{Th-LG-cor} that for an abelian surface, 
every point of $\LG(\R)$ gives rise to a limiting mass function which lies in the Thurston compactification of $\Stab(D^b(A))/\C$.

In the case of abelian surfaces with Picard rank one, 
we give a complete description of the Thurston compactification of $\Stab(D^b(A))/\C$ (see Theorem \ref{Th-boundary-thm}).
Namely, in this case there is a natural identification
$$\Stab(D^b(A))/\C\simeq \Sym^2(\fH),$$
where $\fH$ is an upper half-plane, and we prove that the Thurston compactification is given by $\Sym^2(\ov{\fH})$,
where $\ov{\fH}$ is the closed unit disk viewed as a compactification of $\fH$: $\ov{\fH}=\fH\cup \P^1(\R)$.

As a byproduct of our construction of boundary $t$-structures we prove in the case of polarized abelian surfaces the piecewise polynomiality of the cohomological rank functions of
Jiang-Pareschi \cite{JP} (see Corollary \ref{coh-rk-cor}). Our proof holds in any characteristic. A different proof of this result in characteristic zero was obtained independently by Lahoz 
in \cite{Lahoz}. In loc.~cit. he also studies critical points of these functions and gives some applications.

In the follow up paper we will study the relation between the hearts $\HH_\b\sub D^b(A)$ associated with $\b\in \NS(A)_\R$ and holomorphic bundles on noncommutative tori
generalizing to abelian surfaces the results of \cite{PS}, \cite{P-cl}.

The paper is organized as follows. In Sec.\ \ref{quasi-standard-sec} we discuss quasi-standard $t$-structures. In particular, in Proposition \ref{Uq-prop} we give
several useful characterizations of quasi-standard $t$-structures associated with elements of $\NS(A)_\Q$. Then in Sec.\ \ref{irr-pre-sec} we begin the study of the limiting 
preaisles associated with elements of $\NS(A)_\R$. In Sec.\ \ref{d-b-sec} we study positivity of the corresponding generalized rank functions and in Sec.\ \ref{coh-rk-fun-sec} we relate these functions to the cohomological rank functions of Jiang-Pareschi \cite{JP}. In Sec.\ \ref{boundary-t-str} we prove our main result (Theorem \ref{ab-surface-t-str-thm})
constructing boundary $t$-structures on abelian surfaces. We deduce piecewise polynomiality of the cohomological rank functions in Corollary \ref{coh-rk-cor}.
In Sec.\ \ref{limit-t-str-sec} we show that our boundary $t$-structures can be obtained as limits of interior $t$-structures (i.e., those corresponding to Bridgeland stabilities) in appropriate sense. In Sec.\ \ref{Th-sec} we study Thurston compactifications of $\Stab(A)/\C$ for abelian surfaces $A$.
We show that each limiting mass function associated with a boundary $t$-structure corresponds to a point of this compactification (see Corollary \ref{Th-LG-cor}). Then we give a complete description of the Thurston compactification of $\Stab(D^b(A))/\C$ in the case $\NS(A)=\Z$ (see Theorem \ref{Th-boundary-thm}).

\medskip

\noindent
{\it Conventions}.
We work over an algebraically closed field of arbitrary characteristic.
We always consider preaisles in $D^b(A)$ closed under direct summands, so $\lan S\ran_{pa}$ denotes a minimal preaisle closed under direct summands containing $S$.
All Bridgeland stabilities are assumed to be numerical with support property (hence full). All $t$-structures are assumed to be bounded and nondegenerate.

\medskip

\noindent
{\it Acknowledgment}.
I thank Alexander Efimov for useful conversations.

\medskip

\noindent
{\it AI Disclosure}.
This work was supported in part by a grant of access to OpenAI models through the ChatGPT for Academic Researchers program.
Some of the key proofs were proposed by ChatGPT.
The paper was written by the author, who is responsible for its correctness.

\section{Quasi-standard $t$-structures}\label{quasi-standard-sec}

\subsection{The variety $\LG$ and the $\Z$-covering $\wt{\LG(\R)}\to \LG(\R)$}\label{LG-sec}

Let $A$ be an abelian variety of dimension $g$. Set
$$N_\Q:=\NS(A)_\Q, \ \ N_\R:=\NS(A)_\R, \ \ N_\C:=\NS(A)_\C,$$
and let $\Amp\sub N_\R$ denote the ample cone. 
We also consider the symmetric tube domain
$$D_A:=N_\R+i\Amp\sub N_\C.$$

Set $\LG=\LG_A$. 
Recall that the points of $\LG(\R)$ can be described as $(x:y)$, where $x\in \End(A)_\R$, $y\in \Hom(A,\hat{A})_\R$, with
$\hat{y}x=\hat{x}y$ and
$$\End(A)_\R x+\Hom(\hat{A},A)_\R y=\End(A)_\R,$$
with $(x':y')=(x:y)$ whenever $x'=x\a$, $y'=y\a$ for $\a\in (\End(A)_\R)^*$.

The $R$-points of the group $U=U_{A\times\hat{A}}$ are given by matrices $g=\left(\begin{matrix} a & b\\ c& d\end{matrix}\right)\in \End(A\times\hat{A})_R^*$
such that
$$g^{-1}=\left(\begin{matrix} \hat{d} & -\hat{b} \\ -\hat{c} & \hat{a}\end{matrix}\right).$$
The group $U(\R)$ acts naturally on $\LG(\R)$ and on $\LG(\C)$ by $g(x:y)=(ax+by:cx+dy)$.
The action on $\LG(\R)$ is transitive (see \cite[Prop.\ 1.4.3]{P-phases}).

The tube domain $D_A$ embeds into $\LG(\C)$ by $z\mapsto (1:z)$. The image of $D_A$ is $U(\R)$-invariant, and the action of $U(\R)$ on $D_A$ is given by
$$g(z)=(c+dz)(a+bz)^{-1}$$
(see \cite[Sec.\ 5]{Mukai-spin}, \cite[Sec.\ 8]{GLO}).

The central extension $\wt{U(\R)}\to U(\R)$ by $\Z$ is defined in \cite[Sec.\ 2.3]{P-phases}\footnote{This central extension is denoted by $U^\Delta$ in \cite{P-phases}} by choosing a branch of $\om\mapsto (-2\pi i)^{-1}\log\deg(a+b\om)$ on $D_A$ for
$g=\left(\begin{matrix} a & b\\ c& d\end{matrix}\right)$. This central extension has a canonical splitting over the stabilizer of a point in $\LG(\R)$, so we get a
$\Z$-torsor $\wt{\LG(\R)}\to \LG(\R)$, and $\wt{U(\R)}$ acts transitively on $\wt{\LG(\R)}$.
Explicitly this $\Z$-torsor is defined by a choice (for $(x:y)\in\LG(\R)$)
of $f\in \OO(D_A)/i\R$, such that $\exp(2\pi i f(\om))$ agrees up to positive constant factor with 
the function $\om\mapsto\deg(\om x-y)$.

There is a natural section of this torsor over $N_\R\sub \LG(\R)$ specified by choosing the branch of $\om\mapsto\log\deg(\om-y)$ on $D_A$ such that $\Im \log(deg(iH))=-g\pi$ for
ample $H$ (see \cite[Prop.\ 3.2.3]{P-phases}).

The elements $g$ of the restricted central extension $\wt{U(\Q)}\to U(\Q)$ give rise to certain LI-functors $\Phi_g$ from $D^b(A\times \hat{A})$, viewed up to translations and tensoring with $\Pic^0(A)$ (see \cite[Sec.\ 2.1]{P-phases}). This gives a homomorphism once we quotient out the monoid of endofunctors by the submonoid $\mathbb{N}^*$ (corresponding to direct sums of several copies of the identity functor).

The points of the restricted $\Z$-torsor $\wt{\LG(\Q)}\to \LG(\Q)$ were shown in \cite[Prop.\ 3.2.3]{P-phases} to parametrize LI-objects in $A$ (up to a certain equivalence).
By considering the classes in the numerical Grothendieck group $\NN(A)$, we get a map
$$\wt{\LG(\Q)}/2\Z\to \NN(\A)_\Q/\Q_{>0}.$$
It was shown in \cite[Eq.\ (3.2.7)]{P-phases} that this map extends to a $\wt{U(\R)}$-equivariant continuous map
\begin{equation}\label{LI-map-eq}
\wt{\LG(\R)}/2\Z\to \NN(A)_\R/\R_{>0}.
\end{equation}
On the natural section over $N_\R$ this map sends $\b\in N_\R$ to $\R_{>0}\cdot e^\b$.

\subsection{Quasi-standard $t$-structures and semihomogeneous bundles}

We refer to \cite{Mukai-semihom} for basics on semihomogeneous vector bundles on abelian varieties.

For each $D\in N_\Q$, choose a simple semihomogeneous vector bundle $V_D$ on $A$ with 
the slope
$$\frac{c_1(V_D)}{\rk(V_D)}=D.$$
Such $V_D$ exists and is unique up to tensoring with $\Pic^0(A)$. Furthermore, we have
$$\ch(V_D)=r_D e^D.$$
We have $V_D^\vee\simeq V_{-D}\ot P$ for some $P\in\Pic^0(A)$.
Also, $V_{D_1}\ot V_{D_2}$ is an extension of  
bundles of the form $V_{D_1+D_2}\ot P$ with $P\in \Pic^0(A)$. 

Recall that we have a bijection $F\mapsto \wt{L}_F$ from LI-objects (up to some equivalence) to $\wt{LG}_A(\Q)$.
There is a canonical section
\begin{equation}\label{can-sec-eq}
s:N_\R\to \wt{\LG(\R)},
\end{equation}
see \cite[Eq.\ (3.2.6)]{P-phases}, such that $s(D)=\wt{L}_{V_D}$.

The map \eqref{LG-TS-map} from $\wt{\LG(\Q)}$ to the set of $t$-structures is $\wt{U(\Q)}$-equivariant, so it is uniquely determined by
its restriction to the above canonical section (using Lemma \ref{u-L-N-lem} below).
The quasi-standard $t$-structure associated with $\wt{L}_{V_q}$, where $q\in N_\Q$, has the following characterization:
\begin{align}\label{D-q-def-eq}
&D^{\le 0}_q:=D^{\le 0}_{\wt{L}_{V_q}}=\{F\in D^b(A) \ |\ \Hom^{<0}(F, V_q\ot P)=0, \text{ for all } P\in\Pic^0(A)\} \nonumber\\
&=\{F\in D^b(A) \ |\ \Hom^{>g}(V_q\ot P,F)=0, \text{ for all } P\in \Pic^0(A)\},
\end{align}
see \cite[Rem.\ 4.1.4.1]{P-phases}.

By $\lan S\ran_{pa}$ we denote the preaisle generated by objects $S$, i.e., this is the smallest subcategory containing $S$
which is closed under extensions, $F\mapsto F[1]$ and direct summands.

\begin{prop}\label{Uq-prop}
(i) For $q\in N_\Q$, set 
$$\UU_q:=D^{\le 0}_q[g].$$ Then one has for any $\eps>0$ and any integer ample class $H$,
\begin{align*}
&\UU_q=\lan V_D\ot P \ | \ P\in \Pic^0(A), D\in N_\Q, D-q\in \Amp \ran_{pa}\\
&=\lan V_D\ot P \ |\ P\in \Pic^0(A), D=q+xH, 0<x<\eps, x\in\Q\ran_{pa}.
\end{align*}
In particular, $\UU_{q'}\sub \UU_q$ whenever $q'-q\in \Amp$.

\noindent
(ii) Let $||\cdot ||$ be some norm on the vector space $N_\R$.
For $q\in N_\Q$, the object $E\in D^b(A)$ is in $D_q^{[a,b]}[g]$ if and only if
there exists $\eps>0$ such that $\Hom^i(V_D\ot P,E)=0$ for $i\not\in [a,b]$ whenever $D-q\in \Amp$ and $||D-q||<\eps$.
Equivalently, for a fixed rational ample class $H$, one can require existence of $\eps>0$ such that
$\Hom^i(V_D\ot P,E)=0$ for $i\not\in [a,b]$ holds whenever $D=q+xH$ with $0<x<\eps$.
\end{prop}

\begin{proof}
(i) Let us first prove this in the case $q=0$. Let 
$\Phi:D^b(A)\to D^b(\hat{A}), \ \ \Phi':D^b(\hat{A})\to D^b(A)$ denote the Fourier transforms
(recall that $\Phi'\circ\Phi\simeq [-1]_A^*[-g]$).
Then it is easy to see that 
$$D^{\le 0}_0=\Phi'(D^{\le 0}),$$
where $D^{\le 0}\sub D^b(\hat{A})$ is the aisle of the standard $t$-structure.
Equivalently,
$$\UU_0=\{F\in D^b(A) \ |\ \Phi(F)\in D^{\le 0}\}.$$

Let $M$ be a symmetric ample line bundle on $\hat{A}$. Then for any constant $C>0$,
$\UU_0$ is generated as a preaisle by the simple semihomogeneous bundles 
$$W_n=\Phi'(M^{-n})[g], \ \ n>C.$$
The slope of $W_n$ is 
$$D_n=(n\phi_M)^{-1}\in \Amp(A).$$
Note that for an appropriate choice of $M$, we get $D_n=\eps_n H$, where $\eps_n\to 0$.
Hence, we get the inclusion 
$$\UU_0\sub \lan V_D\ot P \ |\ P\in \Pic^0(A), D=xH, 0<x<\eps\ran_{pa}.$$

Conversely, for $D\in \Amp(A)$, each semihomogeneous bundle $V_D\ot P$ satisfies $IT(0)$.
Hence, $\Phi(V_D\ot P)\in D^{\le 0}$. This shows that $V_D\ot P\in \UU_0$, giving the inclusion
$$\lan V_D\ot P \ | \ P\in \Pic^0(A), D\in \Amp(A) \ran_{pa}\sub \UU_0.$$
Thus, we proved the assertion for $q=0$.

Now consider an arbitrary $q\in N_\Q$. It follows easily from \eqref{D-q-def-eq} that 
\begin{equation}\label{aisle-q-0-eq}
F\in \UU_q \ \iff \ V_q^\vee\ot F\in \UU_0.
\end{equation}

We claim that
$$\UU_q=\lan V_q\ot \UU_0\ran_{pa}.$$
Indeed, since the bundle 
$$Q:=V_q\ot V_q^\vee$$ 
is homogeneous, it can be filtered by line bundles in $\Pic^0(A)$ (see \cite[Thm.\ 4.17]{Mukai-semihom}).
Hence, \eqref{aisle-q-0-eq} implies the inclusion $V_q\ot \UU_0\sub \UU_q$.

In characteristic zero the other inclusion, $\UU_q\sub \lan V_q\ot \UU_0\ran_{pa}$ would follow immediately from the fact that $\OO$ is a direct summand in $V_q\ot V_q^\vee$.
In arbitrary characteristic, we argue as follows. Fix $F\in \UU_q$. Since $V_q^{\vee}\ot F\in \UU_0$, we see that 
\begin{equation}\label{WF-U0-eq}
Q\ot F\in V_q\ot \UU_0.
\end{equation}
From the natural exact sequence of homogeneous bundles
$$0\to K\to Q\rTo{\tr} \OO\to 0,$$ 
we get for each $i\ge 0$ an exact sequence
$$0\to K^{\ot (i+1)}\to Q\ot K^{\ot i}\to K^{\ot i}\to 0.$$
Splicing these sequences together we get for every $m\ge 1$, an exact complex of the form
$$0\to K^{\ot m}\to Q\ot K^{\ot (m-1)}\to \ldots \to Q\ot K\to Q\to \OO\to 0,$$ 
from which we get an exact triangle of the form
\begin{equation}\label{K-Cm-triangle}
K^{\ot m}[m-1]\to C_m\to \OO\to K^{\ot m}[m],
\end{equation}
where every term in $C_m$ is the tensor product of $Q$ with a homogeneous bundle. Hence, from \eqref{WF-U0-eq} we get that
$$C_m\ot F\in \lan V_q\ot\UU_0\ran_{pa}.$$
Finally, for sufficiently large $m$, we have $\Hom(F,K^{\ot m}\ot F[m])=0$, so 
tensoring the triangle \eqref{K-Cm-triangle} with $F$, we get that $F$ is a direct summand in $C_m\ot F$, so
$$F\in \lan V_q\ot \UU_0\ran_{pa}.$$

We deduce that
$\UU_q$ is generated as a preaisle by the semihomogeneous bundles $(V_q\ot W_n)_{n>C}$, which have slopes $q+D_n\in q+\Amp(A)$ with
$D_n=\eps_n H$, where $\eps_n<\eps$. Hence, the same is true if we replace $V_q\ot W_n$ by bundles of the form $V_{q+D_n}\ot P$.
Conversely, if $D-q\in\Amp(A)$ then the semihomogeneous bundle $V_q^\vee\ot V_D\ot P$ has slope in $\Amp(A)$, hence, it is in $\UU_0$,
so $V_D\ot P$ is in $\UU_q$.

\noindent
(ii) Assume first that $E\in D_q^{\ge 0}[g]$. Since for $D-q\in \Amp$ we have $V_D\ot P\in \UU_q=D_q^{\le 0}[g]$, it follows that
$\Hom^{<0}(V_D\ot P,E)=0$. Conversely, for any $\eps>0$, the objects $V_{D}\ot P$ for $D=q+xH$, $0<x<\eps$, generate $\UU_q$ as a preaisle (by part (i)).
Hence, the vanishing of $\Hom^{<0}(V_{D}\ot P,E)$ for all such $x$ implies that $E\in D_q^{\ge 0}[g]$.

Next, we claim that for any $E\in \UU_q=D_q^{\le 0}[g]$ there exists $\eps>0$ such that for any $D$ with $D-q\in \Amp$ and $||D-q||<\eps$, one has
$\Hom^{>0}(V_D\ot P,E)=0$. Indeed, the set of $E$ satisfying this property is a preaisle. Hence, it is enough to check that this is true for 
$E=V_{q'}\ot P_0$ where $q'-q\in \Amp\cap N_\Q$ (since such objects generate $\UU_q$). Since $\Amp$ is open, there exists $\eps>0$ such that $||D-q||<\eps$ implies that
$q'-D\in Amp$. Then $V_D^\vee \ot V_{q'}$ is an extension of bundles of the form $V_{q'-D}\ot P$, which have ample slope, so $V_D^\vee \ot V_{q'}\in\UU_0$. Hence, using
\eqref{D-q-def-eq}, we get
$$\Hom^{>0}(V_D\ot P,V_{q'}\ot P_0)=H^{>0}(A,V_D^\vee\ot V_{q'}\ot (P^{-1}P_0))=0.$$

Conversely, assume $\Hom^{>0}(V_{q+D_n}\ot P,E)=0$ for $n\gg 0$, where $D_n=(n\phi_M)^{-1}$ (here $M$ is a symmetric ample line bundle on $\hat{A}$ such that
$\phi_M^{-1}$ is proportional to $H$).
Then $\Hom^{>0}(W_n, V_q^\vee\ot E)=0$ for $n\gg 0$. Hence, $H^{>0}(\hat{A},M^n\ot \Phi(V_q^\vee\ot E))=0$ for $n\gg 0$, which by Serre's theorem implies that
$$\Phi(V_q^\vee\ot E)\in D^{\le 0}.$$  
Hence, $V_q^\vee\ot E\in \UU_0$, which implies that $E\in \UU_q$ by \eqref{aisle-q-0-eq}.
\end{proof}


\section{Irrational preaisles}\label{irr-pre-sec}

\subsection{Irrational preaisles and semihomogeneous bundles}

For every $\b\in N_\R$, let us set
$$\UU_\b:=\lan V_D\ot P \ | \ P\in \Pic^0(A), D\in N_\Q, D-\b\in \Amp \ran_{pa}=\cup_{q\in N_\Q, q-\b\in\Amp} \UU_q,$$
For $\b\in N_\Q$ this is the aisle of the corresponding $t$-structure. Note that $\UU_{\b'}\sub U_\b$ whenever $\b'-\b\in\Amp$.

We conjecture that for $\b\in N_\R$ this is still the aisle of a $t$-structure on $D^b(A)$. Below we will prove this for $\dim A=2$
(for $\dim A=1$ this is easy).
Even though in general we cannot prove this, we can give a characterization, similar to Proposition \ref{Uq-prop},
of the corresponding subcategories
$$\UU_\b^{[m,n]}:=\UU_\b[-n]\cap (\UU_\b[-m+1])^\perp.$$

\begin{prop}\label{Ub-prop}
(i) For $\b\in N_\R$, one has for any $\eps>0$,
\begin{align*}
&\UU_{\b}=\cup_{D\in N_\Q, D-\b\in\Amp, ||D-\b||<\eps} \UU_D\\
&=\lan V_D\ot P \ |\ P\in\Pic^0(A), D\in N_\Q, D-\b\in\Amp, ||D-\b||<\eps\ran_{pa}.
\end{align*}
For a fixed rational ample class $H$, for $\th\in\R$, one has for any $\eps>0$,
$$\UU_{\th H}=\cup_{r\in\Q, \th<r<\th+\eps}\UU_{rH}=\lan V_{rH}\ot P \ |\ P\in\Pic^0(A), \th<r<\th+\eps, r\in\Q\ran_{pa}.$$

\noindent
(ii) For $\b\in N_\R$, the object $E\in D^b(A)$ is in $\UU_\b^{[a,d]}$ if and only if
there exists $\eps>0$ such that $\Hom^i(V_D\ot P,E)=0$ for $i\not\in [a,d]$ whenever $D-\b\in \Amp$ and $||D-\b||<\eps$ ($D\in N_\Q$).
In the case $\b=\th H$, for a fixed rational ample class $H$, one can instead require existence of $\eps>0$ such that
$\Hom^i(V_{xH}\ot P,E)=0$ for $i\not\in [a,d]$ holds whenever $\th<x<\th+\eps$. 
\end{prop}

\begin{proof}
(i) Proposition \ref{Uq-prop}(i) easily implies the equality
$$\cup_{D-\b\in\Amp, ||D-\b||<\eps} \UU_D=\lan V_D\ot P \ |\ P\in\Pic^0(A), D-\b\in\Amp, ||D-\b||<\eps\ran_{pa}$$
and the similar equality for classes proportional to $H$.
Thus, we only need to check the inclusion of $\UU_\b$ (resp., $\UU_{\th H}$) into the union of $\UU_D$ over $D-\b\in\Amp$, $||D-\b||<\eps$ (resp. of $\UU_{rH}$ over $\th<r<\th+\eps$, $r\in\Q$), but this is also easy: given $D\in N_\Q$ such that $D-\b\in\Amp$, we can find $D_0\in N_\Q\cap (\b+\Amp)$ arbitrarily close to $\b$, so that $D-D_0\in\Amp$, and then
$V_D\ot P\in \UU_{D_0}$.

\noindent
(ii) Assume first $E\in (\UU_\b[1])^\perp$. Given any $D$ such that $D-\b\in \Amp$, pick any $q$ sufficiently close to $\b$ with $q-\b\in \Amp$. Then $D-q\in\Amp$.
We have $\UU_q\sub \UU_\b$, so $E\in (\UU_q[1])^\perp$, hence $\Hom^{<0}(V_D\ot P,E)=0$ by Proposition \ref{Uq-prop}.
Conversely, assume $\Hom^{<0}(V_D\ot P,E)=0$ for $D-\b\in\Amp$, $||D-\b||<\eps$. Then for any $q\in \b+\Amp$ such that $||q-\b||<\eps$, we have
$\Hom^{<0}(V_D\ot P,E)=0$ whenever $D\in q+\Amp$ and $||D-q||<\eps-||q-\b||$. Hence,
$E\in (\UU_q[1])^\perp$ for any such $q$, which implies that $E\in (\UU_\b[1])^\perp$.

Next, we observe that the set of $E$ such that there exists $\eps>0$ with $\Hom^{>0}(V_D\ot P,E)=0$ whenever $D-\b\in\Amp$ and $||D-\b||<\eps$, is a preaisle.
Thus, to check that $\UU_\b$ is contained in it, it suffices to check this for every $V_{D_0}\ot P_0$ with $D_0-\b\in\Amp$. As in the proof of Proposition \ref{Uq-prop},
we can choose $\eps>0$ such that $||D-\b||<\eps$ implies that $D_0-D\in\Amp$, which then gives the required vanishing.

Finally, assume $\Hom^{>0}(V_D\ot P,E)=0$ whenever $D-\b\in\Amp$ and $||D-\b||<\eps$. Pick $q\in N_\Q$ such that $q-\b\in\Amp$ and $||q-\b||<\eps/2$. 
Then for any $D\in q+\Amp$ with $||D-q||<\eps/2$ we have $\Hom^{>0}(V_D\ot P,E)=0$. By Proposition \ref{Uq-prop}, this implies that $E\in \UU_q\sub \UU_\b$.

In the case $\b=\th H$, we can repeat the above proof using only $D$ proportional to $H$.
\end{proof}

 Proposition \ref{Ub-prop}(ii) immediately implies the following partial continuity property for the map $\b\mapsto \UU_\b^{[a,d]}$.

\begin{cor}
For any sequence $(\b_n)$ in $N_\R$ converging to $\b\in N_\R$ such that $\b_n-\b\in\Amp$, for every object $E\in \UU_\b^{[a,d]}$, one has $E\in \UU_{\b_n}^{[a,d]}$
for sufficiently large $n$. 
\end{cor}

\subsection{Analogs of the rank function}\label{d-b-sec}

For $\b\in N_\R$ set
\begin{equation}\label{H-b-def}
\HH_\b:=\UU_\b\cap (\UU_\b[1])^\perp.
\end{equation}
Note that for $\b$ rational, $\HH_\b=\CC_\b[g]$, where $\CC_\b$ is the heart of the corresponding quasi-standard $t$-structure.

Let us associate with $\b\in N_\R$ the homomorphism $d_\b:K_0(D^b(A))\to \R$ given by
\begin{equation}\label{dim-function}
d_\b(F):=\ch^\b_g(F)=\int_{A}e^{-\b}\ch(F).
\end{equation}

For example, for $\b=0$ we have $d_0(F)=\chi(F)=\rk \Phi(F)$.

\begin{prop}
(i) For any $\b\in N_\R$ one has $d_\b(F)\ge 0$ for $F\in \HH_\b$.

\noindent
(ii) Let $H$ be an integer ample class, and suppose $\th\in\R$ is such that $1,\th,\ldots,\th^g$ are linearly independent over $\Q$ (where $g=\dim A$).
Then $d_{\th H}(F)>0$ for any nonzero $F\in \HH_{\th H}$.
\end{prop}

\begin{proof}
(i) Fix $F\in \HH_\b$. By Proposition \ref{Ub-prop}(ii), there exists $\eps>0$, such that $\Hom^i(V_D,F)=0$ for $i\neq 0$ whenever $D\in \b+\Amp$ and $||D-\b||<\eps$.
Hence, by Riemann-Roch,
$$\int_A \ch(V_D^\vee)\ch(F)=\chi(V_D^\vee\ot F)=\dim\Hom(V_D,F)\ge 0.$$
But $\ch(V_D^\vee)=\rk(V_D)e^{-D}$, hence we deduce that
$$\int_A e^{-D}\ch(F)\ge 0.$$
By continuity this implies that
$$d_\b(F)=\int_A e^{-\b}\ch(F)\ge 0.$$

\noindent
(ii) Suppose $d_{\th H}(F)=0$ for some $F\in \HH_{\th H}$. Since the function of $t\in\R$,
$$Q(t):=d_{tH}(F)=\int_A e^{-tH}\ch(F)$$
is a polynomial of degree at most $g$ with rational coefficients, by our assumption on $\th$, the vanishing of $Q(\th)$ implies 
that $Q(t)$ is identically zero. 

On the other hand, by Proposition \ref{Ub-prop}(ii), there exists $\eps>0$, such that for any rational $x$, $\th<x<\th+\eps$,
$\Hom^i(V_{xH}\ot P,F)=0$ for $i\neq 0$ and every $P\in\Pic^0(A)$. As in part (i), we get for such $x$,
$$\dim\Hom(V_{xH}\ot P,F)=\chi(V_{xH}^\vee\ot F\ot P^{-1})=\rk(V_{xH})Q(x)=0.$$
Hence, $\Hom^*(V_{xH}\ot P,F)=0$ for all $x\in (\th,\th+\eps)$. Pick one rational $x_0\in (\th,\th+\eps)$. Then applying Proposition \ref{Ub-prop}(ii) (or Proposition \ref{Uq-prop}) to a neighborhood of $x_0$ we deduce that $F$ belongs to $\UU_{x_0H}[n]$ for any $n$, which implies $F=0$ since $\UU_{x_0H}$ is the aisle of a nondegenerate $t$-structure.
\end{proof}

In the follow up paper we will show that the function $d_\b$ corresponds to the rank of bundles on the noncommutative torus associated with $\b$.


\subsection{Relation to the cohomological rank functions}\label{coh-rk-fun-sec}

Recall that for a polarized abelian variety $(A,H)$ of dimension $g$, Jiang and Pareschi \cite{JP} (see also \cite[Sec.\ 2]{Caucci}) defined the {\it cohomological rank functions} 
$$h^i_{E,H}:\Q\to \R_{\ge 0},$$
associated with $E\in D^b(A)$ and an ample class $H=c_1(L)$. By definition, for a rational number $a/b$, where $b>0$, 
$$h^i_{E,H}(\frac{a}{b})=\frac{1}{b^{2g}}\dim_{gen} H^i(A,[b]^*E\ot L^{ab}\ot P), \ \ P\in\Pic^0(A).$$
Here we take the ``generic" dimension, i.e., the value of this dimension for $P$ in a nonempty Zariski open subset.

The following useful fact is proved in \cite[Eq.\ (2.1)]{Caucci}: for any $N>0$,
\begin{equation}\label{[N]-pullback-eq}
\dim_{gen}H^i(A,[N]^*E\ot P)=N^{2g}\cdot \dim_{gen}H^i(A,E\ot P)
\end{equation}
(the proof uses the equality $\dim_{gen}H^i(A,E\ot P)=\rk \und{H}^i\Phi(E)$, where $\Phi$ is the Fourier-Mukai transform).

Jiang and Pareschi, working in characteristic zero, proved that $h^i_{E,H}$ extends to a continuous function on $\R$.
In the case $\dim A=2$ this also holds in positive characteristic due to the work of Lahoz and Rojas \cite{LR}).

\begin{lem}\label{coh-rk-lem}
For $x\in \Q$, let $V_{xH}$ be the corresponding simple semihomogeneous bundle (defined up to $\Pic^0(A)$). Then one has
$$h^i_{E,H}(-x)=\frac{1}{\rk V_{xH}}\dim_{gen}\Hom^i(V_{xH}\ot P,E).$$
\end{lem}

\begin{proof} Using \cite[Prop.\ 7.3]{Mukai-semihom}, 
we can pick a sufficiently divisible $N$ such that $Nx\in \Z$ and $[N]^*V_{-xH}$ is the direct sum of $r=\rk V_{xH}$ line bundles with the class $-N^2xH\in NS(A)$.
Hence, using \eqref{[N]-pullback-eq} we get
\begin{align*}
&\dim_{gen}\Hom^i(V_{xH}\ot P,E)=\dim_{gen}H^i(A,V_{xH}^\vee\ot E\ot P)=\\
&N^{-2g}\cdot \dim_{gen}H^i(A,[N]^*V_{-xH}\ot [N]^*E\ot P)=r\cdot N^{-2g}\cdot \dim_{gen} H^i(A,[N]^*E\ot L^{-N^2x}\ot P)\\
&=r\cdot h^i_{E,H}(-x).
\end{align*}
as claimed.
\end{proof} 

Now we can relate the cohomological rank functions to our conjectural $t$-structures associated with $xH$.

\begin{prop}\label{h-EH-prop}
(i) Let $x\in \R$. Assume that $\HH_{xH}$ is a heart of a bounded nondegenerate $t$-structure. 
Then for any $E\in D^b(A)$ such that the function $h^i_{E,H}$ is continuous, there exists $\eps>0$, such that for $y\in [x,x+\eps)$ one has 
\begin{equation}\label{h-EH-pol-eq}
h^i_{E,H}(-y)=d_{yH}(H^i_{\HH_{xH}}(E)),
\end{equation}
where $H^i_{\HH_{xH}}(E)$ are the cohomology objects of $E$ associated with this $t$-structure.

\noindent
(ii) For $q\in N_\Q$, such that the function $h^i_{V_{-q}\ot E,H}$ is continuous at $0$, one has
\begin{equation}\label{h-E-Vq-eq}
(\rk V_q)^{-1}\cdot h^i_{V_{-q}\ot E,H}(0)=(\rk V_q)^{-1}\cdot \dim_{gen} \Hom^i(V_q\ot P,E)=d_q(H^i_q(E)),
\end{equation}
where $H\in N_\Q$ is any ample class, and $H^i_q(E)$ are the cohomology objects of $E$ associated with $\HH_q$. 
\end{prop}

\begin{proof}
(i) Since only finitely many cohomology objects $H^j_x(E):=H^j_{\HH_{xH}}(E)$ are nonzero, by Proposition \ref{Ub-prop}(ii), there exists $\eps>0$
such that $\Hom^i(V_{yH}\ot P,H^j_x(E))=0$ for $i\neq 0$, all $j$ and $y\in \Q$, $x<y<x+\eps$. 
Hence, in this range of $y\in \Q$ we have
$$\Hom^i(V_{yH}\ot P,E)=\Hom(V_{yH}\ot P,H^i_x(E))$$
and so
$$\dim\Hom^i(V_{yH}\ot P,E)=\chi(V_{-yH}\ot P^{-1}\ot H^i_x(E))=\rk(V_{yH})\cdot d_{yH}(H^i_x(E)).$$
Using Lemma \ref{coh-rk-lem} we get
$$h^i_{E,H}(-y)=d_{yH}(H^i_x(E))$$
for $x<y<x+\eps$.
Note that both sides extend to continuous functions of $y\in \R$ (the right-hand side is a polynomial of degree $\le g$ in $y$), so this equality holds for all real $y\in [x,x+\eps)$.

\noindent
(ii) Let $H\in N_\Q$ be ample. Then as in part (i), there exists $\eps>0$ such that for $t\in (0,\eps)\cap\Q$ we have
$\Hom^{\neq 0}(V_{q+tH}\ot P,H^i_q(E))=0$ for all $i$. We claim that for such $t$, we have
\begin{equation}\label{h-E-Vq-tH-eq}
(\rk V_q)^{-1}\cdot h^i_{V_{-q}\ot E,H}(-t)=d_{q+tH}(H^i_q(E)).
\end{equation}

Indeed, by Lemma \ref{coh-rk-lem}, the left-hand side is equal to
$$(\rk V_q)^{-1}(\rk V_{tH})^{-1}\cdot\dim_{gen} \Hom^i(V_q\ot V_{tH}\ot P,E).$$
Now $V_q\ot V_{tH}$ is an extension of $(\rk V_q)(\rk V_{tH})(\rk V_{q+tH})^{-1}$ 
vector bundles of the form $V_{q+tH}\ot P_i$. It follows that 
$$\Hom^{\neq 0}(V_q\ot V_{tH}\ot P,H^i_q(E))=0 \ \ \text{ and }$$ 
$$\frac{\dim\Hom(V_q\ot V_{tH}\ot P,H^i_q(E))}{(\rk V_q)(\rk V_{tH})}=
\frac{\dim\Hom(V_{q+tH}\ot P,H^i_q(E))}{\rk V_{q+tH}}.$$
Hence,
$$\frac{\dim\Hom^i(V_q\ot V_{tH}\ot P,E)}{(\rk V_q)(\rk V_{tH})}=\frac{\dim\Hom(V_{q+tH}\ot P,H^i_q(E))}{\rk V_{q+tH}}=d_{q+tH}(H^i_q(E)).$$
This proves \eqref{h-E-Vq-tH-eq}.

Now we observe that both sides of \eqref{h-E-Vq-tH-eq} are continuous in $t$. Thus, taking the limit as $t\to 0+$ we deduce the result.
\end{proof}

\begin{rem}
For $x\in\Q$, $\HH_{xH}$ is the heart of a quasi-standard $t$-structure. Hence, in characteristic zero
\eqref{h-EH-pol-eq} reproves the result of Jiang-Pareschi (see \cite[Thm.\ A]{JP})
that $h^i_{E,H}$ is given on $(x-\eps,x]$ by a polynomial of degree $\le g$ with coefficients in $\Q$. We will show below (see Theorem \ref{ab-surface-t-str-thm}) 
that the assumptions of Proposition \ref{h-EH-prop} also holds for $g=2$ and any $x\in\R$ (in arbitrary characteristic).
Using this for $g=2$ we will deduce piecewise $\Q$-polynomiality of $h^i_{E,H}$ answering the question in \cite[Rem.\ 2.8]{JP} in this case
(see Corollary \ref{coh-rk-cor} below). 
\end{rem}

\section{Boundary $t$-structures for an abelian surface}\label{boundary-t-str}

Everywhere in this section we assume that $A$ is an abelian surface. 

\subsection{Bridgeland stabilities on an abelian surface}\label{Bs-sec}

All Bridgeland stabilities that we consider on $D^b(A)$ are assumed to be numerical with the support property.

It was shown in \cite[Prop.\ 3.4.4]{P-phases} that the space of stabilities $\Stab(D^b(A))$ coincides with the geometric component $\Stab^{\dagger}(D^b(A))$
considered by Bridgeland. Note that all results of Bridgeland on $\Stab^{\dagger}(D^b(A))$ hold also in positive characteristic (due to the work of Koseki \cite{Koseki} and
replacing \cite[Lem.\ 12.2]{Bridge} with Lemma \ref{e-lem} below). 
It follows that all stabilities are $\bH$-invariant (alternatively, this follows from \cite[Cor.\ 3.5.2]{P-const-t-str}).
We will also use the fact that all semihomogeneous bundles (more generally, LI-objects) are semistable with respect to any stability condition 
(see \cite[Prop.\ 3.1.4]{P-phases}).

For every $z=\b+i\a\in D_A$ (i.e., $\b\in N_\R$ and $\a\in\Amp$), one has\footnote{Bridgeland gives this construction in characteristic zero. The positive characteristic analog is due to Koseki \cite[Thm.\ 6.6]{Koseki}.} a Bridgeland stability $\si_z$ with the slicing $\PP_z(\cdot)$ and the central charge
$$Z_z(F)=Z_{\a,\b}(F)=-\int_A e^{-z}\ch(F)=-\ch_2^\b(F)+\frac{\a^2}{2}\rk(F)+i \a\cdot \ch_1^\b(F),$$
where $\ch^\b=e^{-\b}\ch$. The heart 
$\BB_{\a,\b}$ of this $t$-structure is the tilt of $\Coh(A)$ corresponding to the torsion pair
$(\TT,\FF)$, where $\TT$ consists of sheaves whose torsion-free part has HN-factors
with $\a\cdot c_1/\rk>\a\cdot\b$ (so $\BB_{\a,\b}$ is generated by $\TT$ and $\FF[1]$).

Any simple semihomogeneous bundle $V_q\ot P$ is semistable with respect to every stability $\si$ (see \cite[Prop.\ 3.1.4]{P-phases}). 
For $q\in N_\Q$, we have
$$\ch^\b(V_q\ot P)=r_q e^{q-\b}.$$
\begin{equation}\label{Z-a-b-formula}
\frac{Z_{\a,\b}(V_q\ot P)}{r_q}=-\int_A e^{q-\b-i\a}=-\frac{(q-\b-i\a)^2}{2}=\frac{\a^2-(q-\b)^2}{2}+i\a\cdot(q-\b).
\end{equation}
Note that for $q-\b\in \Amp$ the bundle $V_q\ot P$ is in the heart, 
and the above formula shows that for such $q$ the phase
$\phi_{\si_z}(V_q\ot P)$ increases if $q$ gets replaced by $q'\in q+\Amp$.

\subsection{Torsion pairs in Bridgeland hearts}

For each $X\in D^b(A)$, set $e(X)=\dim \Hom^1(X,X)$. Recall Mukai's inequality:
for any exact sequence
$$0\to T\to X\to Q\to 0$$
in the heart of a $t$-structure on $D^b(A)$, with $\Hom(T,Q)=0$, one has
$$e(X)\ge e(T)+e(Q).$$

\begin{lem}\label{e-lem}
For any nonzero objects $F\in D^b(A)$ one has $e(F)\ge 2$.
\end{lem}

\begin{proof} 
It follows easily from Riemann-Roch that $\chi(F,F)$ is always even. Since by Serre duality, $\dim\Hom^i(F,F)=\dim\Hom^{2-i}(F,F)$, this implies that
$e(F)$ is even. Thus, we are reduced to showing that $e(F)\neq 0$.
As in \cite[Lem.\ 12.4]{Bridge}, it is enough to consider the case when $F$ is a coherent sheaf. Next, as in \cite[Lem.\ 15.1]{Bridge}, we reduce to the
case when $F$ is a vector bundle. 

In the case of zero characteristic we can finish using 
the fact that $\OO_A$ is a direct summand of $F^\vee\ot F$. In positive characteristic we can argue as follows. Assume $\Ext^1(F,F)=0$. By the base change theorem for the family of bundles $(F^\vee\ot F\ot P)$ where $P$ varies over $\hat{A}$, this implies that there exists a family of nonzero morphisms $f_P:F\to F\ot P$ for $P$ in a neighborhood of $0\in \hat{A}$,
such that $f_0=\id$. Hence, $\det(f_P):\OO_A\to P^r$ are nonzero for $P$ in some neighborhood $U$ of $0\in \hat{A}$ (where $r=\rk F$). But this means that $P^r$ is trivial for
$P\in U$, which contradicts finiteness of the $r$-torsion subgroup in $\hat{A}$. 
\end{proof}

\begin{prop}\label{tilt-prop} 
Let $A$ be an abelian surface, and let $\BB\sub D^b(A)$ denote the heart of a numerical Bridgeland
stability condition (with the support property).
Then every full subcategory $\TT\sub \BB$ closed under quotients and extensions is the torsion part of a torsion pair.
\end{prop}

\begin{proof}
By definition, $\BB=\PP((0,1])$. For each small $\eps>0$ set 
$$\TT_\eps:=\TT\cap \PP([\eps,1]).$$ 

We claim that for $\eps>0$, for every $E\in \BB$, there exists a largest subobject $T_\eps(E)\sub E$ with $T_\eps(E)\in \TT_\eps$.
Indeed, by the support property and discreteness of the numerical lattice, there exists $c>0$ be such that $|Z(S)|\ge c$ for any semistable object $S$. 
Now let $\ell_\eps:\C\to \R$ be a real functional
such that for some $\de>0$ one has $\ell_\eps(z)\ge \de>0$ whenever the phase of $z$ is in $[\eps,1]$ and $|z|\ge c$.
Then for any semistable $F\in \PP([\eps,1])$ one has
$$\ell_\eps(Z(F))\ge \de,$$
hence, the same is true for any nonzero $F\in \PP([\eps,1])$.

Now for $E\in \BB$, let $E_{\ge \eps}\sub E$ be such that $E_{\ge \eps}\in \PP([\eps,1])$ and 
$E/E_{\ge \eps}\in \PP((0,\eps))$.
Given a subobject $T\sub E$ with $T\in \TT_{\eps}$, we necessarily have $T\sub E_{\ge \eps}$ and
$E_{\ge\eps}/T\in \PP([\eps,1])$. Hence, 
$$\ell_\eps(Z(T))\le \ell_\eps(Z(E_{\ge\eps})).$$
Furthermore, for any chain 
$$T_0\strictsub T_1\strictsub\ldots\sub E$$
with $T_i\in \TT_\eps$, we have $T_i/T_{i-1}\in \PP([\eps,1])$, hence,
$$\ell_\eps(Z(T_i))\ge \ell_\eps(Z(T_{i-1}))+\de.$$
It follows that any such chain has to terminate.

Therefore, there exists a maximal subobject $T\sub E$ with $T\in\TT_{\eps}$. Since $\TT_{\eps}$ is closed under extensions and quotients,
if $T'\sub E$ is subobject with $T'\in\TT_\eps$, then $T+T'\sub E$ is still in $\TT_\eps$, so by maximality, $T'\sub T$. This proves our claim
that there exists a largest subobject $T_{\eps}(E)\sub E$ in $\TT_\eps$. Note
that 
$$\Hom(\TT_\eps, E/T_{\eps}(E))=0.$$

Now for $\eps=1,1/2,1/3,\ldots$, we get a chain of subobjects
$$T_1(E)\sub T_{1/2}(E)\sub T_{1/3}(E)\sub\ldots\sub E.$$
We want to prove that this chain stabilizes. Assume it does not.

Since $\Hom(T_{1/n}(E),E/T_{1/n}(E))=0$, by Mukai's inequality,
$$e(T_{1/n}(E))\le e(E).$$
On the other hand, we claim that
$$e(T_{1/(n+1)}(E))\ge e(T_{1/n}(E))+2,$$
whenever the inclusion $T_{1/n}(E)\sub T_{1/(n+1)}(E)$ is strict, which will give a contradiction.
Indeed, in the exact sequence
$$0\to T_{1/n}(E)\to T_{1/(n+1)}(E)\to Q_{n,n+1}\to 0,$$
we have $\Hom(T_{1/n}(E),Q_{n,n+1})=0$. Hence,
$$e(T_{1/(n+1)}(E))\ge e(T_{1/n}(E))+e(Q_{n,n+1}).$$
But by Lemma \ref{e-lem}, one has $e(Q_{n,n+1})\ge 2$ whenever the inclusion $T_{1/n}(E)\sub T_{1/(n+1)}(E)$ is strict.

Let $T_0(E)=T_{1/n}(E)$ for $n\gg 1$. We need to check that for any $T\in \TT$ one has $\Hom(T,E/T_0(E))=0$. But $T\in \TT_{1/n}$ for sufficiently large $n$,
so this follows from the vanishing $\Hom(\TT_{1/n},E/T_{1/n}(E))=0$. Hence, we constructed the required torsion decomposition of $E$.
\end{proof}

\subsection{Construction of a $t$-structure for an element of $N_\R$}

For a class $\b\in N_\R$ we set 
\begin{equation}\label{D-b-U-b-eq}
D^{\le 0}_\b[2]:=\UU_\b=\lan V_D\ot P \ | \ D-\b\in \Amp(A), P\in \Pic^0(A)\ran_{pa}.
\end{equation}
Given $D\in N_\Q$ such that $D-\b\in \Amp(A)$,
we can find $q\in N_\Q$ with both $D-q$ and $q-\b$ ample. Thus,
$$D^{\le 0}_\b=\cup_{q\in N_\Q: q-\b\in\Amp(A)} D^{\le 0}_q.$$

Next, let $\a$ be an ample class. Consider the Bridgeland stability $\si=\si_{\b+i\a}$, and let
$(D^{\le 0}_{\a,\b},D^{\ge 0}_{\a,\b})$ denote the corresponding $t$-structure with the heart $\BB_{\a,\b}$
(see Sec.\ \ref{Bs-sec}). 

\begin{lem}\label{D-b-tilt-lem}
One has
$$D^{\le -1}_{\a,\b} \sub D^{\le -2}_\b=D^{\le 0}_\b[2] \sub D^{\le 0}_{\a,\b}.$$
\end{lem}

\begin{proof}
If $D-\b\in\Amp(A)_\R$ then 
$$\a\cdot (\frac{c_1(V_D\ot P)}{r_D}-\b)=\a\cdot (D-\b)>0$$
and $V_D\ot P$ is $\a$-slope semistable (this follows from \cite[Prop.\ 6.13]{Mukai-semihom}), hence $V_D\ot P$ is in $\BB_{\a,\b}$.
This proves the upper inclusion.

Recall that for a simple semihomogeneous bundle $V_q\ot P$ we have
$$\frac{Z_{\a,\b}(V_q\ot P)}{r_q}=\frac{\a^2-(q-\b)^2}{2}+i\a\cdot(q-\b).$$
Thus, for any $\eps>0$, there exists $q\in N_\Q$ with $q-\b\in \Amp(A)_\R$ sufficiently small such that 
$$\phi_\si(V_q\ot P)<\eps,$$
where $\phi_\si$ is the phase with respect to $\si$.

Now suppose $F\in \BB_{\a,\b}$, $F\neq 0$. To prove the lower inclusion we need to check that $F[-1]\in D^{\le 0}_\b$.
Formula \eqref{Z-a-b-formula} shows that if $q\in N_\Q$ is such that $q-\b$ is ample and $||q-\b||$ is small then
$\phi_\si(V_q)$ gets arbitrarily close to $0$ (staying positive).
Since $\phi^-_{\si}(F)>0$, we can choose $q\in N_\Q$ with $q-\b\in \Amp(A)$ such that
$$\phi_\si(V_q\ot P)<\phi^-_\si(F).$$
Hence,
$$\Hom^{\le 0}(F,V_q\ot P)=0,$$
which by \eqref{D-q-def-eq} gives 
$$F[-1]\in D^{\le 0}_q\sub D^{\le 0}_\b,$$
as required. 
\end{proof}

\begin{prop}\label{b-t-str-prop} Let $A$ be an abelian surface.
For any $\b\in N_\R$, the subcategory $D_\b^{\le 0}$ defined by \eqref{D-b-U-b-eq} is the aisle of a bounded nondegenerate
$t$-structure on $D^b(A)$.
\end{prop}

\begin{proof}
Set 
$$\TT_\b:=\BB_{\a,\b}\cap D^{\le 0}_\b[2].$$
The subcategory $\TT_\b\sub \BB_{\a,\b}$ is closed under quotients and extensions.
By Proposition \ref{tilt-prop}, $\TT_\b$ is the torsion part of a torsion pair $(\TT_\b,\FF_\b)$.
Then the tilted category $\lan \FF_\b[1],\TT_\b\ran$ is the heart of a bounded nondegenerate $t$-structure on $D^b(A)$.
Lemma \ref{D-b-tilt-lem} implies that the corresponding aisle coincides with $D^{\le 0}_\b[2]$.
\end{proof}

For a smooth projective curve $C$ and $\th\in \R$, we denote by $D^{\le 0}_{C,\th}\sub D^b(C)$ the aisle of the $t$-structure given by
$$D^{\le 0}_{C,\th}:=\lan \Coh^{>\th}(C),\Coh^{\le \th}(C)[1]\ran_{pa},$$
where $(\Coh^{>\th}(C),\Coh^{\le\th}(C))$ is the standard torsion pair in $\Coh(C)$, defined using slopes of HN-factors.

Alexander Efimov asked whether for a pair of curves the preaisle
$$D^{\le 0}_{C_1\times C_2,\th_1,\th_2}:=\lan p_1^*D^{\le 0}_{C_1,\th_1}\ot p_2^*D^{\le 0}_{C_2,\th_2}\ran_{pa}\sub D^b(C_1\times C_2)$$
is the aisle of a $t$-structure on $D^b(C_1\times C_2)$.
Using Proposition \ref{b-t-str-prop} we can answer this question for elliptic curves.

\begin{cor}\label{ell-curves-cor} 
Let $C_1$ and $C_2$ be elliptic curves. Then for any $\th_1,\th_2\in\R$, one has
$$D^{\le 0}_{C_1\times C_2,\th_1,\th_2}=\UU_{\th_1H_1+\th_2H_2}\sub D^b(C_1\times C_2),$$
for the classes $H_1=[p_1\times C_2]$ and $H_2=[C_1\times p_2]$ in $\NS(C_1\times C_2)$.
So it is the aisle of a $t$-structure.
\end{cor}

\begin{proof}
For $i=1,2$, the subcategory $D^{\le 0}_{C_i,\th_i}$ coincides with $\UU_{\th_i}$. Hence,
$$\UU'(\th_1,\th_2):=D^{\le 0}_{C_1\times C_2,\th_1,\th_2}=\lan V_{r_1H_1+r_2H_2}\ot P \ |\ P\in\Pic^0(C_1\times C_2), r_1>\th_1, r_2>\th_2\ran_{pa}.$$
This immediately implies that
$$\UU'(\th_1,\th_2)\sub \UU_{\th_1H_1+\th_2H_2}.$$

Next, for every rational $r_1$ and $r_2$, such that $r_1>\th_1$, $r_2>\th_2$, we have by Proposition \ref{Uq-prop}(i),
$$\UU_{r_1H_1+r_2H_2}=\lan V_{r_1H_1+r_2H_2+x(H_1+H_2)} \ |\ x\in \Q_{>0}\ran_{pa}.$$
This immediately implies that
$$\UU_{r_1H_1+r_2H_2}\sub \UU'(\th_1,\th_2).$$
Hence, we deduce the other inclusion:
$$\UU_{\th_1H_1+\th_2H_2}\sub\cup_{r_i\in\Q, r_i>\th_i}\UU_{r_1H_1+r_2H_2}\sub \UU'(\th_1,\th_2).$$
\end{proof}

We also deduce a corollary about the cohomological rank functions of Jiang-Pareschi \cite{JP}.

\begin{cor}\label{coh-rk-cor} Let $(A,H)$ be a polarized abelian surface. 
For every $E\in D^b(A)$ and any $i$, the cohomological rank function $h^i_{E,H}$ is finitely piecewise polynomial of degree $\le 2$ on $\R$,
i.e., there exists a finite sequence $x_1<x_2<\ldots<x_n$ such that the restrictions of $h^i_{E,H}$ on the intervals
$$(-\infty,x_1], \ [x_1,x_2],\ \ldots, \ [x_{n-1},x_n],\ [x_n,+\infty)$$
are given by polynomials of degree $\le 2$ with coefficients in $\Q$.
\end{cor}

\begin{proof}
Fix $E\in D^b(A)$. For every $x\in \R$, the category $\HH_{xH}$ (see \eqref{H-b-def}) is the heart of the $t$-structure given by Proposition \ref{b-t-str-prop}, up to a shift.  
Therefore, by Proposition \ref{h-EH-prop}, for every $x\in\R$, there exists $\eps>0$ and a polynomial $P^-_x$ of degree $\le 2$ with coefficients in $\Q$ such that
$$h^i_{E,H}(t)=P^-_x(t) \ \text{ for } t\in(x-\eps,x].$$
Since by Serre duality (see \cite[Sec.\ 2]{JP}),  
$$h^i_{E,H}(-t)=h^{2-i}_{E^\vee,H}(t),$$
we also deduce existence of a similar polynomial $P^+_x$ such that
$$h^i_{E,H}(t)=P^+_x(t) \ \text{ for } t\in [x,x+\eps).$$
This implies piecewise polynomiality of $h^i_{E,H}$ on any finite closed interval 
(since we showed that every point has an open neighborhood on which $h^i_{E,H}$ is piecewise polynomial).
 
In addition, using the relation $t^2h^i_{E,H}(1/t)$ with cohomological rank functions associated with $\Phi(E)\in D^b(\hat{A})$ (see \cite[Prop.\ 2.3]{JP} and \cite[Rem.\ 2.1]{Caucci}), we deduce existence of $c>0$
such that the restrictions $h^i_{E,H}|_{(-\infty,-c]}$ and $h^i_{E,H}|_{[c,+\infty)}$ are also given by the degree $\le 2$ polynomials over $\Q$.
\end{proof}

\subsection{Construction of a $t$-structure for any point of $\LG_A(\R)$}\label{LG-t-str-sec}


Let us fix an ample polarization $\la$ and identify $N_\R$ with $\End(A)_\R^+$, the part of $\End(A)_\R$ stable under the corresponding Rosati involution $x\mapsto x^\dagger$.
Under this embedding ample classes correspond to positive definite classes in $\End(A)^+$ (i.e., $\a$ such that the form
$\Tr(\a x x^\dagger)$ on $\End(A)_\R$ is positive definite).
Similarly, we  $\C$-linearly embed $N_\C$ into $\End(A)_\C$. In particular, we view $D_A$ as a subset of $\End(A)_\C$. 


\begin{lem}\label{causal-lem}
Suppose $g\in U(\R)$ and $\b\in N_\R\sub \LG_A(\R)$ are such that $g(\b)\in N_\R$. 

\noindent
(i) One has $dg_\b(\Amp)\sub \Amp$, where $dg_\b$ is the tangent map to $g$ at $\b$.

\noindent
(ii) There exists an open neighborhood $U$ of $\b$ in
$N_\R$, such that $g(U)\sub N_\R$ and for $y,z\in U$
$$y-z \text{ is ample } \ \iff \ g(y)-g(z) \text{ is ample}.$$ 
\end{lem}

\begin{proof}
(i) It is easy to check that for $g\in U(\R)$ and $z\in D_A$, 
$$\Im g(z)=((a+bz)^{-1})^*\Im(z)(a+bz)^{-1},$$
where we set $(x+iy)^*=(x^\dagger-iy^\dagger)$ for $x,y\in \End(A)_\R$.

Suppose $x\in N_\R\sub \LG_A(\R)$ is such that $g(x)\in N_\R$, i.e., $a+bx$ is invertible and $g(x)=(c+dx)(a+bx)^{-1}$. 
Then using the above formula for $\Im g(z)$, we get for $h\in N_\R$,
$$dg_x(h)=\lim_{t\to 0+}\Im\frac{g(x+ith)}{t}=((a+bx)^{-1})^\dagger h (a+bx)^{-1},$$
which is ample whenever $h$ is ample.

\noindent
(ii) Let us take $U$, contained in a small ball around $\b$ in $N_\R$, such that $g(U)$ is contained in a small ball around $g(\b)$ in $N_\R$.
Then for any $y,z\in U$ with $y-z$ ample, we have $g(z+t(y-z))\in N_\R$ for $t\in (0,1)$, and 
$$g(y)-g(z)=\int_0^1 dg_{z+t(y-z)}(y-z) dt.$$
By part (i), the integrand is in $\Amp$, hence, so is $g(y)-g(z)$. The same argument works for $(\b,g)$ replaced with $(g(\b),g^{-1})$.
\end{proof}

The next Lemma is similar to \cite[Prop.\ 1.4.1]{P-phases}. 

\begin{lem}\label{u-L-N-lem} 
Let $b:\hat{A}\to A$ be an ample polarization. For each $n\in \Z$, set 
$$u(nb)=\left(\begin{matrix} 1 & nb \\ 0 & 1\end{matrix}\right)\in U(\Z).$$
Then for any $L\in \LG_A(\R)$, one has  $u(nb)L\in N_\R\sub \LG_A(\R)$ for all $n\in\Z$ except for
a finite number.
\end{lem}

\begin{proof} Let $L=(x:y)$. Then $u(nb)L=(x+nby:y)$, so we just need to check that the polynomial $t\mapsto \deg(x+tby)$ is not identically zero.
But this follows from the nonvanishing of $\de(L)(ib^{-1})=\deg(ib^{-1}x-y)$ (see \cite[Sec.\ 3.2]{P-phases}).
\end{proof}

\begin{defi} For $L\in \LG_A(\R)$ and an open neighborhood $U_L$, let us define an open subset
$U_L^+\sub U_L$ by choosing $g\in U(\Z)$ such that $g(L)\in N_\R$ and setting
$$U_L^+:=\{M\in U_L \ |\ g(M)\in N_\R, g(M)-g(L)\in \Amp\}.$$
Lemma \ref{causal-lem} ensures that the germ of $U_L^+$ does not depend on a choice of $g$.
\end{defi}

\begin{thm}\label{ab-surface-t-str-thm} 
Let $A$ be an abelian surface.
Given a point $\wt{L}\in \wt{\LG}_A(\R)$ over $L\in \LG_A(\R)$, let $U_L\sub \LG_A(\R)$ be a small open neighborhood of $L$ equipped with a continuous lifting $M\mapsto \wt{M}$ to a neighborhood of $\wt{L}$ in $\wt{\LG}_A(\R)$.
Set
\begin{equation}\label{aisle-main-formula}
D^{\le 0}_{\wt{L}}:=\cup_{M\in U_L^+\cap \LG_A(\Q)} D_{\wt{M}}^{\le 0},
\end{equation}
where on the right we use the quasi-standard $t$-structures associated with points of $\wt{\LG}_A(\Q)$.
Then $D^{\le 0}_{\wt{L}}$ is the aisle of a nondegenerate $\bH$-invariant $t$-structure on $D^b(A)$ (independent of the choice of a neighborhood $U_L$).
This construction is $\wt{U(\Q)}$-equivariant: for $g\in \wt{U(\Q)}$ one has
$$D^{\le 0}_{g(\wt{L})}=\{E \ |\ \Phi'_g(E)\in D^{\le 0}_{\wt{L}}\},$$
where $\Phi'_g$ is the right adjoint of the LI-functor $\Phi_g$ associated with $g$.
\end{thm}

\begin{proof} 
In the case $L\in N_\R\sub \LG(\R)$ the assertion follows from Proposition \ref{b-t-str-prop}.
The case of general $L$ follows by applying autoequivalences of $D^b(A)$. Namely, by Lemma \ref{u-L-N-lem},
we can find $u\in U(\Z)$ such that $u(L)=\b\in N_\R$. Choose a lift $\wt{u}\in \wt{U(\Z)}$ such that
$$\wt{u}(\wt{L})=s(\b),$$
where $s$ is the canonical section of $\wt{\LG(\R)}\to \LG(\R)$ over $N_\R$ (see \eqref{can-sec-eq}).

We can choose $U_L$ sufficiently small, so that $u(U_L)\sub N_\R$. Then the unique continuous section $U_L\to \wt{\LG(\R)}$ sending $L$ to $\wt{L}$ is
given by $\wt{u}^{-1}su$. By definition, $u$ takes $U_L^+$ to $\b+\Amp$, and $u(U_L^+)$ contains a neighborhood of $\b$ in $\b+\Amp$.
For rational $M$ in $U_L^+$ we have 
$$\Phi_{\wt{u}}(D_{\wt{M}}^{\le 0}=D_{u(M)}^{\le 0}.$$
Hence,
$$\Phi_{\wt{u}}\bigl(\cup_{M\in U_L^+\cap\LG(\Q)}D_{\wt{M}}^{\le 0}\bigr)=\cup_{q\in u(U_L)\cap N_\Q\cap(\b+\Amp)} D_q^{\le 0}=D_\b^{\le 0}.$$
This shows that our formula \eqref{aisle-main-formula} defines the aisle of a $t$-structure.

Lemma \ref{causal-lem} ensures independence of the definition on a choice of $u\in U(\Z)$. The $\wt{U(\Q)}$-equivariance follows from the $\wt{U(\Q)}$-equivariance
of the map $\wt{M}\to D_{\wt{M}}^{\le 0}$ on $\wt{\LG(\Q)}$. 
\end{proof}

\begin{rem} 
The invariance of the cone of ample directions in Lemma \ref{causal-lem} is a part of the general picture associated with the symmetric tube domain $D_A$.
In a realization of $D_A$ as a bounded domain using Cayley transform, $\LG_A(\R)$ gets identified with the Shilov boundary, and the cone of ample directions is the canonical causal structure on the Shilov boundary (see \cite[Sec.\ 9.1]{Koufani}).
\end{rem}

\subsection{Boundary $t$-structures as limits of interior $t$-structures}\label{limit-t-str-sec}

We will now use the phase function $\phi_z(\cdot)$ on $D^b(A)$ with respect to the geometric stability $\si_z$ associated with $z\in D_A$ (see \cite[Thm.\ 3.4.3]{P-phases} where it is denoted as $\phi_{\si}^{Br}$).
For any semihomogeneous bundle $V_D$ (more generally, for an LI-object)
$$\phi_z(D):=\phi_z(V_D)$$
is the phase of the complex number $Z_z(V_D)=-\chi(D-z)=-(D-z)^2/2$ (as follows from \cite[Thm.\ 3.3.2]{P-phases}).
It is also well defined for $D\in N_\R$ and continuous in both $z$ and $D$.
Note that by the definition of the heart of $\si_z$, one has $\phi_z(D)\in (0,1)$ provided $(D-\Re(z))\cdot \Im(z)>0$ (for example, if $D-\Re(z)\in\Amp$) and $\phi_z(D)\in (-1,0]$ otherwise.
In particular, $\phi_z(D)=0$ if $D=\Re(z)$.

Now, given $\b\in N_\R$ and $z\in D_A$, we consider the heart
$$\KK_{z,\b}:=\PP_z((\phi_z(\b)+1,\phi_z(\b)+2]),$$
where $\PP_z(\cdot)$ denotes the slicing associated with $\si_z$.

Let us fix an ample polarization $\la$ and use identification of $N_\R$ with the subspace $\End(A)^+_\R\sub\End(A)_\R$  of elements stable under the Rosati involution. 
In terms of this embedding, the function $\phi_z(D)$ gives a phase of $-\deg^{1/2}(D-z)$.
Note also that any $z\in D_A$ is invertible and $z\mapsto -z^{-1}$ is an involution of $D_A\sub \End(A)_\C$.

For each $R>0$ and $\b\in N_R\sub \End(A)_\R$, set
$$\Om_R(\la,\b):=\{z\in D_A \ |\ \Re((z-\b)^{-1})-R\cdot \id\in\Amp\}.$$
Note that $\Om_{R'}(\la,\b)\sub \Om_R(\la,\b)$ for $R'>R$.

\begin{prop}\label{Om-R-prop} 
Fix an ample polarization $\la$. For $\b\in N_\R$ let $\CC_\b\sub D^b(A)$ denote the heart of the corresponding $t$-structure given by Proposition \ref{b-t-str-prop}.

\noindent
(i) For every $E\in D^b(A)$, there exists $R>0$ such that for any $z\in \Om_R(\la,\b)$, the cohomology objects
$H^j_\b(E)$ with respect to the $t$-structure with the heart $\CC_\b[2]$ coincide with the cohomology objects with respect to the $t$-structure with the heart $\KK_{z,\b}$.

\noindent
(ii) Let $H$ be an ample class, and consider the family $z_s:=\b+sH+i s^2 H\in D_A$ (where $s\to 0+$). Then for any $F\in \CC_\b[2]$,
one has
$$\lim_{s\to 0+} \phi^-_{z_s}(F)=\lim_{s\to 0+}\phi^+_{z_s}(F)=1.$$
\end{prop}

\begin{proof}
(i) Let $(D^{\le 0}_{\KK_{z,\b}}, D^{\ge 0}_{\KK_{z,\b}})$ denote the $t$-structure with the heart $\KK_{z,\b}$.

\noindent
{\bf Step 1}.
First, let us prove the inclusion 
$$\CC_\b[2]\sub D^{\ge 0}_{\KK_{z,\b}},$$
or equivalently,
$$\KK_{z,\b}\sub D_\b^{\le 0}[2].$$
Let $F\in \PP_z((\phi_z(\b),\phi_z(\b)+1])$ (which is equivalent to $F[1]\in \KK_{z,\b}$).

Using \eqref{Z-a-b-formula}, we see that there exists $q\in N_\Q$ with $q-\b$ sufficiently small ample such that 
$$\phi_z(q)<\phi^-_z(F).$$
Hence, $\Hom^{\le 0}(F,V_q\ot P)=0$, which gives $F[-1]\in D_q^{\le 0}\sub D_\b^{\le 0}$ (see \eqref{D-q-def-eq}).
This proves the required inclusion.

\noindent
{\bf Step 2}. Next, we claim that for any $D\in N_\Q$ such that $D-\b\in\Amp$, there exists $R>0$ such that for any $z\in \Om_R(\la,\b)$, one has
\begin{equation}\label{Step2-ineq}
\phi_z(D)>\phi_z(\b)+1.
\end{equation}

It is well known (see \cite[ch.\ IV]{Mumford-abvar}, \cite[ch.\ VII,ch.\ XII]{EvdGM})
that the restriction of the polynomial function $\deg$ on $\End(A)_\Q$ to $\End(A)^+_\Q$ is a square: for a polarization $\la$ corresponding to an ample line bundle $L$,
$$\deg(u)=(\chi(D_u)/\chi(L))^2,$$
where $D_u$ is the divisor corresponding to $\la\circ u$. This square root which we denote as $\deg^{1/2}$ is normalized by $\deg^{1/2}(1)=1$. It follows from the definition that this polynomial is positive on the ample cone.

Now, setting 
$w=z-\b$ and $\De=D-\b\in \Amp\sub \End(A)_\R$, we note that
$$w^{-1}-\De^{-1}=w^{-1}(\De-w)\De^{-1},$$
and hence
$$\deg(w^{-1}-\De^{-1})=\deg(w)^{-1}\deg(\De-w)\deg(\De)^{-1}.$$
Furthermore, checking the signs for $w=i\De$ we see that
$$\deg^{1/2}(w^{-1}-\De^{-1})=\deg^{-1/2}(w)\deg^{1/2}(\De-w)\deg^{-1/2}(\De).$$
We can rewrite this as
\begin{equation}\label{deg1/2-eq}
\deg^{1/2}(D'-z')\deg^{1/2}(\De)\deg^{1/2}(z-\b)=\deg^{1/2}(D-z),
\end{equation}
where $z'=-(z-\b)^{-1}$, $D'=-(D-\b)^{-1}$.

Next, we claim that 
\begin{equation}\label{phases-D-D'-eq}
\phi_{z'}(D')+1+\phi_z(\b)=\phi_z(D).
\end{equation}
Indeed, since $\deg^{1/2}(\De)>0$, from \eqref{deg1/2-eq} we get that this identity holds up to $2\Z$.
Thus, it is enough to check it for a particular $z$.
Take $z=\b+i\De$, so $z'=i\De^{-1}$. Then $\b=\Re(z)$, so $\phi_z(\b)=0$. Also, $(D-\b)\cdot \De>0$, so $\phi_z(D)\in (0,1)$, while
$D'\cdot \De^{-1}<0$, so $\phi_{z'}(D')\in (-1,0)$, which implies our claim.

Now if $D'-\Re(z')\in \Amp$ then $\phi_{z'}(D')\in (0,1)$, in particular, \eqref{phases-D-D'-eq}
implies \eqref{Step2-ineq}. It remains to observe that for $z\in \Om_R(\la,\b)$ we have 
$$D'+\Re((z-\b)^{-1})=(\Re((z-\b)^{-1})-R\id)+(D'+R\id),$$
which will be ample provided $D'+R\id$ is ample (which is true for $R\gg 1$).

\noindent
{\bf Step 3}. For any $F\in \UU_\b=D^{\le 0}_{\b}[2]$, there exists $R>0$ such that for $z\in \Om_R(\la,\b)$, one has
$$F\in D^{\le 0}_{\KK_{z,\b}}.$$

Indeed, since $\UU_\b$ is generated as a preaisle by $V_D\ot P$, with $D-\b\in\Amp$, this follows from Step 2
(applied to finitely many objects of the form $V_D\ot P$ needed to generate $F$).

\noindent
{\bf Step 4}. Combining Steps 1 and 3 we see that for any $F\in \CC_\b[2]$ there exists $R>0$ such that for $z\in \Om_R(\la,\b)$, one has
$$F\in \KK_{z,\b}.$$
For arbitrary $E\in D^b(A)$, we apply this to each of the finitely many nonzero cohomology objects $H^j_\b(E)$.
Taking the maximum of the corresponding constants $R$ gives our assertion.

\noindent
(ii) We have $\Re((z_s-\b)^{-1})=\frac{1}{s(1+s^2)}\cdot H^{-1}$ with $H^{-1}$ ample, so for every fixed $R$, $z_s\in \Om_R(\la,\b)$ for all sufficiently small $s$.
Hence, by part (i), for any $F\in \CC_\b[2]$, we have
$$\phi_{z_s}(\b)+1<\phi_{z_s}^-(F)\le \phi_{z_s}^+(F)\le \phi_{z_s}(\b)+2.$$

Since $\b-\Re(z_s)\in -\Amp$, we have $\phi_{z_s}(\b)\in (-1,0)$. We have
$$-(\b-z_s)^2=-H^2\cdot [(s^2-s^4)+2s^3i],$$
so 
$$\lim_{s\to 0+}\phi_{z_s}(\b)=-1.$$
Hence, $\lim\sup \phi_{z_s}^+(F)\le 1$.

It remains to check that $\lim\inf \phi_{z_s}^-(F)\ge 1$.
We claim that in fact this is true for any $F\in D^{\le 0}_\b[2]$.
Indeed, it is enough to check this for the generators $F=V_D\ot P$, where $D-\b\in\Amp$.
We have $D-\Re(z_s)=D-\b-sH\in \Amp$ for sufficiently small $s$, so $\phi_{z_s}(D)\in (0,1]$. Now
$$-(D-z_s)^2=[-(D-\b-sH)^2+s^4H^2]+2is^2(D-\b-sH)\cdot H,$$
so its real part tends to $-(D-\b)^2<0$ while its imaginary part goes to zero. Hence, the phase tends to $1$.
\end{proof}

\section{Thurston compactification}\label{Th-sec}

\subsection{Points of the boundary associated with the points of $\LG(\R)$}

Recall that given a stability condition $\si$ with the central charge $Z$, the mass of an object $E\in D^b(A)$ is defined as
$$m_\si(E)=\sum_i |Z(E_i)|,$$
where $E_i$ are semistable HN-factors of $E$.
For each $\si$ one can consider $m_\si$ as an element of the projectivization $\P(\R^{D^b(A)})$,
and Bapat-Deopurkar-Licata in \cite{BDL} suggest to consider the closure of the obtained set as an analog of Thurston compactification of the Teichmuller space.
More generally, for $q>0$ they consider the $q$-masses
$$m_{q,\si}(E):=\sum_i q^{\phi_\si(E_i)} |Z(E_i)|$$
and show that the projectivized $q$-masses map $\si\mapsto (m_{q_1,\si},m_{q_2,\si})$ is injective for $q_1\neq q_2$ (see \cite[Thm.\ 4.3]{BDL}). 
In some quiver examples already the map $\si\mapsto m_\si$ is injective.

Now assume $A$ is an abelian surface.
Let us define the mass function associated with $\b\in N_\R$.
\begin{equation}\label{M-b-def}
M_\b(F):=\sum_j d_\b(H^j_\b(F))=\sum_j \ch^\b_2(H^j_\b(F)),
\end{equation}
where $H^j_\b\in\HH_\b$ are the cohomology objects associated with the $t$-structure defined by $\b$ (see Proposition \ref{b-t-str-prop}; we use the shifted heart $\HH_\b=\CC_\b[2]$).
More generally, for $q>0$, we set
$$M_{q,\b}(F):=\sum_j q^{-j} d_\b(H^j_\b(F)).$$

Let $H$ be an ample class, and consider a family of points in $D_A$,
$$z_s:=\b+s H+i s^2 H,$$
where $s\in \R$, $s>0$. Let $\si_s=\si_{z_s}$ denote the geometric stability condition associated with $z_s$ (see Sec.\ \ref{Bs-sec}).

\begin{thm}\label{Th-Mb-thm}
(i) For any $q>0$ and any $F\in D^b(A)$, one has
$$\lim_{s\to 0+} m_{q,\si_s}(F)=q\cdot M_{q,\b}(F).$$
In particular, $M_\b$ is in the Thurston compactification of $\Stab(D^b(A))/\C$.

\noindent
(ii) For $\b\in N_\Q$ one has
$$M_{q,\b}(E)=(\rk V_\b)^{-1}\cdot \sum_j q^{-j} \dim_{gen} \Hom^j(V_\b\ot P,E),$$
where $P\in \Pic^0(A)$.
\end{thm}

\begin{proof}
(i) Assume first that $F\in \HH_\b=\CC_\b[2]$. Then by Proposition \ref{Om-R-prop}, we have
$$\lim_{s\to 0+} \phi^-_{z_s}(F)=\lim_{s\to 0+}\phi^+_{z_s}(F)=1.$$
Since in addition
$$\lim_{s\to 0+}Z_{z_s}(F)=-\lim_{s\to 0+} \int_A e^{-z_s}\ch(F)=-\int_A e^{-\b}\ch(F)=-d_\b(F),$$
and since $d_\b(F)\ge 0$, we obtain
$$\lim_{s\to 0+}m_{q,\si_s}(F)=q\cdot d_\b(F).$$

Applying this to the cohomology objects of an arbitrary $F\in D^b(A)$ with respect to $\HH_\b$
(and using the fact that their HN-phases with respect to $\si_s$ become disjoint for sufficiently small $s$),
we deduce the assertion.

\noindent
(ii) This follows immediately from \eqref{h-E-Vq-eq}.
\end{proof}

Set $\HH_{\wt{L}}=\CC_{\wt{L}}[2]$, where $\CC_{\wt{L}}$ is the heart of the $t$-structure associated with $\wt{L}\in \wt{\LG(\R)}$.
We define the mass function associated with $\wt{L}\in\wt{\LG(\R)}$ (defined up to a positive constant factor) by 
$$M_{\wt{L}}(E)=\sum_j \chi\bigl(u_{\wt{L}},v(H^j_{\HH_{\wt{L}}}(E))\bigr),$$
where $u_{\wt{L}}$ is a representative of the ray in $\NN(A)_\R$ associated with $\wt{L}$ by the map \eqref{LI-map-eq}.
It is easy to see that in fact $M_{\wt{L}}$ depends only on the corresponding point $L$ in $\LG_(\R)$, so we denote it as $M_L$.
Since this construction is $\wt{U(\Q)}$-equivariant and compatible with the definition of $M_\b$ for $\b\in N_\R$, we derive from Theorem \ref{Th-Mb-thm}
the following

\begin{cor}\label{Th-LG-cor}
On abelian surface $A$, for every $L\in \LG(\R)$, the function $M_L$ belongs to the Thurston compactification of $\Stab(D^b(A))/\C$. 
\end{cor}

\subsection{Projected mass functions and Chern degree functions}

For $F\in D^b(A)$ we write the Mukai vector 
$$v(F)=(\rk(F),c_1(F),\chi(F)=\ch_2(F))\in \NN(A)=\Z\oplus NS(A)\oplus \Z.$$ 
Recall that the Mukai pairing (which has signature $(2,\rho)$) is given by 
$$((r_1,D_1,s_1),(r_2,D_2,s_2))=D_1\cdot D_2-r_1s_2-r_2s_1.$$

For a vector $\ell\in \NN(A)_{\C}$, we make no distinction between the $\ell$ and the corresponding function on $\NN(A)$ given by pairing with $\ell$, and 
we write
$$\ell(E)=(\ell,v(E)),$$
where the Mukai pairing is extended $\C$-linearly.

\begin{prop}\label{nu-heart-sup-prop}
Let $\BB\sub D^b(A)$ be a fixed heart, and let $Z=\ell+i\eta$ be a weak stability condition on $\BB$ (where $\ell=\Re(Z)$, $\eta=\Im(Z)$). 
Define the corresponding {\em projected mass} function on $\BB$ by
$$M_{\ell,\BB}(F):=\sum_i |\ell(F_i)|,$$
where $F_i$ are the HN-factors of $F$, and for $E\in D^b(A)$ set
$$M_{\ell,\BB}(E):=\sum_j M_{\ell,\BB}(H^j_\BB(E)),$$
where $H^j_\BB(E)\in \BB$ are the cohomology objects of $E$.
Then for $F\in \BB$, one has
$$M_{\ell,\BB}(F)=\sup_{S\sub F} (\ell(F)-2\ell(S)),$$
where we consider all subobjects $S$ of $F$ in $\BB$.
In particular, this function does not depend on the imaginary part of $Z$.
\end{prop}

\begin{proof}
Let $(\TT_{>1/2},\FF_{\le 1/2})$ denote the torsion pair in $\BB$, where $\TT_{>1/2}$ (resp., $\FF_{\le 1/2}$) corresponds of $0$ and nonzero objects whose
all HN semistable factors have phase $>1/2$ (resp., $\le 1/2$).
Then
for any $F\in \BB=\PP$ we have a canonical exact sequence
$$0\to T\to F\to Q\to 0$$
in $\BB$ with $T\in \TT_{>1/2}$, $Q\in \FF_{\le 1/2}$. Then
splitting the sum defining $M_{\ell,\BB}(F)$ into the parts corresponding to HN phases in $(0,1/2]$ and $(1/2,1]$, we
get
$$M_{\ell,\BB}(F)=\ell(Q)-\ell(T)=\ell(F)-2\ell(T).$$

It remains to show that $\ell(S)\ge \ell(T)$ for any subobject $S\sub F$ in $\BB$.
Given such $S$, set $I=S\cap T$, so we have an exact sequence
$$0\to I\to S\to J\to 0$$
with $J\sub Q$. Since $\TT_{>1/2}\sub \BB$ is closed under quotient objects, we have $T/I\in \TT_{>1/2}$, hence $\ell(T/I)\le 0$, so
$$\ell(I)\ge \ell(T).$$
On the other hand, $\FF_{\le 1/2}\sub \BB$ is closed under subobjects, so $J\in\FF_{\le 1/2}$, which gives 
$$\ell(J)\ge 0.$$
It follows that $\ell(S)=\ell(I)+\ell(J)\ge \ell(T)$, as claimed.
\end{proof}

\begin{prop}\label{nu-E-ell-prop}
Let $\ell\in \NN(A)_\R$ be a vector with $(\ell,\ell)>0$. Then there exists $\eta\in \NN(A)_\R$ such that $\ell+i\eta\in \PP^+$, so it corresponds to some Bridgeland stability $\si$
with the heart $\BB_\si$. 
Then for each $E\in D^b(A)$, the projected mass
$$\nu_E(\ell):=M_{\ell,\BB_\si}(E)$$
does not depend on a choice of $\eta$.
The function $\nu_E$ is continuous on the cone $(\ell,\ell)>0$ and satisfies
$$\nu_E(c\ell)=|c|\nu_E(\ell).$$
\end{prop}

\begin{proof}
For the first assertion, let us look for $\eta$ in the form $\eta=c\cdot\ell+\eta_1$, where $\eta_1\in \ell^\perp$. 
Then positivity of the Gram determinant of $(\ell,\eta)$ is equivalent to $(\eta_1,\eta_1)>0$ (while $c$ is an arbitrary real number). 
Note that $\ell^\perp$ has signature $(1,\rho)$, so the positive cone in $\ell^\perp$ has two components, and one of them corresponds to $\PP^+$.
Now there exists a Bridgeland stability $\si$, unique up to the action of $2\Z$, with the central charge given by the pairing with $\ell+i\eta$. 
Furthermore, the set of $\eta$ such that $\ell+i\eta\in\PP^+$ is connected.

For each $\si$ obtained in this way let us consider the vertical heart
$$\HH_{\si}:=\PP_{\si}((1/2,3/2]).$$
Then since $|\ell(F)|=-\ell(F)$ for any $F\in \HH_\si$, we have
\begin{equation}\label{M-vert-heart-eq}
M_{\ell,\BB_\si}(E)=-\sum_j \ell(H^j_{\HH_{\si}}(E)),
\end{equation}
where $H^j_{\HH_{\si}}(E)$ are the cohomology objects associated with the heart $\HH_{\si}$.

Now we claim that the vertical heart $\HH_{\si}$ is constant on any path in our set of Bridgeland stabilities $\si$ with the real part of the central charge given by $\ell$.
Indeed, this follows immediately from \cite[Lem.\ 2.15]{Li} (applied to rotated stability conditions that have constant imaginary part of the central charge).
Since the right-hand side of \eqref{M-vert-heart-eq} depends only on $\HH_{\si}$ (and on $E$), and since the action of $2\Z$ does not change our functions, the assertion follows. 
\end{proof}




Now let $H\in NS(A)$ be an ample class on $A$, and let $H^2=2\kappa$.
For $b\in\R$, consider the heart
$$\Coh^{bH}(A):=\BB_{H,bH}$$
(see Sec.\ \ref{Bs-sec}). For $t>0$ we have the Bridgeland stability $\si_{(b+i\sqrt{t})H}$ with the heart 
$\Coh^{bH}(A)$. The real part of the corresponding central charge is given by the Mukai vector
$$\ell_{bH,t}:=(1,bH,(b^2-t)\kappa)$$
and the imaginary part is $\sqrt{t}\eta_{bH}$, where
$$\eta_{bH}=(0,H,2\kappa b).$$
By the $\GL_2^+$-action, we see that $\ell_{bH,t}+i\eta_{bH}$ is also the central charge of a Bridgeland stiability with the heart $\Coh^{bH}(A)$.

Similarly, $\ell_{bH,0}+i\eta_{bH}$ give a weak stability function on $\Coh^{bH}(A)$, which is a weak stability condition (i.e., admits HN filtrations) provided $b\in \Q$
(see \cite[Sec.\ 2.3]{LR}). Note that 
$$\ell_{bH,0}(E)=-\ch_2^{bH}(E).$$
Hence, for any $E\in D^b(A)$ and $b\in \Q$, we have a well defined mass function 
$M_{\ell_{bH,0},\Coh^{bH}(A)}(E)$
defined in Proposition \ref{nu-heart-sup-prop}.

Recall that Lahoz and Rojas \cite{LR} define Chern degree functions for $E\in D^b(A)$ and $b\in \Q$, by setting first for $F\in \Coh^{bH}(A)$,
$$\chd^0_{F,H}(-b)=\sum_{F_i:\ell_{bH,0}(F_i)\le 0} |\ell_{bH,0}(F_i)|,$$
$$\chd^1_{F,H}(-b)=\sum_{F_i:\ell_{bH,0}(F_i)>0} |\ell_{bH,0}(F_i)|,$$
where $F_i$ are HN-factors of $F$, and then setting 
$$\chd^j_{E,H}(-b)=\chd^0_{H^j_{\Coh^{bH}(A)}(E)}(-b)+\chd^1_{H^{j-1}_{\Coh^{bH}(A)}(E)}(-b).$$
Furthermore, they prove in \cite[Thm.\ A, Thm.\ D]{LR} that these functions extend continuously to $b\in\R$ and coincide with the cohomological rank functions
(see Sec.\ \ref{coh-rk-fun-sec}):
\begin{equation}\label{chd-hj-eq}
\chd^j_{E,H}(-b)=h^j_{E,H}(-b).
\end{equation}

\begin{lem}\label{M-bH-lem}
 For any $E\in D^b(A)$ and $b\in\Q$ one has
$$M_{\ell_{bH,0},\Coh^{bH}(A)}(E)=\sum_j\chd^j_{E,H}(-b)=M_{bH}(E),$$
where $M_{bH}$ is the mass function defined by \eqref{M-b-def}.
The function $b\mapsto M_{bH}(E)$ extends from $b\in\Q$ to a continuous function of $b\in \R$.
\end{lem}

\begin{proof}
By definition, we have
\begin{align*}
&\sum_j \chd^j_{E,H}(-b)=\sum_k \bigl(\chd^0_{H^k_{\Coh^{bH}(A)}(E)}(-b)+\chd^1_{H^{k}_{\Coh^{bH}(A)}(E)}(-b)\bigr) \\
&=\sum_k M_{\ell_{bH,0},\Coh^{bH}(A)}(H^k_{\Coh^{bH}(A)}(E))=M_{\ell_{bH,0},\Coh^{bH}(A)}(E).
\end{align*}
On the other hand, by Proposition \ref{h-EH-prop} and \eqref{chd-hj-eq}, we have
$$M_{bH}(E)=\sum_j d_{bH}(H^j_{\HH_{bH}}(E))=\sum_j h^j_{E,H}(-b)=\sum_j \chd^j_{E,H}(-b),$$
which proves our identity.

Now continuous extension for $b\mapsto M_{bH}(E)$ to all real $b$ follows such a continuous extension
for the functions $\chd^j_{E,H}$ (see \cite[Thm.\ A]{LR}). One has to observe that if $E\in D^b(A)$ has cohomological amplitude $[m,n]$ with respect to the standard $t$-structure
then it has cohomological amplitude at most $[m,n+1]$ with respect to any $\Coh^{bH}(A)$. Hence, only finitely many of the functions $\chd^j_{E,H}$ are nonzero.
\end{proof}

\begin{prop}\label{M-b-lim-prop}
For any $\th\in \R$ and any $E\in D^b(A)$, one has
$$\lim_{b\to\th, t\to 0+} \nu_E(\ell_{bH,t})=M_{\th H}(E).$$
\end{prop}

Before proving this let us point out some general properties of the functions $\nu_E(\ell)$.

\begin{lem}\label{nu-ell-bound-lem}
For each $E\in D^b(A)$, there exists a constant $C_E>0$ such that
$$\nu_E(\ell)\le C_E\cdot ||\ell||$$
for any $\ell\in \NN(A)_\R$ with $(\ell,\ell)>0$.
\end{lem}

\begin{proof}
If $\ell$ is the real part of the central charge of a stability condition $\si$ and if $E$ is $\si$-semistable then
$$\nu_E(\ell)=|(\ell,v_E)|\le C_E\cdot ||\ell||.$$
This is always true for semihomogeneous $E$, e.g., for line bundles (see Sec.\ \ref{Bs-sec}).
Now we use the triangle inequality and the fact that any $E\in D^b(A)$ can be expressed using shifts, extensions and direct summands in terms of finitely many
powers of an ample line bundle.
\end{proof}

\begin{lem}\label{fixed-heart-convex-lem} 
(i) Let $S$ be a convex subset of $\ell$ which are real parts of Bridgeland stability conditions with a fixed heart $\BB$.
Then for any $E\in D^b(A)$, the function $\ell\mapsto \nu_E(\ell)$ on $S$ is convex.

\noindent
(ii) For any $E\in D^b(A)$, the function $\nu_E$ on the set $\{\ell\in \NN(A)_\R \ |\ (\ell,\ell)>0\}$ is locally convex, hence continuous.
\end{lem}

\begin{proof}
(i) We have 
$$\nu_E(\ell)=\sum_j \nu_{H^j_\BB(E)}(\ell),$$
where $H^j_\BB(E)\in \BB$ are the cohomology objects with respect to $\BB$. Now Proposition \ref{nu-heart-sup-prop} implies
that each function $\nu_{H^j_\BB}$ is a $\sup$ of linear functions, hence convex.

\noindent
(ii) Fix $\ell_0$ such that there is a stability condition $\si_0$ with the charge $\ell_0+i\eta_0$. By Bridgeland's local homeomorphism theorem for central charges,
there exists a convex neighborhood $U$ of $\ell_0$ such that $\ell+i\eta_0$ is the central charge of a stability condition $\si$ within distance $1/2$ from $\si_0$. 
By \cite[Lem.\ 2.15]{Li}, all these stabilities have the same heart as $\si_0$. Hence by part (i) we get that $\nu_E$ is convex on $U$. It is well known that this implies 
that $\nu_E$ is locally Lipschitz hence continuous.
\end{proof}

Let us fix an integer ample class $H$ and abbreviate $\Coh^{bH}(A)$, $\ell_{bH,t}$ and $\eta_{bH}$ as $\Coh^b(A)$, $\ell_{b,t}$ and $\eta_b$.
We also denote by $\NN_H\sub \NN(A)_{\R}$ the subspace of $(r,D,s)$ such that $D\in \R H$.
 
\begin{lem}\label{ell-b-t-family-lem}
Let us fix $b_0$.

\noindent
(i) If $t>(b-b_0)^2$ then there exists a Bridgeland stability $\si$ with the heart $\Coh^{b_0}(A)$ such that
$\ell_{b,t}$ is the real part of the central charge $Z_\si$.

\noindent
(ii) The function $\nu_E$ for $E\in D^b(A)$ is convex on the set $\{\ell_{b,t}\ |\ t>(b-b_0)^2\}$.
In particular, for any $t_0>0$, $\nu_E$ is convex on the affine line
\begin{equation}\label{real-centr-ch-aff-line}
\ell_{b_0,t_0}+u\eta_{b_0} \ \text{ where } u\in \R.
\end{equation}

\noindent
(iii) The function $\nu_E$ is convex in some open neighborhood of $\ell_{b_0,t_0}$ in $\NN_H$ for any $t_0>0$.
\end{lem}

\begin{proof}
(i) Set $u=b-b_0$, $t_0=t-u^2>0$. We have 
\begin{equation}\label{ell-b-t-identity}
\ell_{b,t}=\ell_{b_0+u,t_0+u^2}=\ell_{b_0,t_0}+u\eta_{b_0}.
\end{equation}
Hence, starting from a stability $\si_0=\si_{(b_0+i\sqrt{t_0})H}$ with the heart $\Coh^{b_0}(A)$ and the central charge $\ell_{b_0,t_0}+i\sqrt{t_0}\eta_{b_0}$,
we can apply an element $g$ of $\GL_2^+(\R)$ transforming $x+iy$ to $(x+(u/\sqrt{t_0})y)+iy$, to get $\ell_{b,t}$ as the real part of the central charge.
Furthermore, since $g$ preserves the upper half-plane, there exists a corresponding stability with the same heart as $\si_0$, i.e., $\Coh^{b_0}(A)$.

\noindent
(ii) By part (i), the set $(\ell_{b,t})$, for $t>(b-b_0)^2$, consists of real parts of central charges of stabilities with the fixed heart. Hence, convexity follows from
Lemma \ref{fixed-heart-convex-lem}(i). The fact that the affine line \eqref{real-centr-ch-aff-line} belongs to this set follows from \eqref{ell-b-t-identity}.

\noindent
(iii) Let $r(\ell)$ denote the first coordinate of $\ell$. 
Note that Mukai vectors $\ell$ of the form $\ell_{b,t}$ satisfy $r(\ell)=1$.
Part (ii) implies convexity of $\nu_E$ on the slice $r(\ell)=1$ a neighborhood of $\ell_{b_0,t_0}$ in $\NN_H$ for any $t_0>0$.
Now for any $\ell$ in a neighborhood of $\ell_{b_0,t_0}$ in $\NN_H$ one has $r(\ell)>0$ and
$$\nu_E(\ell)=r(\ell)\cdot \nu_E(\frac{\ell}{r(\ell)}).$$
Hence, for $\la\in (0,1)$, and $\ell,\ell'$ in a neighborhood of $\ell_{b_0,t_0}$, we have
$$\frac{\la \ell+(1-\la)\ell'}{\la r(\ell)+(1-\la)r(\ell')}=t\frac{\ell}{r(\ell)}+(1-t)\frac{\ell'}{r(\ell')},
$$
where $t=\la r(\ell)/(\la r(\ell)+(1-\la)r(\ell'))$. Hence,
\begin{align*}
&\nu_E(\la \ell+(1-\la)\ell')=\bigl(\la r(\ell)+(1-\la)r(\ell'))\nu_E\bigl(\frac{\la \ell+(1-\la)\ell'}{\la r(\ell)+(1-\la)r(\ell')}\bigr)\le \\
&\bigl(\la r(\ell)+(1-\la)r(\ell')\bigr)\cdot \bigl(t\cdot \nu_E(\frac{\ell}{r(\ell)})+(1-t)\cdot \nu_E(\frac{\ell'}{r(\ell')})\bigr)=\la \nu_E(\ell)+(1-\la)\nu_E(\ell').
\end{align*}
\end{proof}

\begin{lem}\label{Lipshitz-lem}
For every finite interval $I\sub \R$, and for $t_0>0$, there exists a constant $C=C_{E,I,t_0}>0$ such that
$$|\nu_E(\ell_{b,t})-\nu_E(\ell_{b',t})|\le C\cdot |b-b'|$$
whenever $b,b'\in I$ and $t\in (0,t_0)$.
\end{lem}

\begin{proof}
By Lemma \ref{ell-b-t-family-lem}(ii), for a fixed $(b,t)$ the function
$$g(u)=g_{b,t}(u)=\nu_E(\ell_{b,t}+u\eta_b)$$
is convex.

Fix $a>0$. Note that for $|u|\le a$, $t\in (0,t_0)$ and $b\in I$, the vectors $\ell_{b,t}+u\eta_b$ lie in a bounded set, hence, by
Lemma \ref{nu-ell-bound-lem}, there exists a constant $B>0$, such that for such $b$ and $t$,
$$g(u)\le B \ \text{ for } |u|\le a.$$
Hence, using convexity (and the fact that $g\ge 0$) we get estimates for the one-sided derivatives of $g$ at $u=0$,
$$-\frac{B}{a}\le g'_-(0)\le g'_+(0)\le \frac{B}{a}.$$

Next, set
\begin{equation}\label{f-E-b-t-eq}
f_E(b,t):=\nu_E(\ell_{b,t})=g_{b,t}(0).
\end{equation}
where $b,t\in\R$, $t>0$. We claim that the one-sided partial derivatives of $f_E$ in $b$-direction exist and
$$\partial_{b,\pm}f_E(b,t)=g'_\pm(0) \ \text{ for } g=g_{b,t}.$$
Indeed, by Lemma \ref{ell-b-t-family-lem}(iii), there exists $C_{b,t}>0$ such that
$$|\nu_E(\ell)-\nu_E(\ell')|\le C_{b,t}\cdot ||\ell-\ell'||$$
for $\ell$ and $\ell'$ in a sufficiently small neighborhood of $\ell_{b,t}$.
Therefore, for small $u$,
$$|f_E(b+u,t)-g_{b,t}(u)|=|\nu_E(\ell_{b+u,t})-\nu_E(\ell_{b,t}+u\eta_b)|\le C_{b,t}\cdot ||\ell_{b,t-u^2}-\ell_{b,t}||,$$
where we used \eqref{ell-b-t-identity}. Now from the formula for the vector defining $\ell_{b,t}$ we see that
$$||\ell_{b,t-u^2}-\ell_{b,t}||=O(u^2)$$
for small $u$. Hence,
$$\lim_{u\to 0} \bigl(\frac{f_E(b+u,t)-f_E(b,t)}{u}-\frac{g_{b,t}(u)-g_{b,t}(0)}{u}\bigr)=\lim_{u\to 0} \frac{f_E(b+u,t)-g_{b,t}(u)}{u}=0,$$
which proves our claim.

Thus, we get that
$$|\partial_{b,\pm}f_E(b,t)|\le C$$
for some constant $C>0$, uniformly for $t\in (0,t_0)$ and $b\in I$.
Now we observe that the function $b\mapsto f_E(b,t)$ is locally Lipschitz, so absolutely continuous on every closed interval. Hence, its derivative exists
almost everywhere and $f_E(b,t)-f_E(b',t)$ is equal to the Lebesgue integral of the derivative over $[b,b']$. This gives the required estimate.
\end{proof}

\begin{proof}[Proof of Proposition \ref{M-b-lim-prop}]
Assume first $q\in \Q$. We use the notation \eqref{f-E-b-t-eq}.
For $F\in \Coh^q(A)$, by Proposition \ref{nu-heart-sup-prop}, we have 
$$f_F(q,t)=\sup_{S\sub F}\bigl(\ell_{q,t}(F)-2\ell_{q,t}(S)\bigr),$$
while for any $E\in D^b(A)$,
$$f_E(q,t)=\sum_j f_{H^j_{\Coh^q(A)}(E)}(q,t).$$
Let us extend $f_F(q,t)$ and the $f_E(q,t)$ to $t=0$ by these formulas.
Then $t\mapsto f_E(q,t)$ is convex and lower semicontinuous on $t\ge 0$.

We claim that
$$\lim_{t\to 0+}f_E(q,t)=f_E(q,0).$$
Indeed, by lower semicontinuity,
$$f_E(q,0)\le \lim\inf_{t\to 0+} f_E(q,t).$$
On the other hand, by convexity,
$$f_E(q,t)\le (1-t/t_0)f_E(q,0)+(t/t_0)f_E(q,t_0),$$
where the right-hand side goes to $f_E(q,0)$ as $t\to 0+$.
This proves our claim.

On the other hand, applying Proposition \ref{nu-heart-sup-prop} to the function $\ell_{q,0}$ which is the real part of a weak stability function on $\Coh^q(A)$,
we get  that $M_{qH}(E)=f_E(q,0)$. Thus, we showed that
\begin{equation}\label{q-lim-eq}
\lim_{t\to 0+} \nu_E(\ell_{q,t})=\lim_{t\to 0+}f_E(q,t)=M_{qH}(E).
\end{equation}

Now suppose $\th\in\R$ is arbitrary, and let $\eps>0$. Choose rational $q$ such that $|M_{qH}(E)-M_{\th H}(E)|<\eps/3$ (here we use
continuity of $b\mapsto M_{bH}(E)$ proved in Lemma \ref{M-bH-lem}) and $|q-\th|<C^{-1}\eps/6$, where $C$ be a constant from
Lemma \ref{Lipshitz-lem} for some interval $I$ around $\th$ and some $t_0>0$. Then for $t<t_0$ and $b$ such that $|b-\th|<C^{-1}\eps/6$, we have 
\begin{align*}
&|\nu_E(\ell_{b,t})-M_{\th H}(E)|\le |\nu_E(\ell_{b,t})-\nu_E(\ell_{q,t})|+|\nu_E(\ell_{q,t})-M_{qH}(E)|+|M_{qH}(E)-M_{\th H}(E)|<\\
&C\cdot |b-q|+|\nu_E(\ell_{q,t})-M_{qH}(E)|+\eps/3\le \eps/3+|\nu_E(\ell_{q,t})-M_{qH}(E)|+\eps/3.
\end{align*}
It remains to observe that the middle term is $<\eps/3$ for $t$ sufficiently small, due to \eqref{q-lim-eq}
\end{proof}

\subsection{The full Thurston compactification in the rank one case}

Let $A$ be an abelian surface with $NS(A)=\Z H$, where $H$ is ample. Let $H^2=2\kappa$. 

Consider simple semihomogeneous vector bundles $V_{rH}$ for $r\in \Q$ (defined up to tensoring with $\Pic^0(A)$).
Their Mukai vectors are given by
$$v(V_{rH})=\rk(V_{rH})\cdot (1,rH,r^2\cdot \kappa).$$

We can identify the complexified Mukai lattice $\NN(A)_\C$ with the space of (homogeneous) binary quadratic polynomials by
associating with a vector $v=(-\frac{A}{\kappa},\frac{B}{2\kappa}H,-C)$ the quadric 
\begin{equation}\label{p-v-eq}
p_v(X,Y)=AX^2+BXY+CY^2.
\end{equation}
Then we have for $r\in \Q$,
$$\frac{(v,v(V_{rH}))}{\rk V_{rH}}=p_v(r,1).$$

Let $\fH\sub\C$ denote the upper half-plane.

\begin{lem}
For every Bridgeland stability $\si$ with central charge $Z_\si$ given by the pairing with $v_\si$, one has
$$p_{v_\si}(X,Y)=c\cdot (X-z_1Y)(X-z_2Y),$$
where $z_1,z_2\in\fH$, and this induces an isomorphism of complex manifolds
$$\Stab(D^b(A))/\C\simeq \Sym^2(\fH).$$
\end{lem}

\begin{proof}
This easily follows from Bridgeland's description of the geometric component $\Stab^\dagger(D^b(A))$ (which coincides with $\Stab(D^b(A))$ by \cite[Prop.\ 3.4.4]{P-phases}).
Recall (see \cite{Bridge}) that the vector
$v=v_\si\in \NN(A)\ot\C$ has the property that $\Re(v)$ and $\Im(v)$ span a positive definite plane in $\NN(A)\ot \R$.
Furthermore, $v$ belongs to the connected component $\PP^+$ in the set of such vectors containing vectors of the form
$$\exp(\b+i\a)=(1,\b+i\a,(\b^2-\a^2)/2+i(\b\cdot \a)).$$

Every $v\in \PP^+$ can be rescaled to have form 
$$v=(-\frac{1}{\kappa},\frac{a_1}{2\kappa}H,-a_0),$$ 
so $p_v(X,Y)=X^2+a_1XY+a_0Y^2$. Then
$$p_\si(t,1)=t^2+a_1t+a_0=(t-z_1)(t-z_2).$$
Write $z_i=x_i+iy_i$, with $x_i,y_i\in\R$. Then
$$v=(-\frac{1}{\kappa},-\frac{z_1+z_2}{2\kappa}H,-z_1z_2),$$
$$\Re(v)=(-\frac{1}{\kappa},-\frac{x_1+x_2}{2\kappa}H,y_1y_2-x_1x_2), \ \ 
\Im(v)=(0,-\frac{y_1+y_2}{2\kappa}H,-x_1y_2-y_1x_2).$$
Hence, 
$$(\Im(v),\Im(v))=\frac{(y_1+y_2)^2}{2\kappa},$$
$$\det\left(\begin{matrix} (\Re(v),\Re(v)) & (\Re(v),\Im(v))\\ (\Re(v),\Im(v)) & (\Im(v),\Im(v))\end{matrix}\right)=
\frac{y_1y_2}{\kappa^2}[(x_1-x_2)^2+(y_1+y_2)^2].$$

Thus, the condition of positive definiteness of the plane $\lan \Re(v),\Im(v)\ran$ is equivalent to $y_1y_2>0$.
Taking $z_1=z_2=x+i y$ leads to the Mukai vector
$$v=
-\frac{1}{\kappa}(1,(x+iy)H,\kappa(x^2-y^2)+i(2\kappa xy))=
-\frac{1}{\kappa}\exp((x+iy)H).$$
This shows that condition $y_1>0, y_2>0$ corresponds to the component $\PP^+$.


The map $\Stab(D^b(A))\to \PP^+$ is a $\Z$-covering, where the action of $\Z$ is the part of the $\C$-action on $\Stab(D^b(A))$.
This leads to the identification
$$\Stab(D^b(A))/\C\simeq \PP^+/\C^*,$$
where $\C^*$ acts by rescaling of the Mukai vectors. But we have shown above that up to rescaling, a vector in $\PP^+$
is determined by a pair $(z_1,z_2)\in \Sym^2(\fH)$.
\end{proof}

Consider the compactification $\ov{\fH}$ of $\fH$ given by the closure in $\P^1(\C)$, so the boundary is identified with $\P^1(\R)=\R\cup\{\infty\}$.

\begin{thm}\label{Th-boundary-thm} 
The Thurston compactification of $\Stab(D^b(A))/\C\simeq \Sym^2(\fH)$ defined in \cite{BDL} (with respect to the usual mass functions)
is naturally identified with $\Sym^2(\ov{\fH})$. The points of the boundary coming from $\LG_A(\R)=\P^1(\R)$ correspond to the diagonal in
$\Sym^2(\P^1(\R))\sub \Sym^2(\ov{\fH})$.
\end{thm}

\begin{rem}
There is a natural identification
$$\Sym^2(\ov{\fH})\simeq \P\{Q\in \R[X,Y]_4 \ | Q\neq 0, Q(X,Y)\ge 0 \text{ for all } (X,Y)\in\R^2\},$$
such that $(r_1,r_2)\in \Sym^2(\fH)$ corresponds to $(X-r_1Y)(x-\ov{r}_1Y)(X-r_2Y)(X-\ov{r}_2Y)$.
Indeed, we have a standard identification of $\Sym^2(\P^1(\C))$ with the projectivization of the space of binary quadratic forms over $\C$.
The map $p\mapsto p\cdot \ov{p}$ gives a map from $\Sym^2(\P^1(\C))$ to projectivized space of real quartics with nonnegative values. It is easy to see that its restriction to
the closed subset $\Sym^2(\ov{\fH})\sub \Sym^2(\P^1(\C))$ is a bijection, hence a homeomorphism (by compactness).  
\end{rem}

Recall that in Proposition \ref{nu-E-ell-prop} we defined functions $\nu_E(\cdot)$ on the cone $(\ell,\ell)>0$ in $\NN(A)_\R$.

\begin{lem}\label{nu-cont-lem}
For every $E\in D^b(A)$, the function $\ell\mapsto \nu_E(\ell)$ on the cone $(\ell,\ell)>0$ extends to a continuous function on $\{\ell \ |\ (\ell,\ell)\ge 0\}\sub \NN(A)_\R$.
\end{lem}

\begin{proof} Every nonzero $\ell$ with $(\ell,\ell)=0$ either has form $\ell=c\cdot \ell_{b,0}$ for a unique $b\in\R$, $c\in \R^*$, or 
$\ell=c\cdot \ell_\infty$, where $\ell_\infty(r,D,s)=r$, and we set
$$\nu_E(c\cdot\ell_{b,0}):=|c|M_{bH}(E),$$
$$\nu_E(c\cdot\ell_\infty):=|c|\sum_j \rk(H^j_{std}(E)),$$
where $H^j_{std}(E)$ are cohomology with respect to the standard $t$-structure.
Finally, we set $\nu_E(0):=0$.

Now continuity in a neighborhood of $c\cdot \ell_{b,0}$ follows from Proposition \ref{M-b-lim-prop}. Applying the Fouirer-Mukai transform, which takes
$\ell_\infty$ to $\ell_0$ for $\hat{A}$, we deduce continuity in a neighborhood of $c\cdot \ell_{\infty}$. Finally, continuity in a neighborhood of $\ell=0$ follows
from Lemma \ref{nu-ell-bound-lem}.
\end{proof}

Given $Z\in \NN(A)_\C$ such that $(\cdot,\cdot)\ge 0$ on the subspace spanned by $\Re(Z)$ and $\Im(Z)$,
using Lemma \ref{nu-cont-lem}, we can set 
\begin{equation}\label{M-ell-eq}
M_Z(E):=\frac{1}{4}\int_{0}^{2\pi} \nu_E(\Re(e^{-i\varphi}Z)) d\varphi.
\end{equation}
Note that for $Z\in \NN(A)_\R$ we recover $\nu_E(Z)$:
\begin{equation}\label{M-nu-ell-eq}
M_Z(E)=\frac{1}{4}\int_{0}^{2\pi}|\cos(\varphi)|\nu_E(Z) d\varphi=\nu_E(Z).
\end{equation}

\begin{lem}\label{mass-conv-lem} 
For any sequence of Bridgeland stabilities $\si_n$ such that $Z_{\si_n}\to Z_\infty\neq 0$, one has
for every $E\in D^b(A)$,
\begin{equation}\label{mass-conv-eq}
\lim_{n\to \infty} m_{\si_n}(E)=M_{Z_\infty}(E).
\end{equation}
\end{lem}

\begin{proof}
First, we use the identity
$$|z|=\frac{1}{4}\int_0^{2\pi} |\Re(e^{-i\varphi}z)| d\varphi,$$
for any $z\in \C$.
Applying this to the phases of HN factors $E_j$ of $E$ with respect to a Bridgeland stability $\si$, we get
$$m_{\si}(E)=\sum_j |(Z_{\si},v_{E_j})|=\sum_j\frac{1}{4}\int_{0}^{2\pi}|\Re(e^{-i\varphi}(Z_\si,v_{E_j}))| d\varphi=
\frac{1}{4}\int_{0}^{2\pi} \nu_E(\Re(e^{-i\varphi}Z_\si)) d\varphi$$
(where we use the fact that the rotated stabilities have the same HN factors).

Next, the convergence of $Z_{\si_n}$ to $Z_\infty$ implies that $\ell_{n,\varphi}:=\Re(e^{-i\varphi}Z_{\si_n})$ converge to $\ell_{\infty,\varphi}:=\Re(e^{-i\varphi}Z_\infty)$
uniformly in $\varphi$. Furthermore since $(\ell_{n,\varphi},\ell_{n,\varphi})>0$ it follows that $(\ell_{\infty,\varphi},\ell_{\infty,\varphi})\ge 0$. Furthermore, all these vectors belong to some bounded region $||\ell||\le R$ of the closed cone $(\ell,\ell)\ge 0$. By Lemma \ref{nu-cont-lem}, the function $\nu_E$ is continuous on this compact set, hence, uniformly continuous.
Hence, we can pass to the limits in the integrals over $\varphi\in [0,2\pi]$.
\end{proof}


\begin{lem}\label{Sym2-cont-lem} 
Let $G$ be a generator of $D^b(A)$, which is a direct sum of line bundles.
For every $E\in D^b(A)$, the relative mass function
$$\si\mapsto \frac{m_\si(E)}{m_\si(G)}$$
extends continuously to $\Sym^2(\ov{\fH})$ as 
$$x=(x_1,x_2)\mapsto \frac{M_{Z_x}(E)}{M_{Z_x}(G)},$$
where $Z_x$ is the vector in $\NN(A)_\C$ such that $(X-x_1Y)(X-x_2Y)=p_{Z_x}$ (see \eqref{p-v-eq}), and $M_{Z_x}$ is given by \eqref{M-ell-eq}.
\end{lem}

\begin{proof}
Note that the relative mass function $\si\mapsto f_\si(E)$ is invariant under the $\C$-action on $\Stab(D^b(A))$, hence, it descends to $\Sym^2(\fH)$.

Let $\si_n$ be a sequence of stabilities such that corresponding sequence of binary quadratic polynomials $p_{v_{\si_n}}(X,Y)$ converges in the projectivized space of
binary quadratic polynomials (necessarily to a point in $\Sym^2(\ov{\fH})$).
Changing $\si_n$ by a $\C$-action, we can assume that the sequence of quadrics $p_{v_{\si_n}}$ converges to a quadric $p=p_v$, hence, the sequence of central charges also converges: $Z_{\si_n}\to Z_\infty$. By Lemma \ref{mass-conv-lem}, then for every $E\in D^b(A)$, the sequence $m_{\si_n}(E)$ converges to 
$M_{Z_\infty}(E)$.
It follows that the sequence $f_{\si_n}(E)$ converges to $M_{Z_\infty}(E)/M_{Z_\infty}(G)$, provided $M_{Z\infty}(G)\neq 0$.

It remains to prove that for every nonzero limiting $Z_\infty\in \NN(A)_\C$ one has $M_{Z_\infty}(G)\neq 0$.
Each $E$ can be constructed, up to direct summands, out of finitely many extensions of shifts of $G$, so the mass triangle inequality show the existence a constant $N_E$, 
such that
$$m_{\si}(E)\le N_E\cdot m_{\si}(G)$$
for every stability $\si$.
Passing to the limit we get
$$M_{Z_\infty}(E)\le N_E\cdot M_{Z_\infty}(G).$$
Thus, if $M_{Z_\infty}(G)=0$ then $M_{Z_\infty}(E)=0$ for every $E$. But this is impossible since $Z_\infty$ does not vanish on some semihomogeneous object.
\end{proof}

\begin{proof}[Proof of Theorem \ref{Th-boundary-thm}]
Fix a generator $G$ of $D^b(A)$, which is a direct sum of line bundles. For every binary quadric $Q$ in $\Sym^2(\ov{\fH})$, consider 
the function $E\mapsto \frac{M_{Z_Q}(E)}{M_{Z_Q}(G)}$ (see Lemma \ref{Sym2-cont-lem}).
This gives a well defined continuous map
\begin{equation}\label{Sym2-mass-map}
\Sym^2(\ov{\fH})\to \R^{D^b(A)}
\end{equation}
extending the relative mass map on $\Sym^2(\fH)$ sending $\si$ to $E\mapsto m_{\si}(E)/m_{\si}(G)$.

Considering the restriction to objects of the form $V_{rH}$ we easily see that the map \eqref{Sym2-mass-map} is injective. 
Since $\Sym^2(\ov{\fH})$ is compact, this map is a homeomorphism onto its image, and since $\Sym^2(\fH)$ is dense, the image of $\Sym^2(\ov{H})$
is exactly the Thurston compactification of $\Stab(D^b(A))/\C$.
\end{proof}

\begin{rem}\label{nu-ell-rem}
The proof of Theorem \ref{Th-boundary-thm} also shows that all the boundary points have the form \eqref{M-ell-eq}. In particular,
by \eqref{M-nu-ell-eq} the functions $E\mapsto \nu_E(\ell)$ are in the Thurston compactification for $\ell\in \NN(A)_\R\setminus \{0\}$ with $(\ell,\ell)\ge 0$. It is easy to check
that these points correspond precisely to $\Sym^2(\P^1(\R))\sub \Sym^2(\ov{\fH})$. 
\end{rem}

\end{document}